\documentclass[11pt,a4paper]{article}
\usepackage{authblk}
\usepackage[T1]{fontenc}
\usepackage{lmodern}
\usepackage{amsmath,amssymb,amsthm}
\usepackage[margin=24.5mm,top=23mm,bottom=24mm]{geometry}
\usepackage{booktabs,tabularx,enumitem}
\usepackage{tikz}
\usepackage[hidelinks]{hyperref}
\usepackage{microtype}
\setlist{topsep=5pt,itemsep=3pt,parsep=1pt}
\definecolor{ink}{HTML}{1E3950}
\definecolor{sea}{HTML}{12665D}
\definecolor{mild}{HTML}{E3F1EC}
\definecolor{soft}{HTML}{E7EFF5}
\definecolor{rust}{HTML}{9A482E}
\numberwithin{equation}{section}
\hypersetup{pdftitle={Hilbert space operators with prescribed power bounds and no non-trivial closed invariant subsets},pdfauthor={Catalin Badea}}

\newtheorem{mainthm}{Theorem}

\newtheorem{theorem}{Theorem}[section]
\newtheorem{lemma}[theorem]{Lemma}
\newtheorem{proposition}[theorem]{Proposition}
\newtheorem{corollary}[theorem]{Corollary}
\theoremstyle{definition}
\newtheorem{definition}[theorem]{Definition}
\newtheorem{construction}[theorem]{Construction}
\theoremstyle{remark}
\newtheorem{remark}[theorem]{Remark}
\newtheorem{example}[theorem]{Example}

\newcommand{\N}{\mathbb N}
\newcommand{\C}{\mathbb C}
\newcommand{\Q}{\mathbb Q}
\newcommand{\cB}{\mathcal B}          
\newcommand{\cH}{\mathcal H}          
\newcommand{\cG}{\mathcal G}          
\newcommand{\cK}{\mathcal K}          
\newcommand{\cL}{\mathcal L}          
\newcommand{\cC}{\mathcal C}          
\newcommand{\cU}{\mathcal U}          
\newcommand{\A}{\mathcal A}           
\newcommand{\T}{\mathcal T}           
\newcommand{\cM}{\mathcal M}          
\newcommand{\cW}{\mathcal W}
\newcommand{\Fexc}{\mathcal F}        
\newcommand{\fF}{\mathfrak F}         
\newcommand{\bu}{\mathbf u}           
\newcommand{\spn}{\operatorname{span}}
\newcommand{\dist}{\operatorname{dist}}
\newcommand{\ess}{\mathrm{ess}}
\newcommand{\norm}[1]{\left\lVert #1\right\rVert}
\newcommand{\ip}[2]{\langle #1,#2\rangle}
\newcommand{\sa}{\xrightarrow{\mathrm{s}^*}}
\newcommand{\dd}{\overline{\mathbb D}}
\newcommand{\etat}[1]{\eta_{>#1}}     
\newcommand{\tnorm}[1]{|#1|_{*}}
\DeclareMathOperator{\Rea}{Re}
\allowdisplaybreaks[2]
\title{Hilbert space operators with prescribed power bounds and no non-trivial closed invariant subsets}
\author{Catalin Badea}
\affil{%
Department of Mathematics and Statistics, University of Reading, United Kingdom,\\
and UMR 8524 -- Laboratoire Paul Painlev\'e, Universit\'e de Lille, France\\
\texttt{c.badea@reading.ac.uk} \quad  \texttt{cbadea@univ-lille.fr}\\
\url{https://www.reading.ac.uk/maths-and-stats/staff/catalin-badea}
}
\date{}
\begin{document}
\maketitle
\begin{abstract}
For a subset $E$ of positive integers, 
suppose that $E\cup\{0,1\}$ is not an additive basis of finite order.
We construct a Hilbert space operator $T$ such that neither $T$ nor its adjoint
has a non-trivial closed invariant subset, while the norms of iterates of $T$ are arbitrarily close to one on $E$ and grow arbitrarily
slowly in terms of the additive length of $k$. The spectrum of $T$ is
the closed unit disc, and its powers approximate every element
of the norm-closed algebra generated by $T$ with the best possible
norms. For arbitrary prescribed bounds for the iterates, we
show that these counterexamples to the Hilbert space invariant subset problem are strong-$*$ dense in the class of all
operators satisfying the bounds, as soon as the bounds do not force
power boundedness.
We also show that these counterexamples are nevertheless not typical,
in the sense of Baire category, when the bounds tend to infinity, and
that the orbits of all non-zero vectors can be dense along a set of
exponents which fails the arithmetic
condition characterising the approximation of operators along that set.
The proofs use a modification of the recent counterexample by the author, Calderaro, Noor and Reis to the Hilbert space invariant subset problem.
\end{abstract}


\section{Introduction}\label{intro}

\subsection{Preamble} 

The Hilbert space case of the invariant subspace problem and its two
variants, the hyperinvariant subspace problem and the invariant subset
problem, were probably the most famous open problems in operator
theory. All three have now been solved. The hyperinvariant subspace
problem was solved by OpenAI~\cite{OpenAI}, and the proof was then
revisited and simplified by M\"uller and Tomilov~\cite{MT}. The
invariant subspace problem was solved by Claude
(Anthropic)~\cite{Claude}. The first available detailed exposition of this
construction seems to be~\cite{B}, and the author is aware of other,
unpublished, accounts of the counterexample. Recent papers use the same construction. A very nice motivated
explanation of the construction was given by Tao~\cite{Tao}, who also
discusses the history of the problem, the early references and other
more recent papers. Finally, a Hilbert space 
counterexample to the invariant subset problem was obtained by the author, Calderaro, Noor and Reis in~\cite{BCNR}.

We do not attempt to survey the literature here, and we refer
to~\cite{Tao} and the references therein for the history of these problems. We only recall that, on Banach spaces, the invariant
subspace problem was solved negatively by Enflo and
Read~\cite{Enflo,Read84,Read85,Read89}, and that Read constructed an
operator on $\ell^1$ without non-trivial closed invariant
subsets~\cite{Read88}. On Hilbert space, partial results on the
invariant subset problem were obtained by Grivaux and
Roginskaya~\cite{GR08,GR}.

\subsection{Four questions}

A bounded operator $T$ on a Banach space is \emph{hypercyclic} if some
vector $x$ has a dense orbit $\{T^kx:k\ge0\}$. Hypercyclicity restricts
the norms of the powers. A dense orbit is
unbounded, so a hypercyclic operator $T$ is never power bounded. More
is true. For instance, $\sup_{k\ge1}\norm{T^{k^2}}=\infty$. Indeed,
suppose that $\norm{T^{k^2}}\le C$ for all $k\ge1$, where $C\ge1$. By
Lagrange's four-square theorem every positive integer is a sum of at
most four squares, and therefore $\norm{T^n}\le C^4$ for all $n\ge1$,
which is impossible if $T$ is hypercyclic. The same argument applies to the powers along any
set of exponents which, together with $0$ and $1$, forms an additive
basis of finite order. In this paper we show that this additive
obstruction is the only one, even for Hilbert space operators all of
whose non-zero vectors have dense orbits. These are the operators
without non-trivial closed invariant subsets.

In this paper, we continue the study of Hilbert space operators without
non-trivial closed invariant subsets. We show that such operators can
be given further properties, which concern the norms of their powers,
and that there are `many' of them. The results answer four questions.
\begin{itemize}
\item \emph{Which bounds on the powers are possible?} The additive
obstruction is exact. An operator without non-trivial closed invariant
subsets and with bounded powers along a set $E$ of exponents exists if
and only if $E\cup\{0,1\}$ is not an additive basis of finite order
(Theorem~\ref{thm:A}). The operator has a precise structure, and one
sequence of its powers gives the best possible norms along all the
exponents $qc_j+r$ (Theorem~\ref{thm:B}).
\item \emph{How dense are the examples?} Consider the class of all
operators which satisfy prescribed bounds $\norm{T^k}\le B_k$. It
contains an operator without non-trivial closed invariant subsets if
and only if $B_k>1$ for every $k$ and the bounds do not force power
boundedness (Corollary~\ref{completecor}). In that case such operators
are strong-$*$ dense in the class. They can be chosen with a strict
inequality at each exponent (Theorem~\ref{thm:E}), and with one common
margin when $\inf_kB_k>1$ (Theorem~\ref{thm:C}).
\item \emph{Which exponents can be used?} An arithmetic condition on a
set $F$ of exponents, which involves all the sets $qF+r$, characterises
the approximation of every element of the algebra generated by $T$ by
powers $T^c$ with $c\in F$ (Theorem~\ref{thm:D}). The quantifier over
the targets matters. For the density of the orbits of all non-zero
vectors along $F$ the dilations, $q\ge2$, are not needed
(Theorem~\ref{thm:G}), and the condition with $q=1$ alone characterises
the existence of one dense orbit along $F$
(Theorem~\ref{thm:F}(\ref{thmF:hc})).
\item \emph{What is typical?} A typical operator of the class is
hypercyclic, together with its adjoint. When the bounds tend to
infinity, a typical operator nevertheless has non-zero vectors which
are not hypercyclic, so that the operators without non-trivial closed
invariant subsets form a dense but meagre set (Theorem~\ref{thm:F}).
\end{itemize}
The precise statements are given in the rest of this introduction, in
the order of their proofs.

\subsection{Bounded powers along a set of exponents}

We begin with more definitions. Let $T$ be a bounded operator on a
Banach space. A vector $x$ is \emph{hypercyclic} for $T$ if its orbit
$\{T^kx:k\ge0\}$ is dense, and \emph{cyclic} if the linear span of the
orbit is dense. We call $T$ \emph{universally hypercyclic} if every
non-zero vector is hypercyclic for $T$. The closure of the orbit of $x$
is the smallest closed invariant set containing $x$. Hence the
counterexamples to the invariant subset problem are exactly the
universally hypercyclic operators. We write $S_n\sa S$ for strong-$*$
convergence, that is, strong convergence of both $S_n\to S$ and
$S_n^*\to S^*$.

As explained at the beginning of this introduction, a hypercyclic
operator cannot have bounded powers along a set of exponents which,
together with $0$ and $1$, forms an additive basis of finite order. The
definition is recalled below. We prove in this paper that this is the only obstruction. For a set $E$
of positive integers, there is a hypercyclic operator with bounded
powers along $E$ if and only if $E\cup\{0,1\}$ is not an additive basis
of finite order. Moreover, in that case there is always a universally
hypercyclic operator with bounded powers along $E$, and it can be given
several additional properties.

To state our first main result we need some notation. For
$E\subseteq\N=\{1,2,\ldots\}$ put
\[
 A=E\cup\{1\},\qquad \cB=E\cup\{0,1\},
\]
and let $\ell(k)=\ell_E(k)$ be the least number of elements of $A$,
repetitions allowed, with sum $k$. Put $\ell(0)=0$. We call $\ell(k)$
the \emph{additive length} of $k$. Since
$\norm{T^{j+k}}\le\norm{T^j}\norm{T^k}$, every operator satisfies
\begin{equation}\label{trivial}
 \norm{T^k}\le C_E(T)^{\ell(k)}\quad(k\ge0),\qquad
 C_E(T)=\max\Big\{1,\norm T,\sup_{a\in E}\norm{T^a}\Big\}.
\end{equation}
Hence boundedness on $E$ implies power boundedness as soon as $\ell$ is
bounded. Now $\ell(k)\le r$ means precisely that $k$ is a sum of $r$
elements of $\cB$, since a shorter sum can be padded with zeros. Thus
$\ell$ is bounded if and only if $\cB$ is an \emph{additive basis of
finite order}, which means that for some integer $r$ every non-negative
integer is a sum of $r$ elements of $\cB$.

Our first main result is the following. The equivalence of
(\ref{A:length}) and (\ref{A:unbounded}) is due to Vladimir M\"uller.

\begin{mainthm}[The alternative]\label{thm:A}
For $E\subseteq\N$ the following conditions are equivalent.
\begin{enumerate}[label=\textup{(\roman*)},ref=\roman*]
\item\label{A:length} The function $\ell=\ell_E$ is unbounded.
\item\label{A:unbounded} There is a bounded operator $T$ on $\ell^2$
with $\sup_{k\in E}\norm{T^k}<\infty$ and $\sup_{k\ge1}\norm{T^k}=\infty$.
\item\label{A:hc} Some hypercyclic operator on $\ell^2$ has uniformly
bounded powers on $E$.
\item\label{A:universal} For every $\varepsilon>0$ and every
non-decreasing $\Phi:\N\to[1,\infty)$ tending to infinity there is a
bounded operator $T$ on $\ell^2$ such that every non-zero vector is
hypercyclic for both $T$ and $T^*$,
\begin{equation}\label{env}
 \sup_{a\in E\cup\{1\}}\norm{T^a}<1+\varepsilon,\qquad
 \norm{T^k}\le(1+\varepsilon)\,\Phi(\ell(k))\quad(k\ge1),
\end{equation}
and, for each fixed $b\in\N$,
\begin{equation}\label{stability}
 T^k\sa0\quad\text{and}\quad\norm{T^k}\longrightarrow1
 \qquad\text{as }k\to\infty\text{ with }\ell(k)\le b .
\end{equation}
\end{enumerate}
\end{mainthm}

Thus, when $\ell$ is unbounded, we can keep $\norm{T^a}$ below
$1+\varepsilon$ on all of $A=E\cup\{1\}$ and make the bound on $\norm{T^k}$ grow
as slowly as we please with $\ell(k)$. At the same time every non-zero
vector has dense orbits under both $T$ and $T^*$. Some growth with
$\ell(k)$ is unavoidable, since a hypercyclic operator is not power
bounded.

Condition \eqref{stability} says more than boundedness on the sets
$\{k:\ell(k)\le b\}$. Along each of them the powers tend to zero in the
strong-$*$ topology and their norms tend to one. For finite $E$,
including $E=\varnothing$, each of these sets is finite and
\eqref{stability} is vacuous. For infinite $E$ it is already a
convergence statement along $E$ when $b=1$. For instance, when $E$
consists of the powers of two, $\ell(k)$ is the number of ones in the
binary expansion of $k$, because carrying two equal summands never
increases the number of terms. Thus \eqref{stability} applies along any
sequence of exponents tending to infinity with a bounded number of
binary ones, although the full set of powers is of course unbounded.

The implications
$(\ref{A:universal})\Rightarrow(\ref{A:hc})\Rightarrow(\ref{A:unbounded})
\Rightarrow(\ref{A:length})$ are immediate, because a dense orbit is
unbounded and \eqref{trivial} gives power boundedness when $\ell$ is
bounded. The proofs of the implications
$(\ref{A:length})\Rightarrow(\ref{A:unbounded})$ and
$(\ref{A:length})\Rightarrow(\ref{A:hc})$ are short as well. The
first follows from an explicit weighted shift for which \eqref{trivial}
is an equality at every exponent. This argument was shown to the author
and to Sophie Grivaux by Vladimir M\"uller some time ago, in a private
communication about Jamison sequences (see \cite{BDG}). The second follows from the adjoint of this shift, which
is hypercyclic (Section~\ref{statements}). These shifts have many
invariant subspaces. The implication
$(\ref{A:length})\Rightarrow(\ref{A:universal})$ is proved in
Sections~\ref{plan}--\ref{limit}.

The implication
$(\ref{A:hc})\Rightarrow(\ref{A:universal})$ shows that there are
'many' Hilbert space counterexamples to the invariant subset problem, in
the following sense. As soon as some hypercyclic operator has bounded
powers along $E$, so does some universally hypercyclic operator, whose
adjoint is universally hypercyclic as well.

\subsection{Finer structure}

Write $\A(T)$ for the norm-closed unital algebra generated by $T$
and $\dd$ for the closed unit disc.

Without conditions on the powers other than $\norm T<1+\varepsilon$,
operators for which every non-zero vector is hypercyclic for both $T$
and $T^*$ were constructed in \cite{BCNR}. More precisely,
\cite[Theorem~A]{BCNR} gives such an operator on $\ell^2$ whose
spectrum and essential spectrum are $\dd$ and whose powers approximate
every element of $\A(T)$ with the best possible limiting norms. In the
present terminology this is the case $E=\varnothing$ of
Theorem~\ref{thm:A}(\ref{A:universal}), without the growth bound in
\eqref{env}, together with properties (\ref{B:spec}) and (\ref{B:opt})
of Theorem~\ref{thm:B} below. Our proofs of cyclicity, of the passage
from polynomials to powers and of the spectral assertion follow
\cite[Propositions~5.5--5.7]{BCNR} closely.

The new feature is the control of infinitely many powers. In
\cite{BCNR} the weights along each row of the construction are
geometric, and consequently $\sup_j\norm{T^{2^j}}=\infty$ for every
operator constructed there (Remark~\ref{dyadicremark}). By contrast, for
the powers of two Theorem~\ref{thm:A} gives $T^{2^j}\sa0$ and
$\norm{T^{2^j}}\to1$. Thus the following are new: the bounds
\eqref{env} on all the powers, where already for $E=\varnothing$ the
growth bound says that the norms $\norm{T^k}$ can grow arbitrarily
slowly; the stability property \eqref{stability}; the optimal norms
along the exponents $qc_j+r$ in property (\ref{B:opt}) of
Theorem~\ref{thm:B}, and property (\ref{B:basis}) of that theorem; and
Theorems~\ref{thm:C}--\ref{thm:G} below.

The operator of Theorem~\ref{thm:A} can be described rather precisely.

\begin{mainthm}[Finer structure]\label{thm:B}
In Theorem~\textup{\ref{thm:A}(\ref{A:universal})} the operator $T$ can be
chosen with the following additional properties.
\begin{enumerate}[label=\textup{(\alph*)},ref=\alph*]
\item\label{B:spec} $\sigma_{\ess}(T)=\sigma(T)=\dd$.
\item\label{B:opt} For every $Q\in\A(T)$ there is a strictly increasing
sequence $(c_j)$ with
\begin{equation}\label{optimal}
 T^{c_j}\sa Q,\qquad
 \lim_{j\to\infty}\norm{T^{c_j}}=\max\{1,\norm Q\}.
\end{equation}
The sequence can be chosen so that, moreover, for all integers
$q\ge1$ and $r\ge0$,
\begin{equation}\label{affopt}
 T^{qc_j+r}\sa T^rQ^q,\qquad
 \lim_{j\to\infty}\norm{T^{qc_j+r}}=\max\{1,\norm{T^rQ^q}\}.
\end{equation}
\item\label{B:basis} There is a unit vector $e_0$ such that Gram--Schmidt
orthonormalisation of the orbit $(T^je_0)_{j\ge0}$ gives an orthonormal
basis $(f_j)_{j\ge0}$ of the space. There is a set
$\Fexc\subseteq\N_0$ of exceptional indices such that
\[
 T^je_0=\norm{T^je_0}f_j,\qquad Tf_j=w_jf_{j+1},\qquad w_j>0
 \qquad(j\notin\Fexc),
\]
where $w_j\to1$ as $j\to\infty$ outside $\Fexc$. Given any
non-decreasing $\Psi:\N\to[1,\infty)$ tending to infinity, we can arrange
that $\#(\Fexc\cap[0,N])\le\Psi(N)$ for all sufficiently large $N$.
\end{enumerate}
\end{mainthm}

By (\ref{B:opt}), the powers of $T$ approximate every operator in
$\A(T)$ with the best possible limiting norms. Indeed,
$\norm{T^k}\ge1$ for every $k$ by (\ref{B:spec}), and the norm is lower
semicontinuous for strong convergence. The convergence in
\eqref{affopt} follows from \eqref{optimal}, because multiplication is
jointly continuous on bounded sets for the strong-$*$ topology. The
point of \eqref{affopt} is that the norms are again the best possible,
for all $q$ and $r$ along one and the same sequence. The same sequences give
$(T^*)^{c_j}\sa Q^*$ with the same norms, so the powers of $T^*$
approximate every element of $\A(T^*)$ in the same optimal way. Since
the polynomials in $T$ belong to $\A(T)$, property (\ref{B:opt}) is
also the link between cyclic and hypercyclic vectors.

By (\ref{B:basis}), outside an arbitrarily sparse set of indices each
orbit vector $T^je_0$ is orthogonal to all its predecessors, and $T$
acts on $f_j$ as a weighted shift with weights close to one. In other
words, the matrix of $T$ in the basis $(f_j)$ is upper Hessenberg, and
its columns with index outside $\Fexc$ have a single non-zero entry
$w_j$, on the first subdiagonal. Note that the set $\Fexc$ is \emph{sparse} in
the sense of its counting function, but it is always \emph{thick}, that is, it
contains arbitrarily long intervals (Remark~\ref{longintervals}).

\subsection{Arbitrary bounds and density}

Theorem~\ref{thm:A} concerns bounds of the special form
$\norm{T^k}\le C^{\ell_E(k)}$ with $C\ge1$, which by \eqref{trivial} are
exactly the bounds forced by $\sup_{a\in A}\norm{T^a}\le C$. Our third result
treats an arbitrary sequence of bounds. It shows that, as soon as the
bounds do not force power boundedness, operators of the kind described
in Theorems~\ref{thm:A} and~\ref{thm:B} are not merely present in the
corresponding class but \emph{dense} in it.

Fix a separable infinite-dimensional complex Hilbert space $\cL$, and
let $B=(B_k)_{k\ge1}$ be a sequence of finite real numbers with
\[
 B_*:=\inf_{k\ge1}B_k>1 .
\]
Consider the class of all operators on $\cL$ which satisfy the
prescribed bounds,
\[
 \cC_B=\{S\in B(\cL):\norm{S^k}\le B_k\ \text{for all }k\ge1\},
\]
and let $\cU_B$ consist of the operators $T$ on $\cL$ for which every
non-zero vector is hypercyclic for both $T$ and $T^*$ and
\[
 \sup_{k\ge1}\frac{\norm{T^k}}{B_k}<1 .
\]
Thus $\cU_B\subseteq\cC_B$, and the members of $\cU_B$ satisfy all the
bounds with a uniform margin. The bounds $B_k$ interact. Since
$\norm{T^{i+j}}\le\norm{T^i}\norm{T^j}$, an operator in $\cC_B$
satisfies $\norm{T^k}\le\pi_k$ for every $k\ge1$, where
\begin{equation}\label{effective}
 \pi_k=\min\left\{\prod_{a=1}^s B_{j_a}:
 s\ge1,\ j_a\in\N,\ \sum_{a=1}^s j_a=k\right\}\qquad(k\ge1)
\end{equation}
is the least product of the $B_j$ over all decompositions of $k$ into
positive summands. We call the $\pi_k$ the \emph{effective bounds}.
Conversely $\pi_k\le B_k$, so the sequences $B$ and $\pi$ define the
same class $\cC_B=\cC_\pi$, and also the same subclass
$\cU_B=\cU_\pi$ (Lemma~\ref{effectivelemma}).

\begin{mainthm}[Density]\label{thm:C}
Let $B=(B_k)_{k\ge1}$ be a sequence of finite real numbers with
$\inf_kB_k>1$. The following conditions are equivalent.
\begin{enumerate}[label=\textup{(\roman*)},ref=\roman*]
\item\label{C:pi} $\sup_{k\ge1}\pi_k=\infty$.
\item\label{C:unbounded} $\cC_B$ contains an operator which is not power
bounded.
\item\label{C:hc} $\cC_B$ contains an operator $T$ such that every
non-zero vector is hypercyclic for both $T$ and $T^*$.
\item\label{C:dense} $\cU_B$ is strong-$*$ dense in $\cC_B$.
\end{enumerate}
Moreover, when these conditions hold, the following refinement is
valid. Let $\Psi:\N\to[1,\infty)$ be non-decreasing and tend to
infinity, and let $\cU_B(\Psi)$ be the set of the operators
$T\in\cU_B$ which have properties
\textup{(\ref{B:spec})--(\ref{B:basis})} of Theorem~\textup{\ref{thm:B}},
with this $\Psi$, and which satisfy
\begin{equation}\label{pistability}
 T^k\sa0\quad\text{and}\quad\norm{T^k}\longrightarrow1
 \qquad\text{as }k\to\infty\text{ along any sequence on which }\pi_k
 \text{ is bounded},
\end{equation}
and
\begin{equation}\label{sqrtbound}
 \sup_{k\ge1}\frac{\norm{T^k}}{\sqrt{\pi_k}}<\infty .
\end{equation}
Then $\cU_B(\Psi)$ is still strong-$*$ dense in $\cC_B$.
\end{mainthm}

Theorem~\ref{thm:C} leaves only two possibilities. Either the bounds
force power boundedness, and then $\cC_B$ contains no hypercyclic
operator at all. Or they do not, and then every operator satisfying the
bounds is a strong-$*$ limit of operators which satisfy them with a
margin and for which every non-zero vector is hypercyclic, for the
operator and for its adjoint. This is a second, and stronger, sense in
which there are many counterexamples to the invariant subset problem.
The strong-$*$ topology is metrisable on
$\cC_B$, so these limits are limits of sequences. By \eqref{sqrtbound}
the approximating operators can moreover be chosen with
$\norm{T^k}/\pi_k\to0$ along every sequence on which $\pi_k\to\infty$.
The hypothesis $\inf_kB_k>1$ is necessary for $\cU_B$ to be non-empty,
and $\cU_B$, although dense, is a meagre subset of $\cC_B$
(Remarks~\ref{hypothesisremark} and~\ref{meagre}).
Theorems~\ref{thm:E} and~\ref{thm:F} below return to these two
points.

The link with Theorem~\ref{thm:A} is the following. Let $E\subseteq\N$
and $C>1$, and take $B_k=C^{\ell_E(k)}$. Then $\pi_k=B_k$ by the
subadditivity of $\ell_E$, the class $\cC_B$ consists of the operators
with $\sup_{a\in A}\norm{S^a}\le C$ by \eqref{trivial}, and
condition~(\ref{C:pi}) says that $\ell_E$ is unbounded. In this case
the equivalence of (\ref{C:pi})--(\ref{C:dense}) upgrades the
alternative of Theorem~\ref{thm:A} from existence to density, and
\eqref{pistability} is \eqref{stability}.

The equivalence of (\ref{C:pi}) and (\ref{C:unbounded}) is elementary
and again uses a weighted shift (Section~\ref{statements}). The
implications
$(\ref{C:dense})\Rightarrow(\ref{C:hc})\Rightarrow(\ref{C:unbounded})$
hold because $0\in\cC_B$ and a dense orbit is unbounded. The main content of
the theorem is
$(\ref{C:pi})\Rightarrow(\ref{C:dense})$ together with its refinement.

Our next main result concerns the exponents of the approximating powers
in \eqref{optimal}. It characterises the countable families of sets of
exponents in which these powers can be chosen.

\begin{mainthm}[Prescribed exponents]\label{thm:D}
Let $B$ and $\Psi$ be as in Theorem~\textup{\ref{thm:C}}, and let
$(F_i)_{i\in I}$ be a non-empty finite or countable family of non-empty
subsets of $\N$. The following conditions are equivalent.
\begin{enumerate}[label=\textup{(\roman*)},ref=\roman*]
\item\label{D:affine} For all $i\in I$, $q\in\N$ and $r\in\N_0$,
\begin{equation}\label{piaffine}
 \sup_{c\in F_i}\pi_{qc+r}=\infty .
\end{equation}
\item\label{D:dense} The operators $T\in\cU_B(\Psi)$ with the following
property are strong-$*$ dense in $\cC_B$: for every $i\in I$ and every
$Q\in\A(T)$, the sequence $(c_j)$ of
Theorem~\textup{\ref{thm:B}(\ref{B:opt})} can be chosen in $F_i$.
\item\label{D:some} Some operator $T\in\cC_B$ has the following
property: for every $i\in I$ there is an unbounded set
$\Lambda_i\subseteq(0,\infty)$ such that each $\lambda I$,
$\lambda\in\Lambda_i$, is the strong limit of a sequence $(T^{c_j})$
with all $c_j$ in $F_i$.
\end{enumerate}
Moreover, for every operator $T$ as in \textup{(\ref{D:dense})} the sets
$\{T^cx:c\in F_i\}$ and $\{(T^*)^cx:c\in F_i\}$ are dense for every
non-zero vector $x$ and every $i\in I$.
\end{mainthm}

Condition \eqref{piaffine} implies condition~(\ref{C:pi}) of
Theorem~\ref{thm:C}. For $B_k=C^{\ell_E(k)}$ it reads
$\sup_{c\in F_i}\ell_E(qc+r)=\infty$. For instance, when $E$ is the set
of powers of two, the set $\{2^j(2^j-1):j\ge1\}$ has this property and
the set $\{2^j-1:j\ge1\}$ does not (Example~\ref{exampleF}).

In Theorem~\ref{thm:D} the family $(F_i)_{i\in I}$ is fixed first, and
the dense set of operators depends on it. The conclusion cannot hold
simultaneously for all the sets satisfying \eqref{piaffine}
(Remark~\ref{orderremark}). The implication
$(\ref{D:some})\Rightarrow(\ref{D:affine})$ shows that \eqref{piaffine}
is necessary even for a single operator in $\cC_B$ and for the
approximation of an unbounded family of positive scalar multiples of
the identity alone. Property \eqref{affopt} shows how the condition
arises. Along a sequence $(c_j)$ as in that property for
$Q=\lambda I$, the norms of $T^{qc_j+r}$ tend to
$\max\{1,\lambda^q\norm{T^r}\}$.

\subsection{Bounds without a margin, typical operators and orbits along a set}
\label{complements}

Theorems~\ref{thm:C} and~\ref{thm:D} leave three points open, and our
last three results address them. The first point is the hypothesis
$\inf_kB_k>1$. It is necessary for a uniform margin
(Remark~\ref{hypothesisremark}), but not for the existence of
counterexamples in $\cC_B$. A strict inequality at each exponent is
always possible.

\begin{mainthm}[Bounds without a margin]\label{thm:E}
Let $B=(B_k)_{k\ge1}$ be a sequence of finite real numbers with
$B_k>1$ for every $k$, and suppose that $\sup_{k\ge1}\pi_k=\infty$. Let
$\Psi:\N\to[1,\infty)$ be non-decreasing and tend to infinity, and let
$(F_i)_{i\in I}$ be an empty, finite or countable family of non-empty
subsets of $\N$ satisfying \eqref{piaffine}. The operators $T$ on $\cL$
with the following properties are strong-$*$ dense in $\cC_B$.
\begin{enumerate}[label=\textup{(\alph*)},ref=\alph*]
\item\label{thmE:hc} Every non-zero vector is hypercyclic for both $T$
and $T^*$.
\item\label{thmE:bounds} $1<\norm{T^k}<\pi_k$ for every $k\ge1$, and
\begin{equation}\label{littleo}
 \lim_{k\to\infty}\frac{\log\norm{T^k}}{\log\pi_k}=0 .
\end{equation}
\item\label{thmE:more} $T$ satisfies \eqref{pistability}, it has
properties \textup{(\ref{B:spec})--(\ref{B:basis})} of
Theorem~\textup{\ref{thm:B}} with this $\Psi$, and for every $i\in I$
and every $Q\in\A(T)$ the sequence $(c_j)$ of
Theorem~\textup{\ref{thm:B}(\ref{B:opt})} can be chosen in $F_i$.
\end{enumerate}
\end{mainthm}

Since $u^t-1\le t(u-1)$ for $u>1$ and $0<t<1$, the limit
\eqref{littleo} implies that $(\norm{T^k}-1)/(\pi_k-1)\to0$. Thus the
norms of the powers are small compared with the effective bounds both
where $\pi_k$ is large and where it is close to one.

If $\inf_kB_k>1$, then \eqref{littleo} and the strict inequalities in
(\ref{thmE:bounds}) give $\sup_k\norm{T^k}/\pi_k<1$ and
\eqref{sqrtbound}. In this case Theorem~\ref{thm:E} produces a dense
subset of $\cU_B(\Psi)$. It therefore contains the implications
$(\ref{C:pi})\Rightarrow(\ref{C:dense})$ of Theorem~\ref{thm:C} and
$(\ref{D:affine})\Rightarrow(\ref{D:dense})$ of Theorem~\ref{thm:D},
with $\sqrt{\pi_k}$ improved to $\pi_k^{o(1)}$. If $\inf_kB_k=1$, the
set $\cU_B$ is empty, and Theorem~\ref{thm:E} shows that $\cC_B$
nevertheless contains a dense set of operators for which every non-zero
vector is hypercyclic. Together with the elementary remarks of
Section~\ref{statements} this gives a complete description. For an
arbitrary sequence $B$ of positive real numbers, the class $\cC_B$
contains an operator for which every non-zero vector is hypercyclic if
and only if $B_k>1$ for every $k$ and $\sup_k\pi_k=\infty$
(Corollary~\ref{completecor}).

The second point concerns Baire category. The class $\cC_B$ is a Polish
space for the strong-$*$ topology, and three sets of operators have to
be distinguished. The operators $T$ such that $T$ and $T^*$ are
hypercyclic form a comeagre set. For the closed ball, that is, for
$B_k=C^k$, this is known~\cite{GMM}. At the other extreme, the dense
set of operators given by Theorem~\ref{thm:E} is always meagre, because
its members satisfy $\norm T<B_1$, whereas a typical operator in
$\cC_B$ has norm $B_1$ (Remark~\ref{threesets}). Between the two lies
the set of all the operators in $\cC_B$ for which every non-zero vector
is hypercyclic, with no condition on the norms of the powers or on the
adjoint. These are the counterexamples to the invariant subset problem
in $\cC_B$. They form a meagre set when the bounds tend to infinity.

\begin{mainthm}[Typical operators]\label{thm:F}
Let $B=(B_k)_{k\ge1}$ be a sequence of finite real numbers with
$B_k>1$ for every $k$, and suppose that $\sup_{k\ge1}\pi_k=\infty$.
\begin{enumerate}[label=\textup{(\alph*)},ref=\alph*]
\item\label{thmF:hc} Let $F\subseteq\N$ be non-empty. Some operator
$T\in\cC_B$ has a vector $x$ whose orbit $\{T^cx:c\in F\}$ along $F$ is
dense if and only if
\begin{equation}\label{qone}
 \sup_{c\in F}\pi_{c+r}=\infty\qquad(r\ge0).
\end{equation}
In that case the operators $T\in\cC_B$ such that both $T$ and $T^*$
have dense orbits along $F$ form a comeagre subset of $\cC_B$. In
particular, the operators $T\in\cC_B$ such that both $T$ and $T^*$ are
hypercyclic form a comeagre subset of $\cC_B$.
\item\label{thmF:escape} There is a comeagre subset of $\cC_B$ all of
whose members $T$ have the following property. For every sequence
$(a_k)_{k\ge1}$ of positive numbers with $a_k/\pi_k\to0$ there is a
closed infinite-dimensional subspace $L$ of $\cL$ such that
\begin{equation}\label{escape}
 \lim_{k\to\infty}\ \inf_{x\in L,\ \norm x=1}\
 \frac{\min\{\norm{T^kx},\norm{(T^*)^kx}\}}{a_k}=\infty .
\end{equation}
\item\label{thmF:meagre} If $B_k\to\infty$ as $k\to\infty$, or
equivalently $\pi_k\to\infty$, the operators in $\cC_B$ for which every
non-zero vector is hypercyclic form a meagre subset of $\cC_B$.
\end{enumerate}
\end{mainthm}

Condition \eqref{qone} is the part of \eqref{piaffine} with $q=1$.
Thus (\ref{thmF:hc}) characterises the sets of exponents along which
some operator in $\cC_B$ has a dense orbit, and along such a set a
typical operator has one. The proof of (\ref{thmF:hc}) does not use the
coupled-block construction.

Assertion (\ref{thmF:meagre}) applies, for instance, to $B_k=C^k$ with
$C>1$, in which case $\cC_B$ is the closed ball of radius $C$, and to
$B_k=C^{\ell_E(k)}$ with $E$ finite. In these classes the
counterexamples to the invariant subset problem are dense but not
typical. A typical operator is hypercyclic, together with its adjoint,
and by \eqref{escape} with $a_k=1$ it has a closed infinite-dimensional
subspace on whose unit sphere the orbits tend to infinity in norm,
uniformly. When $\pi$ is unbounded but does not tend to infinity, as
for $B_k=C^{\ell_E(k)}$ when $E$ is infinite and $\ell_E$ is unbounded,
for instance when $E$ is the set of powers of two, property
\eqref{escape} does not prevent an orbit from being dense, and our
argument gives no information on the category of the set in
(\ref{thmF:meagre}).

The third point concerns the last assertion of Theorem~\ref{thm:D}. By
that theorem, condition \eqref{piaffine} is sufficient for the
existence of operators in $\cC_B$ such that the orbits of all non-zero
vectors are dense along each $F_i$. It is necessary for the
approximation of every $Q\in\A(T)$, and even of an unbounded family of
positive scalar multiples of the identity, by sequences of powers with
exponents in $F_i$. It is not necessary for the density of the orbits.

\begin{mainthm}[Orbits along a set of exponents]\label{thm:G}
For every $C>1$ there are an operator $T$ on $\ell^2$ with $\norm T<C$
and an infinite set $F\subseteq\N$ with the following properties.
\begin{enumerate}[label=\textup{(\alph*)},ref=\alph*]
\item\label{thmG:orbits} For every non-zero vector $x$ the sets
$\{T^cx:c\in F\}$ and $\{(T^*)^cx:c\in F\}$ are dense in $\ell^2$.
\item\label{thmG:dilates} $\norm{T^{2c}}<C$ and $\norm{T^{3c}}<C$ for
every $c\in F$, and for each integer $q\ge2$ we have
$\norm{T^{qc}}\to1$ as $c\to\infty$ in $F$.
\end{enumerate}
Consequently, if $E=\{2c:c\in F\}\cup\{3c:c\in F\}$ and
$B_k=C^{\ell_E(k)}$, then $\norm{T^k}\le B_k$ for every $k\ge1$ and
$\sup_k\pi_k=\infty$, whereas
\begin{equation}\label{noaffine}
 \sup_{c\in F}\pi_{qc+r}<\infty\qquad(q\ge2,\ r\ge0).
\end{equation}
\end{mainthm}

Thus the orbits of all non-zero vectors under $T$ and under $T^*$ are
dense along $F$, although $F$ fails \eqref{piaffine} for every
$q\ge2$. So the dilations in \eqref{piaffine} are not necessary, in
general, for the density of these orbits. The part of \eqref{piaffine}
with $q=1$ is necessary, already for one dense orbit
(Theorem~\ref{thm:F}(\ref{thmF:hc})). Theorem~\ref{thm:G} does not
assert that this part is sufficient for a prescribed set $F$, since
the set $F$ of the theorem is constructed together with $T$
(Remark~\ref{qoneremark}). The operator of Theorem~\ref{thm:G} is
obtained from polynomials $p$ such that $p(T)x$ approximates a given
vector while $p(T)^2$ and $p(T)^3$ are small in norm.

\subsection{The coupled-block method}

Recall that $T$ is universally hypercyclic precisely when its only
non-empty closed invariant sets are $\{0\}$ and the whole space.
Similarly, every non-zero vector is cyclic for $T$ precisely when $T$
has no non-trivial closed invariant subspace, because the closed linear
span of the orbit of $x$ is the smallest closed invariant subspace
containing $x$.

Our starting point is the Hilbert space coupled-block construction
of \cite{Claude}, explained in \cite{B}, and its adaptation to
hypercyclicity in \cite{BCNR}. The operator is a limit of finite
nilpotent matrices, each obtained from the preceding one by one of two
operations. At a \emph{separation} step one embeds the old
space diagonally in two mutually orthogonal copies. A suitably scaled
power of the new matrix acts approximately as $-t$ on one copy and
as $t$ on the other, where $t$ is the old matrix. Its square and its
product with the one-step operator separate the two copies of $t^2$.
Averaging then yields cyclicity at every non-zero vector. At a
\emph{conversion} step one power of the new matrix acts approximately
as a prescribed polynomial of $t$. The approximation also holds for
adjoints. In the limit this turns polynomials in $T$ into limits of
powers of $T$, and hence cyclic vectors into hypercyclic ones.

Controlling an infinite set of powers requires an additional estimate.
At each stage, if $d$ and $d'$ are the old and new dimensions, we
control \emph{every} $k$ in $[d,d')$ with $\ell(k)\le b$, for a
threshold $b$ chosen at that stage. The comparison estimates for the
first $d$ powers by themselves give no such conclusion.

We construct the new matrix in the form
\[
             S=XF_{Rc}X^{-1},\qquad X=Y\oplus\gamma W ,
\]
where $F_{Rc}$ is a truncated shift. The finite matrix $Y$ implements
the coupling. The positive diagonal $W$ is determined by an explicit
regularisation of $\ell$ and is repeated on each row. This arrangement
separates the choice of $Y$ and the bound on all powers from the
subsequent choice of $b$ and the row length $c$.
The columns of $X$ are the successive images, under the new matrix, of
its cyclic vector, and the cyclic vector is preserved by every
embedding. Thus the whole construction is described by a single orbit,
and the weights in Theorem~\ref{thm:B} are read off from it.

Two features of the construction give Theorems~\ref{thm:C}
and~\ref{thm:D}. First, it
uses the additive length only through its subadditivity, so that
$\ell_E$ may be replaced by the function
$\lceil\log\pi_k/\log\pi_1\rceil$, which measures the effective bounds
on a logarithmic scale. Secondly, the tower may start from an
\emph{arbitrary} finite nilpotent matrix with a cyclic vector, and the
limit operator stays close to this matrix on its space, for the
operator and for its adjoint. The two theorems then follow by
showing that such matrices, satisfying the bounds with a margin,
approximate every member of $\cC_B$.

Theorems~\ref{thm:E} and~\ref{thm:G} require two variants of the
extension step. For Theorem~\ref{thm:E} the diagonal depends on the
row and is built from the real-valued function
$\log\pi_k/\log\pi_1$, without rounding, and the tolerances of the
later steps are chosen so that finitely many strict inequalities are
preserved. For Theorem~\ref{thm:G} the two groups of a separation step
have different sizes, and the old space is embedded in the two copies
with unequal weights. Theorem~\ref{thm:F} is proved by Baire category arguments which do not
use the construction.

\subsection{Organisation}

Section~\ref{statements} is elementary. It introduces the two
subadditive functions which drive the construction, proves the easy
implications of Theorems~\ref{thm:A} and~\ref{thm:C}, and isolates a
necessary condition for approximation along a set of exponents.

Sections~\ref{plan}--\ref{limit} contain the construction, carried out
for an arbitrary unbounded subadditive length. Section~\ref{plan} is an
informal overview with a table of notation. Section~\ref{profile}
constructs the diagonal from the length. Section~\ref{finite} states
and proves the extension step. Section~\ref{tests} contains the
polynomial estimates for the averaging argument. Section~\ref{limit}
passes to the limit. Its results are collected in
Theorem~\ref{tower}, which contains Theorems~\ref{thm:A}
and~\ref{thm:B}.

Section~\ref{density} proves Theorems~\ref{thm:C} and~\ref{thm:D}. It
uses Sections~\ref{plan}--\ref{limit} only through the statement of
Theorem~\ref{tower}.

Sections~\ref{nomargin}, \ref{category} and~\ref{orbitsec} prove
Theorems~\ref{thm:E}, \ref{thm:F} and~\ref{thm:G} respectively.
Sections~\ref{nomargin} and~\ref{orbitsec} return to the construction
and describe the changes which are needed. Section~\ref{category} is
independent of the construction.

\smallskip
\noindent\textit{How to read the paper.}
A reader who wants the main ideas first may read
Sections~\ref{statements} and~\ref{plan}, then the statements of
Proposition~\ref{finiteprop} and Theorem~\ref{tower}, and then
Section~\ref{density}. Apart from Corollary~\ref{finitecor}, which
combines them, Sections~\ref{profile} and~\ref{finite} are independent
of each other, except that Section~\ref{finite} uses
Definition~\ref{protect}.
Section~\ref{tests} uses only the statement of
Proposition~\ref{finiteprop} and the elementary estimate \eqref{Dk}.
In Sections~\ref{plan}--\ref{limit} the arithmetic of $\ell$ enters only
in Section~\ref{profile}. A second construction of profiles is given in
Section~\ref{nomargin}.

\subsection{Conventions}\label{conventions}

Operators are bounded and linear, and spaces are complex. Inner
products are linear in the first variable. We write
$\N=\{1,2,\ldots\}$ and $\N_0=\N\cup\{0\}$. The supremum of an empty
family of norms is zero, and the infimum of an empty set of real
numbers is $+\infty$. For an operator $A$ we put $A^0=I$, also when
$A=0$. For a polynomial $p=\sum_ip_iz^i$ we put
$|p|_1=\sum_i|p_i|$. Write $(\bu_i)_{0\le i<n}$ and $(\bu_i)_{i\ge0}$
for the canonical bases of $\C^n$ and $\ell^2(\N_0)$ respectively.
The truncated forward shift $F_n$ on $\C^n$ is given by
\[
 F_n\bu_i=\bu_{i+1}\quad(0\le i<n-1),\qquad F_n\bu_{n-1}=0 .
\]
We use $\deg 0=-\infty$. We write $r(T)$ for the spectral radius, and
$\sigma(T)$ and $\sigma_{\ess}(T)$ for the spectrum and the essential
spectrum, that is, the set of $\zeta\in\C$ such that $T-\zeta I$ is not
Fredholm. For an operator $T$ on a Hilbert
space, $T^*$ is the Hilbert space adjoint.
Gram--Schmidt orthonormalisation of a sequence $(g_j)$ of linearly
independent vectors is normalised so that $f_j$ is the unit
vector in $\spn\{g_0,\ldots,g_j\}$ which is orthogonal to
$g_0,\ldots,g_{j-1}$ and satisfies $\ip{g_j}{f_j}>0$.

\section{Lengths, effective bounds and the elementary implications}\label{statements}

This section is elementary. It introduces the functions which measure
how expensive an exponent is, proves the implications of
Theorems~\ref{thm:A} and~\ref{thm:C} which do not need the
construction, and records a simple necessary condition for
approximation by powers along a set of exponents.

\subsection{Length functions}

The construction of Sections~\ref{plan}--\ref{limit} uses the additive
length only through the following properties.

\begin{definition}\label{lengthdef}
A \emph{length function} is a function $\ell:\N_0\to\N_0$ such that
\begin{equation}\label{generalcost}
 \ell(0)=0,\qquad \ell(1)=1,\qquad
 \ell(k)\ge1\quad(k\ge1),\qquad
 \ell(i+j)\le\ell(i)+\ell(j)\quad(i,j\ge0).
\end{equation}
Its set of \emph{letters} is $A=\{a\ge1:\ell(a)=1\}$.
\end{definition}

Every length function satisfies
\begin{equation}\label{subadd}
 \ell(k)\le k\quad(k\ge0),\qquad 1\in A .
\end{equation}
We shall use two length functions. The first is the additive length of
the introduction. The second, defined in Section~\ref{effsec}, encodes
an arbitrary sequence of bounds.

\smallskip
\noindent\textit{The additive length.}
Fix $E\subseteq\N$ and put $A=E\cup\{1\}$ and
$\cB=A\cup\{0\}=E\cup\{0,1\}$. The \emph{additive length} of an integer
$k\ge0$ is
\[
 \ell_E(0)=0,\qquad
 \ell_E(k)=\min\{r\ge1:k=a_1+\cdots+a_r,\ a_i\in A\}\quad(k\ge1).
\]
Repetitions are allowed. Concatenating representations shows that
$\ell_E$ is subadditive. Hence $\ell_E$ is a length function, and its
set of letters is $A$. For $r\ge1$ let $r\cB$ denote the sumset of $r$
copies of $\cB$. Following the additive number theory literature (see for instance \cite[p.~260]{Nathanson}), we call a subset
of $\N_0$ an \emph{additive basis of order $r$} if its $r$-fold sumset
equals $\N_0$. Since $0\in\cB$ allows padding,
\begin{equation}\label{padding}
 k\in r\cB\quad\Longleftrightarrow\quad\ell_E(k)\le r .
\end{equation}
In particular
\[
 \ell_E\text{ is bounded}\quad\Longleftrightarrow\quad
 \cB\text{ is an additive basis of finite order.}
\]

\begin{remark}[Two classical viewpoints]\label{viewpoints}
The minimum-summand argument goes back to E.~Wirsing, as
reported by Deshouillers \cite[Crit\`ere~1, p.~18-02]{Des}.
In our notation, $\cB$ fails to be a basis precisely when some
finite-valued non-negative subadditive function on $\N_0$ is
bounded on $E$ and unbounded on $\N_0$. Indeed $\ell_E$ itself
works in one direction. In the other, a bound on $E$ extends to
$A$ by including the value at $1$, and hence to every sum of a
bounded number of elements of $A$. Adjoining $1$ matters here.
For example $2\N\cup\{0\}$ is not a basis, although a subadditive
function bounded on the even integers is bounded also on the odd
integers by adding its value at $1$.

Estimate \eqref{trivial} is the additive instance of the semigroup
viewpoint in Pisier \cite[p.~6]{Pisier}. The unital semigroup is
$(\N_0,+)$, the generating set is $\cB$ and the representation sends
$k$ to $T^k$.
\end{remark}

\subsection{Weighted shifts with prescribed power norms}\label{semigroup}

The elementary implications of Theorems~\ref{thm:A} and~\ref{thm:C}
rest on one computation.

\begin{lemma}[Shifts realising submultiplicative sequences]\label{shiftlemma}
Let $(\pi_k)_{k\ge0}$ be positive numbers with $\pi_0=1$ and
$\pi_{j+k}\le\pi_j\pi_k$ for all $j,k\ge0$. The weighted shift $W$ on
$\ell^2(\N_0)$ given by
\begin{equation}\label{shiftw}
 W\bu_j=\frac{\pi_{j+1}}{\pi_j}\,\bu_{j+1}\qquad(j\ge0)
\end{equation}
is bounded, and $\norm{W^k}=\norm{W^k\bu_0}=\pi_k$ for every $k\ge0$.
\end{lemma}

\begin{proof}
The weights are at most $\pi_1$, so $W$ is bounded. The products of the
weights telescope, so $W^k\bu_j=(\pi_{j+k}/\pi_j)\,\bu_{j+k}$, and the
images of distinct basis vectors under $W^k$ are orthogonal. Hence
\[
 \norm{W^k}=\sup_{j\ge0}\frac{\pi_{j+k}}{\pi_j}=\pi_k ,
\]
with the supremum attained at $j=0$.
\end{proof}

Equivalently, a function $g:\N_0\to[0,\infty)$ with $g(0)=0$ is
subadditive if and only if $g(k)=\log\norm{W^k}$, $k\ge0$, for some
bounded operator $W$ on $\ell^2(\N_0)$. The lemma with $\pi_k=\exp g(k)$
gives one implication, and submultiplicativity of the norm gives the
other.

When the sequence is unbounded, the adjoint of the shift is already
hypercyclic.

\begin{proposition}[Hypercyclic backward shifts]\label{backshift}
Let $(\pi_k)_{k\ge0}$ be as in Lemma~\textup{\ref{shiftlemma}}, and
suppose that $\sup_k\pi_k=\infty$. Then the adjoint $W^*$ of the shift
\eqref{shiftw} is hypercyclic, and $\norm{(W^*)^k}=\pi_k$ for every
$k\ge0$.
\end{proposition}

\begin{proof}
The norms are given by Lemma~\ref{shiftlemma}. Put $U=W^*$, so that
$U\bu_0=0$ and $U^n\bu_{n+j}=(\pi_{n+j}/\pi_j)\,\bu_j$ for $n,j\ge0$.
Let $x$ and $y=\sum_{j=0}^my_j\bu_j$ be vectors supported on the
indices $0,\ldots,m$. Choose $N>2m$, put $n=N-m$ and
\[
 z=\sum_{j=0}^m y_j\,\frac{\pi_j}{\pi_{n+j}}\,\bu_{n+j}.
\]
Then $U^nx=0$, because $n>m$, and $U^nz=y$. Since
$\pi_N\le\pi_{n+j}\pi_{m-j}$,
\[
 \norm z\le\max_{0\le j\le m}\frac{\pi_j}{\pi_{n+j}}\,\norm y
 \le\frac{\max_{0\le j\le m}\pi_j\pi_{m-j}}{\pi_N}\,\norm y .
\]
As $\pi$ is unbounded, $\pi_N$ can be taken arbitrarily large. Thus
$x+z$ is arbitrarily close to $x$, and $U^n(x+z)=y$. The finitely
supported vectors are dense, so $U$ is topologically transitive, and
hence hypercyclic by the Baire category theorem.
\end{proof}

The following proposition records the consequences for the additive
length. The idea to use the shift $W_C$ was communicated to the author by
Vladimir M\"uller.

\begin{proposition}[The trivial estimate is sharp]\label{sharpprop}
Let $E\subseteq\N$ and $\ell=\ell_E$.
\begin{enumerate}[label=\textup{(\alph*)}]
\item Every operator $T$ on a Banach space satisfies \eqref{trivial},
where $C^0=1$ also when $C=C_E(T)$ is infinite.
In particular, if $\ell$ is bounded and
$\sup_{a\in E}\norm{T^a}<\infty$, then $T$ is power bounded.
\item For $C>1$ let $W_C$ be the weighted shift on $\ell^2(\N_0)$ given
by $W_C\bu_j=C^{\ell(j+1)-\ell(j)}\bu_{j+1}$, $j\ge0$. Then
$\norm{W_C^k}=C^{\ell(k)}$ for every $k\ge0$. In particular
$\norm{W_C^a}=C$ for every $a\in A$, and $W_C$ is power bounded if and
only if $\ell$ is bounded. If $\ell$ is unbounded, the adjoint $W_C^*$
is hypercyclic.
\end{enumerate}
\end{proposition}

\begin{proof}
(a) Let $k\ge1$ and write $k=a_1+\cdots+a_r$ with $r=\ell(k)$ and
$a_i\in A$. Submultiplicativity of the norm gives
$\norm{T^k}\le\prod_i\norm{T^{a_i}}\le C_E(T)^r$.

(b) The sequence $\pi_k=C^{\ell(k)}$ satisfies $\pi_0=1$, and it is
submultiplicative because $\ell$ is subadditive. The weights of $W_C$
are the quotients $\pi_{j+1}/\pi_j$, so Lemma~\ref{shiftlemma} gives
$\norm{W_C^k}=C^{\ell(k)}$ for every $k$. The assertions on
$\norm{W_C^a}$ and on power boundedness follow, since $C>1$.

Suppose finally that $\ell$ is unbounded. Then $\sup_k\pi_k=\infty$,
and $W_C^*$ is hypercyclic by Proposition~\ref{backshift}. As shown
there, for finitely supported vectors $x$ and $y$ there are arbitrarily
small vectors $z$ and integers $n$ with $(W_C^*)^n(x+z)=y$.
\end{proof}

Thus \eqref{trivial} is an equality for $W_C$ at every exponent.

\begin{proof}[Proof of Theorem~\textup{\ref{thm:A}}, except
$(\ref{A:length})\Rightarrow(\ref{A:universal})$]
An operator as in (\ref{A:universal}) is hypercyclic, and its powers
are bounded on $E\subseteq A$. So (\ref{A:universal}) implies (\ref{A:hc}). A dense
orbit is unbounded, so (\ref{A:hc}) implies (\ref{A:unbounded}).
Proposition~\ref{sharpprop}(a) shows that (\ref{A:unbounded}) implies
(\ref{A:length}). Finally let $\ell$ be unbounded. By
Proposition~\ref{sharpprop}(b) the shift $W_C$ shows that
(\ref{A:length}) implies (\ref{A:unbounded}), and its adjoint $W_C^*$,
which satisfies $\norm{(W_C^*)^a}=C$ for $a\in A$, shows that
(\ref{A:length}) implies (\ref{A:hc}).
\end{proof}

Neither shift is a candidate for (\ref{A:universal}). The closed span of
the vectors $\bu_j$ with $j\ge1$ is invariant under $W_C$, and $\bu_0$
lies in the kernel of $W_C^*$. This is where the much harder condition
(\ref{A:universal}) begins.

\subsection{Effective bounds and the associated length}\label{effsec}

Let $B=(B_k)_{k\ge1}$ be a sequence of finite real numbers with
$B_k>1$ for every $k$, and put $B_*=\inf_{k\ge1}B_k\ge1$. In this
subsection we do not assume that $B_*>1$, except in
Remark~\ref{additivedescription}. Put $\pi_0=1$ and let $\pi_k$, $k\ge1$, be the
effective bounds defined in \eqref{effective}. The minima exist, since
each $k$ has only finitely many decompositions.

\begin{lemma}[Effective bounds]\label{effectivelemma}
\leavevmode
\begin{enumerate}[label=\textup{(\alph*)}]
\item $1<\pi_k\le B_k$ and $\pi_k\ge B_*$ for $k\ge1$, and
$\pi_{i+j}\le\pi_i\pi_j$ for all $i,j\ge0$.
\item Let $0<u\le1$. An operator $T$ on a Banach space satisfies
$\norm{T^k}\le uB_k$ for all $k\ge1$ if and only if it satisfies
$\norm{T^k}\le u\pi_k$ for all $k\ge1$. In particular $\cC_B=\cC_\pi$
and $\cU_B=\cU_\pi$.
\item The weighted shift $W_\pi$ on $\ell^2(\N_0)$ with weights
$\pi_{j+1}/\pi_j$ satisfies $\norm{W_\pi^k}=\pi_k$ for every $k\ge0$.
Consequently some operator on $\ell^2$ satisfies all the prescribed
bounds without being power bounded if and only if
$\sup_k\pi_k=\infty$. In that case the adjoint $W_\pi^*$ is a
hypercyclic operator satisfying the bounds.
\end{enumerate}
\end{lemma}

\begin{proof}
(a) The decomposition with one summand gives $\pi_k\le B_k$. Every
product in \eqref{effective} has at least one factor, and all its
factors are greater than one and at least $B_*$. Since $\pi_k$ is the
minimum of finitely many such products, $\pi_k>1$ and $\pi_k\ge B_*$. Concatenating decompositions
of $i$ and $j$ gives a decomposition of $i+j$, which proves
submultiplicativity.

(b) If $\norm{T^j}\le uB_j$ for all $j$ and $k=j_1+\cdots+j_s$, then
$\norm{T^k}\le\prod_a\norm{T^{j_a}}\le u^s\prod_aB_{j_a}
\le u\prod_aB_{j_a}$. Taking the minimum gives $\norm{T^k}\le u\pi_k$.
The converse holds because $\pi_k\le B_k$. The case $u=1$ gives
$\cC_B=\cC_\pi$, and the cases $u<1$ give $\cU_B=\cU_\pi$. Here $\cC_\pi$
and $\cU_\pi$ are the classes defined by the sequence $\pi$, which
satisfies $\pi_k>1$ for every $k$ by (a). The classes $\cU_B$ and
$\cU_\pi$ are empty when $B_*=1$ (Remark~\ref{hypothesisremark}).

(c) The first assertion is Lemma~\ref{shiftlemma}, which applies by
(a). If $\sup_k\pi_k=\infty$, the shift $W_\pi$ satisfies the bounds
and is not power bounded, and $W_\pi^*$ is hypercyclic by
Proposition~\ref{backshift}. If $\sup_k\pi_k<\infty$, every operator
satisfying the bounds is power bounded by (b).
\end{proof}

\begin{proof}[Proof of the elementary implications of
Theorem~\textup{\ref{thm:C}}]
We prove that (\ref{C:pi}) and (\ref{C:unbounded}) are equivalent and
that
$(\ref{C:dense})\Rightarrow(\ref{C:hc})\Rightarrow(\ref{C:unbounded})$.
Transporting $W_\pi$ to $\cL$ by a unitary,
Lemma~\ref{effectivelemma}(c) shows that (\ref{C:pi}) and
(\ref{C:unbounded}) are equivalent. Since $0\in\cC_B$, a dense subset of
$\cC_B$ is not empty, and $\cU_B\subseteq\cC_B$. So (\ref{C:dense})
implies (\ref{C:hc}). A dense orbit is unbounded, so (\ref{C:hc})
implies (\ref{C:unbounded}).
\end{proof}

To feed arbitrary bounds into the construction we replace $\pi$ by a
length function. The \emph{length associated with $B$} is
\begin{equation}\label{budgetlength}
 L_B(0)=0,\qquad
 L_B(k)=\left\lceil\frac{\log\pi_k}{\log\pi_1}\right\rceil
 \quad(k\ge1).
\end{equation}

\begin{lemma}[The length associated with the bounds]\label{budgetlemma}
The function $L_B$ is a length function, and
\begin{equation}\label{budgetcompare}
 \pi_1^{L_B(k)-1}<\pi_k\le\pi_1^{L_B(k)}\qquad(k\ge1).
\end{equation}
Consequently $L_B$ and $\pi$ are bounded on exactly the same subsets
of $\N$, and
\begin{equation}\label{Mcond0}
 \inf\{B_k:L_B(k)\ge b\}\ge\inf\{\pi_k:L_B(k)\ge b\}\ge\pi_1^{\,b-1}
 \qquad(b\ge1).
\end{equation}
If $B_k=C^{\ell(k)}$ for a length function $\ell$ and some $C>1$, then
$\pi_k=B_k$ for all $k\ge1$ and $L_B=\ell$.
\end{lemma}

\begin{proof}
Note that $\pi_1=B_1>1$. For $k\ge1$ we have $\pi_k>1$, so
$L_B(k)\ge1$, and clearly $L_B(1)=1$. Subadditivity follows from
$\pi_{i+j}\le\pi_i\pi_j$ and
$\lceil x+y\rceil\le\lceil x\rceil+\lceil y\rceil$. The inequalities
\eqref{budgetcompare} restate the definition of the ceiling. They show
that $L_B$ is bounded on a set if and only if $\pi$ is. If
$L_B(k)\ge b$, then $B_k\ge\pi_k>\pi_1^{\,b-1}$ by
\eqref{budgetcompare}, which is \eqref{Mcond0}.

Finally let $B_k=C^{\ell(k)}$. Every product in \eqref{effective} is
$C$ to the power $\sum_a\ell(j_a)\ge\ell(k)$, by subadditivity, and the
decomposition with one summand gives equality. Hence
$\pi_k=C^{\ell(k)}$, $\pi_1=C$ and $L_B(k)=\ell(k)$.
\end{proof}

\begin{remark}[An additive description]\label{additivedescription}
Suppose that $B_*>1$. The condition $\sup_k\pi_k=\infty$ is again an additive one. For $D>1$
put $A_D=\{k\ge1:B_k\le D\}$. Then, for any $S\subseteq\N$,
\begin{equation}\label{boundedcost}
 \sup_{k\in S}\pi_k<\infty
 \quad\Longleftrightarrow\quad
 S\subseteq h(A_D\cup\{0\})\ \text{ for some }D>1,\ h\in\N .
\end{equation}
Indeed, a product in \eqref{effective} bounded by $D$ contains at most
$\log D/\log B_*$ factors, each at most $D$. Conversely a sum of at most
$h$ indices in $A_D$ gives the bound $D^h$. In particular $\pi$ is
unbounded if and only if no set $A_D\cup\{0\}$ is an additive basis of
finite order. For $B_k=C^{\ell_E(k)}$ and $D\ge C$ the sets
$A_D\cup\{0\}$ are the sumsets $r\cB$, and we recover
condition~(\ref{A:length}) of Theorem~\ref{thm:A}.
\end{remark}

\subsection{A necessary condition for approximation along a set}

The following observation explains conditions of the form
\eqref{piaffine}. It will give the implication
$(\ref{D:some})\Rightarrow(\ref{D:affine})$ of Theorem~\ref{thm:D} and
its analogue for the general construction
(Remark~\ref{affinenecessary}).

\begin{lemma}[Approximation along a set of exponents]\label{obstruction}
Let $T$ be an operator on a non-zero Banach space, let $F\subseteq\N$
and let $\Lambda\subseteq(0,\infty)$ be unbounded. Suppose that for
every $\lambda\in\Lambda$ there is a sequence $(c_j)$ in $F$ such that
$T^{c_j}\to\lambda I$ strongly. Then
\[
 \sup_{c\in F}\norm{T^{qc+r}}=\infty\qquad(q\in\N,\ r\in\N_0).
\]
\end{lemma}

The sequences $(c_j)$ need not be increasing, and repetitions are
allowed.

\begin{proof}
Fix $\lambda\in\Lambda$ and let $(c_j)$ be as in the statement. A
strongly convergent sequence of operators is bounded in norm, and on
bounded sets multiplication is jointly continuous for the strong
operator topology. Hence $(T^{c_j})^n\to\lambda^nI$ strongly for every
$n\ge1$. If $T^n=0$ for some $n\ge1$, then $(T^{c_j})^n=0$ for all $j$,
because $c_j\ge1$, and this is impossible. So $T$ is not nilpotent. Now
fix $q\ge1$ and $r\ge0$. Then $T^r\ne0$ and
$T^{qc_j+r}=T^r(T^{c_j})^q\to\lambda^qT^r$ strongly. The norm is lower
semicontinuous for strong convergence, so
\[
 \lambda^q\norm{T^r}\le\liminf_{j\to\infty}\norm{T^{qc_j+r}}
 \le\sup_{c\in F}\norm{T^{qc+r}} .
\]
Letting $\lambda\to\infty$ in $\Lambda$ proves the assertion.
\end{proof}

\section{Overview of the construction}\label{plan}

\noindent\textbf{Standing assumption.}
In Sections~\ref{plan}--\ref{limit}, $\ell$ denotes an unbounded length
function in the sense of Definition~\ref{lengthdef}, and
$A=\{a\ge1:\ell(a)=1\}$ is its set of letters. For
Theorems~\ref{thm:A} and~\ref{thm:B} we take $\ell=\ell_E$, so that
$A=E\cup\{1\}$ as in the introduction. For Theorems~\ref{thm:C} and~\ref{thm:D} we take
$\ell=L_B$.

\smallskip
This section describes the construction informally and fixes the
vocabulary. Apart from Definition~\ref{blockdef} it contains no
statement that is used later, and it may serve as a map of
Sections~\ref{profile}--\ref{limit}. The notation is collected in
Table~\ref{tab:notation}.

\subsection{The strategy}

The operator $T$ is a strong-$*$ limit of finite nilpotent matrices.
We construct an increasing sequence of finite-dimensional Hilbert
spaces $K_0\subset K_1\subset\cdots$ and a nilpotent operator $T_n$ on
each $K_n$, and $T$ acts on the completion of $\bigcup_nK_n$. The
passage from $T_n$ to $T_{n+1}$ is called an \emph{extension step}. It
has to achieve three things at once.

\begin{enumerate}[label=\textup{(\arabic*)}]
\item \emph{Convergence.} On the old space, the new operator and its
adjoint differ little from the old ones, with summable errors along the
tower. This makes the limit exist and keeps it close to each $T_n$.
\item \emph{Dynamics.} One power of the new operator imitates either a
prescribed polynomial of the old operator, or the old operator with
opposite signs on two copies of the old space. The first alternative
leads to hypercyclic vectors, the second to cyclic vectors.
\item \emph{Power bounds.} If $d$ and $d'$ are the old and the new
dimension, every power $S^k$ of the new operator with $d\le k<d'$ and
$\ell(k)\le b$ has norm between $1$ and $1+\tau$, where $\tau$ is small,
and is small on the old space. All the other powers are bounded by a constant which is known before the
threshold $b$ is chosen.
\end{enumerate}

The first two requirements are met as in the coupled-block
constructions of \cite{B,BCNR,Claude}. The third is the new one. It is
the reason for building the new operator from two separate pieces, a
coupling matrix which takes care of (1) and (2) and a diagonal matrix,
determined by $\ell$, which takes care of (3).

\subsection{Blocks}

\begin{definition}\label{blockdef}
A \emph{block} $(K,t,e)$ consists of a Hilbert space $K$ of finite
dimension $d\ge1$, a nilpotent operator $t$ on $K$ and a unit vector
$e\in K$ such that $(t^ie)_{0\le i<d}$ is a basis of $K$. Its
\emph{chain map} is the isomorphism
\[
 U:\C^d\to K,\qquad U\bu_i=t^ie\quad(0\le i<d),
\]
so that $tU=UF_d$.
\end{definition}

Thus a block is a nilpotent matrix together with a cyclic unit vector,
and the chain map identifies it with the truncated shift $F_d$ in a
basis which is in general far from orthonormal. All the operators $T_n$
of the tower are blocks $(K_n,T_n,e_n)$. An extension step starts from
one block $(K,t,e)$ of dimension $d$ and produces a larger block
$(K',S,e')$ together with an isometric embedding $V:K\to K'$ such that
$e'=Ve$.

\subsection{Rows, heads and tails}

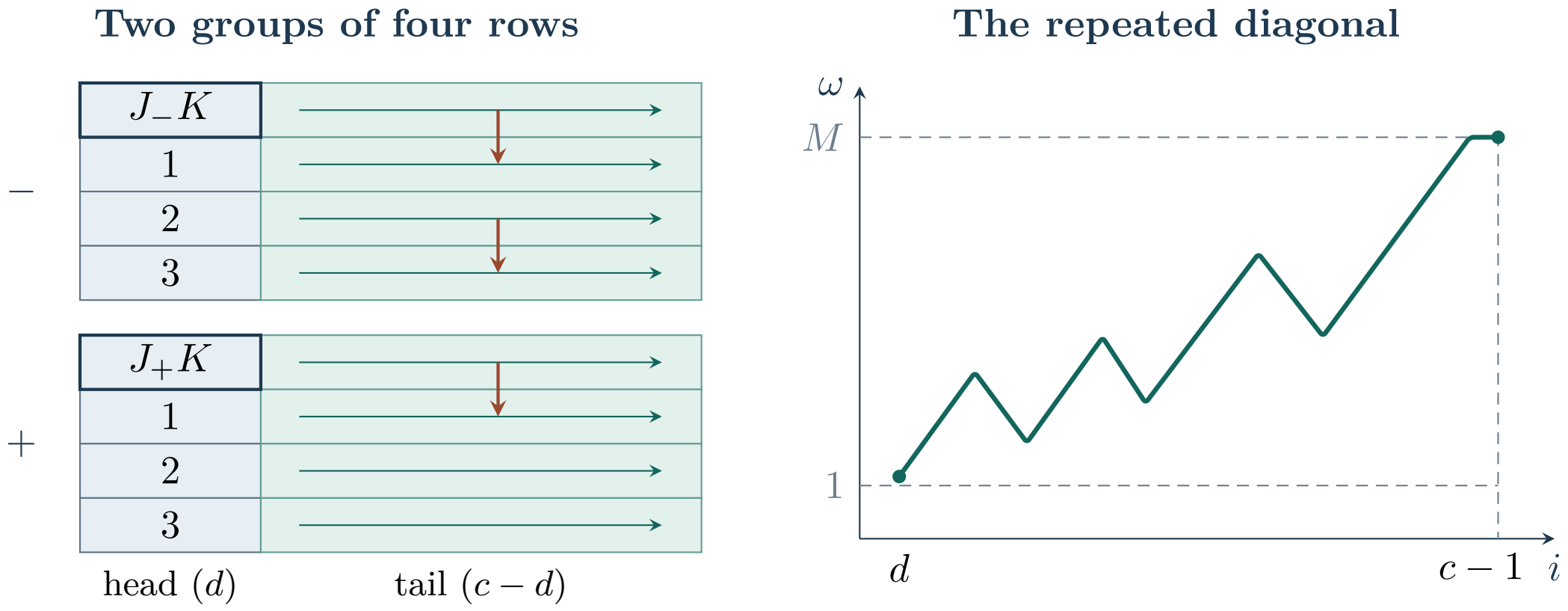
\begin{figure}[htbp]
\centering
\begin{tikzpicture}[x=1cm,y=1cm,font=\small,>=stealth]
 \node[font=\small\bfseries,text=ink] at (3.37,0.5) {Two groups of four rows};
 \node[font=\small\bfseries,text=ink] at (10.8,0.5) {The repeated diagonal};
 \foreach \j/\name in {0/{J_-K},1/{1},2/{2},3/{3},4/{J_+K},5/{1},6/{2},7/{3}}{
  \pgfmathsetmacro{\y}{-0.48*\j-(\j>3 ? 0.31 : 0)}
  \draw[fill=soft,draw=ink!70] (1.1,\y) rectangle (2.7,\y-.48);
  \draw[fill=mild,draw=sea!65] (2.7,\y) rectangle (6.6,\y-.48);
  \node at (1.9,\y-.24) {$\name$};
  \draw[->,sea] (3.04,\y-.24) -- (6.25,\y-.24);
 }
 \node[ink] at (.58,-.96) {$-$};
 \node[ink] at (.58,-3.19) {$+$};
 \draw[thick,ink] (1.1,0) rectangle (2.7,-.48);
 \draw[thick,ink] (1.1,-2.23) rectangle (2.7,-2.71);
 \draw[->,rust,thick] (4.8,-.24) -- (4.8,-.72);
 \draw[->,rust,thick] (4.8,-1.20) -- (4.8,-1.68);
 \draw[->,rust,thick] (4.8,-2.47) -- (4.8,-2.95);
 \node[font=\footnotesize] at (1.9,-4.45) {head ($d$)};
 \node[font=\footnotesize] at (4.65,-4.45) {tail ($c-d$)};
 \begin{scope}[shift={(8,-4.03)}]
 \draw[->,ink] (0,0) -- (6.15,0) node[below] {$i$};
 \draw[->,ink] (0,0) -- (0,4) node[left] {$\omega$};
 \draw[ink!65,densely dashed] (0,3.55) node[left] {$M$} -- (5.65,3.55) -- (5.65,0);
 \draw[ink!65,densely dashed] (0,.47) node[left] {$1$} -- (5.65,.47);
 \draw[sea,very thick,rounded corners=1pt] (.35,.55) -- (1.02,1.47)
 -- (1.48,.85) -- (2.15,1.78) -- (2.53,1.20) -- (3.53,2.52)
 -- (4.10,1.79) -- (5.40,3.55) -- (5.65,3.55);
 \fill[sea] (.35,.55) circle (1.7pt);
 \fill[sea] (5.65,3.55) circle (1.7pt);
 \node[below] at (.35,0) {$d$};
 \node[below] at (5.50,0) {$c-1$};
 \end{scope}
\end{tikzpicture}
\caption{A separation step with $m=3$. The framed heads on the left
carry the two copies of $t$. The other heads carry $F_d$ in the
comparison operator. The vertical arrows illustrate the action of
$S^c$ on the tails. It maps the tail of each row onto the tail of the
next row, also from the last row of the group $-$ to the first row of
the group $+$. The boxes are the orthogonal coordinate spaces. In
separation the chain vectors at the head positions of a row need not
lie in the head of that row. The schematic graph on the right shows the
common
diagonal profile $\omega$. The ratio of successive values gives the
corresponding shift weight.}
\label{fig:grid}
\end{figure}

Order $Rc$ coordinates in $R$ rows of length $c>2d$, as in
Figure~\ref{fig:grid}. The first $d$ columns of a row form its
\emph{head}. The remaining $c-d$ form its \emph{tail}. We use the
orthogonal splitting
\[
        K'=\cH\oplus\cG,\qquad \dim\cH=Rd,\quad\dim\cG=R(c-d),
\]
where $\cH$ is the sum of the heads and $\cG$ the sum of the tails.
The rows form one or two groups, each numbered $r=0,\ldots,m$.
The head of row $0$ in each group is a copy of $K$ and the other
heads are copies of $\C^d$. The number of rows $R$ is fixed by the
coupling, whereas the row length $c$ will be very large and is chosen
last.

We shall choose a basis $(x_p)_{0\le p<Rc}$ of $K'$, the \emph{chain},
indexed row by row. The position $p=sc+i$ is column $i$ of the row with
global index $s$. The new operator $S$ is the shift along the chain,
\[
 Sx_p=x_{p+1}\quad(p<Rc-1),\qquad Sx_{Rc-1}=0 .
\]
Thus $S$ is a cyclic nilpotent operator, and everything lies in the
choice of the chain. Note that $S^c$ moves each chain vector to the
vector in the same column of the next row, or to zero in the last row.
The power $S^c$ is the one which carries the dynamics. We call it the
\emph{long power}.

\subsection{The heads: the coupling matrix}

On the heads the chain is given by a matrix $Y$, the \emph{head map}.
Its columns are the chain vectors at the head positions. The head map
intertwines the direct sum of $R$ copies of $F_d$
with the operator $D_\cH$ which equals $t$ on each old copy and
$F_d$ on each remaining head. The \emph{comparison operator} $D$ is the
orthogonal sum of $D_\cH$ and truncated weighted shifts on the tails.
The isometric embedding $V$ of $K$ has range reducing $D$ and
$DV=Vt$. The new operator $S$ will be a small perturbation of $D$. This
gives requirement (1), because $D$ extends $t$ exactly, for the
operator and for the adjoint.

The chain starts at $x_0=Ve$. It is therefore the orbit of
$Ve$ under $S$, and its first $d$ vectors are $Vt^ie$, $0\le i<d$.
The head map is chosen so as to prescribe the action of the long power,
in one of two ways.

\begin{itemize}
\item In a \emph{conversion} step there is one group, $V=J$ is the copy
of $K$, and $S^cJ\approx Jq(t)$ for a prescribed polynomial $q$.
Conversion steps turn polynomials in the old operator into powers of the
new one. In the limit they give $T^{c_n}\to q(T)$ along suitable
sequences, which upgrades cyclic vectors to hypercyclic ones.
\item In a \emph{separation} step there are two groups, in the order
$-,+$, with copies $J_-K$ and $J_+K$, and the old space is embedded
diagonally, $V=(J_-+J_+)/\sqrt2$. Here
$S^c\approx\lambda(J_+tJ_+^*-J_-tJ_-^*)$ for a large scalar $\lambda$.
Combining $S^{2c}$ and $S^{c+1}$ one can then imitate, by a polynomial
in $S$, \emph{different} polynomial tests divisible by $z^2$ on the two
copies (Lemma~\ref{transfersep}). These independent choices are used in
the averaging argument which proves that every non-zero vector is
cyclic.
\end{itemize}

\subsection{The tails: the diagonal}

On the tails the chain vector in column $i$ is $\gamma\omega(i)$
times a unit coordinate vector, with the same function $\omega$, the
\emph{profile}, in every row. Thus $S$ acts on a tail as a weighted
shift with weights $\omega(i+1)/\omega(i)$. The two off-diagonal corners
of $S-D$, where a head meets a tail, are controlled respectively by
$\gamma\omega(d)\norm{Y^{-1}}$ and $\norm Y/(\gamma\omega(c-1))$.
We choose $\gamma$ small, $\omega(d)$ close to one and $\omega(c-1)=M$
large. So the profile has to climb from about $1$ to a large number $M$
along each row, and $\norm{S^k}$ is at least the largest quotient
$\omega(i+k)/\omega(i)$ within a row. A geometric interpolation between
the two values can therefore create very large powers. For example, a power of
two between half and all of the number of steps from $d$ to $c-1$ would
see at least the square root of the total increase. This is what
happens in \cite{BCNR}, where the dyadic powers of every operator
constructed are unbounded (Remark~\ref{dyadicremark}).

This is where $\ell$ enters. For $d\le k<Rc$ with $\ell(k)\le b$, we
require the following properties.
\begin{itemize}
\item No head coordinate lands in another head under $F_{Rc}^k$.
\item A head coordinate that survives lands at a small diagonal entry.
\item A coordinate landing in a head starts at a maximal entry.
\item For a transition between tails the quotient of the final and
initial diagonal entries is at most $1+\tau$.
\end{itemize}
Together these give requirement (3), in the two-sided form needed for
strong-$*$ convergence. Section~\ref{profile} constructs such profiles
from $\ell$. Roughly speaking, $\omega(i)$ grows with the length of the
cheapest exponent which moves the beginning of a row to column $i$.
Such a profile need not be monotone.

\begin{remark}[The dyadic powers in \cite{BCNR}]\label{dyadicremark}
We justify the last assertion. Consider a conversion step of
\cite{BCNR}, with old dimension $d$, row length $c$ and tolerance
$\eta$. The grid has two scales, $\gamma$ for the tails, which are
called gaps there, and $\Gamma$ for the new heads. On the tail of each
row the new operator $S$ is the weighted shift with the constant weight
$\rho$, where $\rho^d=1+\tau$ \cite[(2.3)]{BCNR}. The comparison
operator $D$ vanishes on the last coordinate of row $0$ and on the last
head coordinate of row $1$. By \cite[(2.3), (2.5) and (4.1)]{BCNR}, the
operator $S$ maps these two unit vectors to vectors of norm at least
$\Gamma/(\gamma\rho^{c-1})$ and $\gamma\rho^d/\Gamma$ respectively.
Indeed, the first image is a multiple of the first chain vector of
row~$1$, which has the component $\Gamma$ along the first coordinate of
that row, and the second has the component $\gamma\rho^d/\Gamma$ along
the first tail coordinate of row~$1$. Since $\norm{S-D}\le\eta$ by
\cite[Proposition~4.1(b)]{BCNR}, the product of the two numbers is at
most $\eta^2$, that is,
\[
 \rho^{L}\ge\eta^{-2},\qquad L=c-1-d .
\]
Let $k$ be the power of two with $L/2<k\le L$. Moving the first tail
coordinate of row $0$ by $k$ places gives
$\norm{S^k}\ge\rho^k\ge\rho^{L/2}\ge1/\eta$. As $k$ is less than the
new dimension, the limit operator $T$ satisfies
$\norm{T^k}\ge1/\eta-1$ by \cite[(5.5)]{BCNR}. The tolerances tend to
zero along the tower, and therefore $\sup_j\norm{T^{2^j}}=\infty$ for
every operator constructed in \cite{BCNR}.
\end{remark}

\subsection{The tower}

Starting from a block $(K_0,T_0,e_0)$, for Theorem~\ref{thm:A} simply
$(\C,0,1)$, we iterate extension steps in the pattern
\[
 \text{separation},\ \text{separation},\ \text{conversion},\
 \text{separation},\ \text{separation},\ \text{conversion},\ \ldots
\]
with summable errors $\eta_{n+1}$, tolerances $\tau_n\to0$ and
protection levels $b_n\to\infty$. The operators $T_n$, extended by
zero, converge in the strong-$*$ topology to an operator $T$ on the
completion $\cK$ of $\bigcup_nK_n$. Writing $d_n=\dim K_n$, each
$k\ge d_0$ belongs to exactly one window $d_n\le k<d_{n+1}$. If
$\ell(k)\le b_n$, the estimates at step $n$ give $\norm{T^k}$ close to
one and small restrictions of $T^k$ and $(T^*)^k$ to $K_n$. Otherwise
the uniform bound $C_{*,n}$ on the powers of the new block, up to a
summable perturbation in passing to the limit, suffices since
$C_{*,n}\le\Phi(b_n)\le\Phi(\ell(k))$. This gives \eqref{env} and
\eqref{stability}. Cyclicity of every non-zero vector is proved by
transporting \emph{polynomial tests} up the tower
(Sections~\ref{tests} and~\ref{cyclicsec}), and the conversion steps
then give hypercyclicity.

The order of the choices at each step is essential, and it is the
reason for the form $X=Y\oplus\gamma W$ of the chain map. The coupling
matrix $Y$ is chosen first. It determines the number of rows and the
constant $C_{*,n}$. Only then do we choose the protection level $b_n$,
large enough for $\Phi(b_n)\ge C_{*,n}$, and finally the row length
$c_n$ and the profile, which depend on $b_n$.

\begin{table}[htbp]
\centering\small
\caption{Notation for the extension step and the tower
(Sections~\ref{plan}--\ref{limit}).}
\label{tab:notation}
\vspace{4pt}
\renewcommand{\arraystretch}{1.12}
\begin{tabularx}{.99\linewidth}{@{}lX@{}}
\toprule
Symbol & Meaning\\
\midrule
$\ell$, $A$ & Length function (Definition~\ref{lengthdef}) and its set of letters $\{\ell=1\}$\\
$(K,t,e)$, $d$, $U$ & Old block, its dimension and its chain map\\
$\tau$, $\eta$ & Growth and perturbation tolerances\\
$q$, $\lambda$ & Target polynomial for conversion and scale for separation\\
$\sigma$, $r$, $s$, $i$ & Group, row within group, global row and column\\
$m$, $R$, $c$ & Rows per group minus one, number of rows, row length\\
$b$ & Protection level for powers in the new dimension range\\
$\cH$, $\cG$ & Sum of the heads and sum of the tails, $K'=\cH\oplus\cG$\\
$J_\sigma$, $\iota_{\sigma,r}$ & Isometries onto the head of row $0$,
respectively row $r\ge1$, of group $\sigma$\\
$L_\sigma$, $\vartheta_\sigma$, $v_r$, $\Gamma$, $G_{\sigma,r}$ &
Ingredients of the head recursion \eqref{recursion}\\
$H_{\sigma,r}$, $Y_s$, $Y$ & Group columns, head columns of the chain and their combined map\\
$\phi_{s,i}$, $\gamma$, $\omega$, $M$, $\rho$ & Tail coordinates, scale, diagonal profile, maximum, ratio bound\\
$W$, $\Omega$ & Diagonal with entries $\omega(i)$ on $\cG$ and its multiple $\gamma W$\\
$x_p$, $X$, $F$ & Chain vectors, chain map $\C^{Rc}\to K'$, shift on
$\C^{Rc}$\\
$S$, $D$, $C_*$ & New operator, comparison operator, bound for all
powers of $S$\\
$V$, $W_\pm$, $\cM$ & Embedding of $K$, its two left inverses, mean of
two operators\\
$Z$ & The operator $J_+tJ_+^*-J_-tJ_-^*$ of a separation step\\
$\T_\theta(t)$, $\theta$ & Polynomial tests and their coefficient
bound\\
$\tnorm t$ & The number $\max\{2,\max_{0\le i<d}\norm{t^i}\}$ attached
to a block\\
$\cK$, $K_n$, $P_n$, $\etat n$ & Limit space, $n$th block space,
projection onto it, tail $\sum_{j>n}\eta_j$\\
$\beta_n$, $\mu_{n+1}$ & Transfer error allowance and lower bound for a
pairing (reach constant)\\
$\Phi$, $\Psi$, $\Fexc$ & Growth function, counting function,
exceptional indices of Theorems~\ref{thm:A},~\ref{thm:B}\\
$\fF$, $F^{(n)}$ & Admissible sets for the row lengths, and the set
assigned to the conversion step $n$\\
\bottomrule
\end{tabularx}
\end{table}

\section{The arithmetic diagonal}\label{profile}

This section contains the arithmetic part of the construction. It
involves no operators. We fix the shape of the grid and study how the
truncated shift $F_{Rc}^k$ moves its positions. The result is a
profile which protects every exponent of small length
(Lemma~\ref{weights}). The row length $c$ has to be chosen suitably,
and this is the only place where the unboundedness of $\ell$ is used.

A row of length $c$ has head columns $0,\ldots,d-1$ and tail columns
$d,\ldots,c-1$, and there are $R$ consecutive rows. In chain coordinates $S^k$ sends
position $sc+i$ to position $(s+u)c+j$, where
\[
 i+k=uc+j,\qquad0\le i,j<c,\quad u\ge0 .
\]
The vector survives precisely when $s+u<R$. Thus a transition from
column $i$ occurs in at least one row if and only if $i+k<Rc$.

\begin{definition}\label{protect}
Let $R,d\ge1$ and $c>d$ be integers, $M>1$ and $0<\tau\le1$. A
\emph{profile} is a function $\omega:\{d,\ldots,c-1\}\to[1,M]$. It is
\emph{admissible} if
\begin{equation}\label{admissible}
 \omega(d)\le1+\tau,\qquad\omega(c-1)=M,\qquad
 \rho^{-1}\le\frac{\omega(i+1)}{\omega(i)}\le\rho\quad(d\le i<c-1)
\end{equation}
for some $\rho>1$ with $\rho^d\le1+\tau$. It \emph{protects} an integer
$k$ with $d\le k<Rc$ if, whenever $i+k=uc+j$ with $0\le i,j<c$ and
$i+k<Rc$,
\begin{align}
 i\ge d,\ j\ge d&\ \Longrightarrow\
        \omega(j)\le(1+\tau)\,\omega(i),\label{tail1}\\
 i<d&\ \Longrightarrow\ j\ge d\ \text{ and }\ \omega(j)\le1+\tau,
                                              \label{tail2}\\
 j<d&\ \Longrightarrow\ i\ge d\ \text{ and }\ \omega(i)=M.\label{tail3}
\end{align}
\end{definition}

Condition \eqref{tail1} bounds the action of $S^k$ inside the tails.
By \eqref{tail2}, under $F_{Rc}^k$ every surviving head coordinate
lands in a tail at a low value of the profile. In particular the
compression of $S^k$ to the heads is zero. By \eqref{tail3} a head is
reached only from a maximal value of the profile. We construct, for
every $b$, admissible profiles that protect all $k$ in $[d,Rc)$
with $\ell(k)\le b$.

\subsection{Row lengths with long windows}

The arithmetic input is that $\ell$ is large on whole windows around
the first multiples of a suitable integer $c$. For
Theorems~\ref{thm:A} and~\ref{thm:B} any such $c$ will do. For the
prescribed exponents in Theorem~\ref{thm:D} we shall need to choose
the row length in a given set $F$, and we formulate the result in this
generality. For a non-empty $F\subseteq\N$ consider the condition
\begin{equation}\label{affine}
 \sup_{c\in F}\ell(qc+r)=\infty
 \qquad(q\in\N,\ r\in\N_0).
\end{equation}

\begin{lemma}[Windows]\label{windows}
Condition \eqref{affine} holds if and only if, for all integers
$\bar u,\bar y,\bar n\ge1$, there are arbitrarily large $c\in F$
with $c>\bar y$ such that
\begin{equation}\label{window}
 \ell(uc+y)>\bar n\qquad
 \text{whenever }1\le u\le\bar u\text{ and }|y|\le\bar y .
\end{equation}
In particular, one can take $F=\N$, or any $F$ for which
$F\cup\{0\}$ is an additive basis of finite order.
\end{lemma}

\begin{proof}
The windows imply \eqref{affine} by taking $u=q$ and $y=r$.
Conversely let $\Lambda=\operatorname{lcm}(1,\ldots,\bar u)$. If a
$c>\bar y$ fails \eqref{window}, choose a corresponding $u,y$ with
$\ell(uc+y)\le\bar n$. Then
\[
 \Lambda(c+\bar y)=\frac{\Lambda}{u}(uc+y)
                     +\left(\Lambda\bar y-\frac{\Lambda}{u}y\right).
\]
The parenthesis is a non-negative integer at most $2\Lambda\bar y$.
By \eqref{generalcost},
$\ell(\Lambda c+\Lambda\bar y)\le\Lambda(\bar n+2\bar y)$.
Condition \eqref{affine} with $q=\Lambda$, $r=\Lambda\bar y$ supplies
arbitrarily large $c\in F$ for which this is impossible.

Finally, if $h(F\cup\{0\})=\N_0$ and $\ell(qc+r)$ were bounded on
$F$, the same bound enlarged to include $\ell(r)$ would hold on
$F\cup\{0\}$. Adding $h$ terms gives a uniform bound for
$\ell(qn+hr)$, $n\ge0$. Every integer at least $hr$ is of this form
plus a remainder less than $q$. This contradicts the unboundedness
of $\ell$.
\end{proof}

\subsection{Regularising the length function}

We now construct the profile. The idea is to assign to each column $i$
a \emph{price} $\nu_c(i)$ and to put $\omega=\rho^{\nu_c}$, truncated at
$M$, with $\rho$ close to one. The shift $F_{Rc}^a$ moves the first
column of a row to column $i$ of the row $r$ places below when
$a=rc+i$. The price of column $i$ is the least length $\ell(a)$ of such
an exponent, where we also allow $a$ to miss its target at a cost of
one unit per column, and charge $1/R$ for each row passed. If
$F_{Rc}^k$ moves column $i$ to column $j$, then a cheap way of reaching
$i$ followed by $k$ is a way of reaching $j$. So the price rises by at
most $\ell(k)+1$ along such a move, and the profile grows at most by
the factor $\rho^{\ell(k)+1}$. This gives \eqref{tail1} for all
exponents of small length at once. On the other hand the profile must
reach $M$ at the end of the row. This holds when the end of the row is
expensive, that is, when no integer close to one of the first
multiples of $c$ has small length. Lemma~\ref{windows} provides such
row lengths.

\begin{lemma}[Protecting profiles]\label{weights}
Let $R,d,b\ge1$ be integers, $M>1$, $0<\tau\le1$, and let $\rho>1$
satisfy $\rho^{d+b}\le1+\tau$. For arbitrarily large integers $c>2d$
there is a function $\omega:\{0,\ldots,c-1\}\to[1,M]$ with
\begin{equation}\label{profilebasic}
 \omega(0)=1,\qquad\omega(d)\le1+\tau,\qquad\omega(c-1)=M,\qquad
 \rho^{-1}\le\frac{\omega(i+1)}{\omega(i)}\le\rho\quad(0\le i<c-1),
\end{equation}
such that, for every $k$ with $d\le k<Rc$ and $\ell(k)\le b$ and all
$0\le i,j<c$, $u\ge0$ with $i+k=uc+j$, the conclusions of
\eqref{tail1}, \eqref{tail2} and \eqref{tail3} hold. In \eqref{tail1} the
restriction $i,j\ge d$ is not needed. In particular the restriction of
$\omega$ to $\{d,\ldots,c-1\}$ is an admissible profile which protects
every $k$ with $d\le k<Rc$ and $\ell(k)\le b$. Moreover $c$ may be
chosen so that
\begin{equation}\label{lastassertion}
 \ell(uc+y)>b\qquad\text{whenever }1\le u\le R\text{ and }|y|\le d .
\end{equation}
Finally, given a set $F\subseteq\N$ satisfying \eqref{affine}, the
integers $c$ may be taken in $F$.
\end{lemma}

\begin{proof}
Fix an integer $N>d+b$ such that $\rho^N\ge M$. By
Lemma~\ref{windows}, applied with $\bar u=R(N+1)$, $\bar y=N+d$ and
$\bar n=N+b$, we may take $c>\max\{2d,N+d\}$ arbitrarily large, and in any
prescribed set $F$ satisfying \eqref{affine}, with
\begin{equation}\label{window2}
  \ell(vc+y)>N+b\qquad
       (1\le v\le R(N+1),\quad |y|\le N+d).
\end{equation}
In particular \eqref{lastassertion} holds. Define
\begin{equation}\label{diagonalcost}
 \nu_c(i)=\min_{a,r\in\N_0}
    \left\{\ell(a)+|a-rc-i|+\frac rR\right\},\qquad
 \omega(i)=\min\{M,\rho^{\nu_c(i)}\}\quad(0\le i<c).
\end{equation}
The minimum is attained. Indeed $a=r=0$ gives cost $i$, and
cost at most $i$ requires $r\le Ri$ and $|a-rc-i|\le i$.
The absolute value makes the cost $1$-Lipschitz in $i$. This property
passes to its minimum, so $|\nu_c(i+1)-\nu_c(i)|\le1$. Also
$0\le\nu_c(i)\le i$, hence $\omega(0)=1$ and $\omega(d)\le\rho^d$.
The truncation at $M$ preserves these estimates. Since
$\min\{M,\rho^{x+y}\}\le\rho^{y}\min\{M,\rho^{x}\}$ for $y\ge0$, every
inequality $\nu_c(j)\le\nu_c(i)+y$ with $y\ge0$ gives
$\omega(j)\le\rho^{y}\omega(i)$. In particular the ratios
$\omega(i+1)/\omega(i)$ lie in $[\rho^{-1},\rho]$.

Suppose that $\nu_c(c-1)\le N$ and let $(a,r)$ be a minimiser.
Then $r\le RN$, $\ell(a)\le N$ and
$|a-(r+1)c|\le N+1$, contrary to \eqref{window2}. This gives
$\omega(c-1)=M$ and completes \eqref{profilebasic}.

Let $d\le k<Rc$ and $\ell(k)\le b$. Write $i+k=uc+j$, with
$0\le i,j<c$. Then $0\le u\le R$, even if $i+k\ge Rc$.
For a minimiser $(a,r)$ at $i$ the pair $(a+k,r+u)$ is a competitor
at $j$. The absolute value is unchanged, so subadditivity gives
\begin{equation}\label{costshift}
 \nu_c(j)\le\nu_c(i)+\ell(k)+\frac uR\le\nu_c(i)+b+1 .
\end{equation}
Thus $\omega(j)\le\rho^{b+1}\omega(i)\le(1+\tau)\omega(i)$
for all $i,j$. The term $r/R$ in \eqref{diagonalcost} bounds the
multiples of $c$ needed in \eqref{window2} while contributing at most
one in \eqref{costshift}.

If $j<d$, then $u\ge1$. Were $\nu_c(i)\le N$, we would have
\[
 1\le r+u\le R(N+1),\qquad \ell(a+k)\le N+b,\qquad
 |a+k-(r+u)c|\le N+d-1 ,
\]
again contrary to \eqref{window2}. Hence $i\ge\nu_c(i)>N>d$
and $\omega(i)=M$, proving \eqref{tail3}. If $i<d$, the preceding
argument implies $j\ge d$, while \eqref{costshift} gives
$\nu_c(j)\le d-1+b+1=d+b$. This proves \eqref{tail2}.
\end{proof}

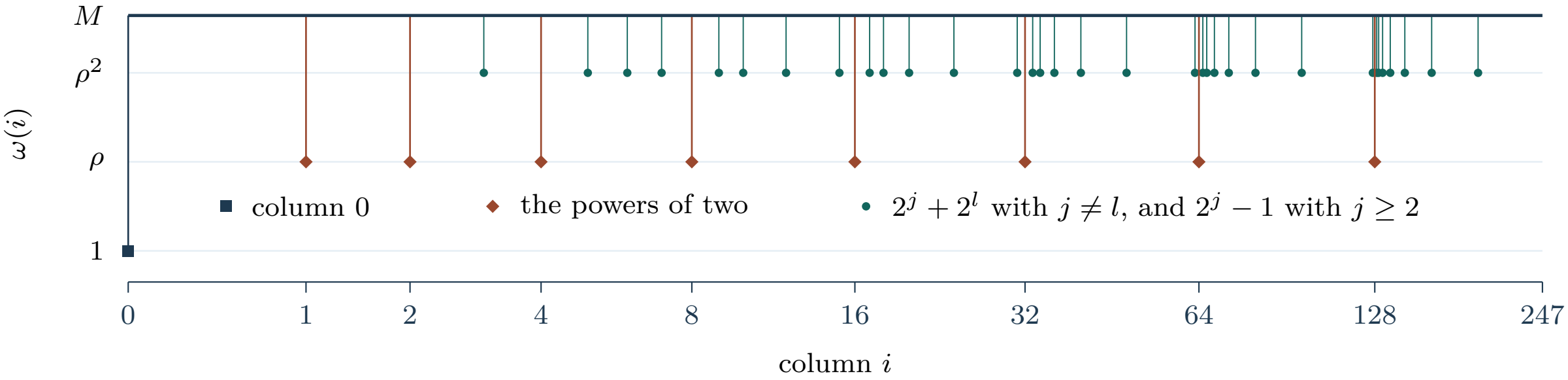
\begin{figure}[t]
\centering
\begin{tikzpicture}[x=18mm,y=9mm,font=\scriptsize]
\foreach \y/\lab in {0/{$1$},1/{$\rho$},2/{$\rho^2$},2.644/{$M$}}
  {\draw[soft,line width=.5pt] (0,\y)--(7.954,\y);
   \node[left] at (-.06,\y) {\lab};}
\foreach \x in {2.000,2.585,2.807,3.000,3.322,3.459,3.700,4.000,4.170,
  4.248,4.392,4.644,5.000,5.087,5.129,5.209,5.358,5.615,6.000,6.044,
  6.066,6.109,6.190,6.340,6.600,7.000,7.022,7.033,7.055,7.098,7.180,
  7.331,7.592}
  {\draw[sea,line width=.35pt] (\x,2.644)--(\x,2);
   \fill[sea] (\x,2) circle (1.2pt);}
\foreach \x in {1.000,1.585,2.322,3.170,4.087,5.044,6.022,7.011}
  {\draw[rust,line width=.5pt] (\x,2.644)--(\x,1);
   \node[rectangle,rotate=45,fill=rust,inner sep=1.35pt] at (\x,1) {};}
\draw[ink,line width=.5pt] (0,2.644)--(0,0);
\node[rectangle,fill=ink,inner sep=1.6pt] at (0,0) {};
\draw[ink,line width=.9pt] (0,2.644)--(7.954,2.644);
\node[rectangle,fill=ink,inner sep=1.6pt] at (.55,.5) {};
\node[right] at (.62,.5) {column $0$};
\node[rectangle,rotate=45,fill=rust,inner sep=1.35pt] at (2.05,.5) {};
\node[right] at (2.13,.5) {the powers of two};
\fill[sea] (4.15,.5) circle (1.2pt);
\node[right] at (4.22,.5) {$2^j+2^l$ with $j\ne l$, and $2^j-1$ with $j\ge2$};
\draw[ink,line width=.4pt] (0,-.35)--(7.954,-.35);
\foreach \x/\lab in {0.000/0,1.000/1,1.585/2,2.322/4,3.170/8,4.087/16,
  5.044/32,6.022/64,7.011/128,7.954/247}
  {\draw[ink,line width=.4pt] (\x,-.35)--(\x,-.47) node[below] {$\lab$};}
\node[below] at (3.977,-1.0) {column $i$};
\node[rotate=90] at (-.62,1.32) {$\omega(i)$};
\end{tikzpicture}
\caption{The profile $\omega$ of Lemma~\ref{weights} for the binary digit
sum, that is, for $\ell=\ell_E$ where $E$ is the set of powers of two.
The parameters are $R=2$, $d=1$, $b=1$, $\tau=1$ and $M=5/2$, so that
$\rho=\sqrt2$ and $N=3$, and $c=248$ is the smallest row length
satisfying \eqref{window2}. Both scales are logarithmic, the horizontal
one in $i+1$. The profile equals $M$ at $206$ of the $248$ columns, and
it is smaller at the $42$ marked columns. It takes the value $1$ at
column $0$, the value $\rho$ at the powers of two, to which the
protected powers move column $0$, and the value $\rho^2$ at the sums of
two distinct powers of two and at the numbers $2^j-1$ with $j\ge2$. It decreases at
$25$ columns.}
\label{fig:profile}
\end{figure}

The proof works for every $c>\max\{2d,N+d\}$ satisfying
\eqref{window2}. In
particular all parameters in that window are fixed before $c$ is
selected. The restriction $r\ge0$ in \eqref{diagonalcost} matters.
Allowing $r=-1$ and $a=0$ would give a cost of only $1-1/R$ at
$c-1$. The profile need not be monotone. Figure~\ref{fig:profile}
shows an example.

\section{The coupled-block extension step}\label{finite}

This section constructs one step of the tower. Its result is
Proposition~\ref{finiteprop}. The reader may wish to read the
statement and the comments which follow it before the construction.

Throughout this section we fix the following data.
\begin{itemize}
\item A block $(K,t,e)$ of dimension $d$, with chain map $U$.
\item Two tolerances $0<\tau\le1$ and $0<\eta\le1$.
\item A choice between \emph{conversion} with a prescribed
polynomial $q$ and \emph{separation} with a scalar $\lambda\ge2$.
\end{itemize}
The \emph{groups} of the step are indexed by $\sigma$. In a conversion
step there is one group, $\sigma=0$, with polynomial $q_0=q$. We then
drop the index and write $J=J_0$. In a separation step there are two
groups, $\sigma=-$ and $\sigma=+$ in this order, with polynomials
\[
 q_-(z)=-\lambda z,\qquad q_+(z)=\lambda z .
\]

\subsection{The statement}

\begin{proposition}[Extension step]\label{finiteprop}
For data as above there is an integer $m_0\ge3$, depending only on
$(K,t,e)$, on $\eta$ and on the type of the step (including $q$ or
$\lambda$), with the following property. Let $m\ge m_0$ be an integer,
and put $R=m+1$ in conversion and $R=2(m+1)$ in separation. There are
constants $M>1$ and $C_*\ge1$, depending only on $(K,t,e)$, $\eta$, the
type of the step and $m$, such that for every integer $c>2d$ and every
admissible profile $\omega:\{d,\ldots,c-1\}\to[1,M]$ there exist
\begin{itemize}
\item a block $(K',S,e')$ with $\dim K'=Rc$,
\item an orthogonal decomposition $K'=\cH\oplus\cG$,
\item isometries $J_\sigma:K\to\cH$ with mutually orthogonal ranges, one
for each group,
\item an operator $D$ on $K'$, the \emph{comparison operator},
\end{itemize}
such that, with the embedding
\[
 V=J\ \text{ in conversion},\qquad
 V=(J_-+J_+)/\sqrt2\ \text{ in separation},
\]
we have $e'=Ve$ and the following properties.
\begin{enumerate}[label=\textup{(E\arabic*)},ref=\textup{(E\arabic*)},leftmargin=*]
\item\label{E:D} \emph{Comparison operator.} The subspaces $\cH$,
$\cG$, $J_\sigma K$ and $VK$ reduce $D$, and $DJ_\sigma=J_\sigma t$. In
particular $DV=Vt$ and $D^*V=Vt^*$. On the orthogonal complement of the
copies $J_\sigma K$ in $\cH$, $D$ is an orthogonal sum of copies of
$F_d$. On $\cG$, $D$ is an orthogonal sum of truncated weighted shifts
with weights $\omega(i+1)/\omega(i)$, $d\le i<c-1$.
\item\label{E:prefix} \emph{Exact prefix.} $S^iVe=Vt^ie$ for
$0\le i<d$.
\item\label{E:short} \emph{Short powers.} For every polynomial $p$ of
degree at most $d$,
\begin{align}
 \norm{p(S)-p(D)}&\le\eta\,|p|_1,\label{short}\\
 \norm{p(S)}&\le\max\{\norm{p(t)},(1+\tau)|p|_1\}+\eta\,|p|_1 .
 \label{low}
\end{align}
\item\label{E:all} \emph{All powers.} $\norm{S^k}\le C_*$ for every
$k\ge0$.
\item\label{E:safe} \emph{Protected powers.} If $\omega$ protects $k$,
where $d\le k<Rc$, then
\begin{equation}\label{safepowers}
 \norm{S^k}\le1+\tau,\qquad
 \max\{\norm{S^k|_{\cH}},\norm{(S^k)^*|_{\cH}}\}\le\eta .
\end{equation}
\item\label{E:long} \emph{The long power.} In conversion,
$J^*S^cJ=q(t)$ and
\begin{align}
 \max\{\norm{S^cJ-Jq(t)},\norm{(S^c)^*J-Jq(t)^*}\}&\le\eta,\label{conv}\\
 \max\{1,\norm{q(t)}\}\le\norm{S^c}&\le\max\{1,\norm{q(t)}\}+\eta .
 \label{convnorm}
\end{align}
Moreover, with $\vartheta=\max\{1,|q(0)|\}+\eta/4$ and
$\Xi=\max\{2,\norm t,\norm{q(t)}\}+1$,
\begin{equation}\label{convaffine}
 \norm{S^{uc+r}}\le\max\{\norm{t^rq(t)^u},\vartheta^u,1+\tau\}
 +(u+1)\,\Xi^{u+r}\,\eta\qquad(u\ge1,\ 0\le r\le d).
\end{equation}
In separation, with $Z=J_+tJ_+^*-J_-tJ_-^*$,
\begin{equation}\label{sep}
 \norm{S^c-\lambda Z}\le2 .
\end{equation}
\item\label{E:orbit} \emph{Orbit coordinates.}
Let $x_p=S^pVe$, $0\le p<Rc$, be the orbit of the cyclic vector. Then
$x_{sc+i}\in\cH$ for $0\le s<R$ and $0\le i<d$, and there exist
$\gamma>0$ and an orthonormal basis
$(\phi_{s,i})_{0\le s<R,\,d\le i<c}$ of $\cG$ such that
\begin{equation}\label{orbitcoordinates}
 x_{sc+i}=\gamma\,\omega(i)\,\phi_{s,i}\qquad(0\le s<R,\ d\le i<c).
\end{equation}
\item\label{E:chain} \emph{The two copies.} In separation, with
$x_p$ as in \ref{E:orbit},
\[
 x_p\perp J_-K\ \ (p\ge mc),\qquad
 J_+K=\spn\{x_p:(m+1)c\le p<(m+1)c+d\} .
\]
\end{enumerate}
\end{proposition}

Note that $m_0$, $M$ and $C_*$ depend neither on $\tau$ nor on $c$ and
$\omega$. This independence is what makes the order of the choices in
the schedule of Section~\ref{schedule} possible. The constant $C_*$ is
obtained in \ref{S:heads}, the protection level $b$ is then chosen in
\ref{S:b} so large that it absorbs $C_*$, and only afterwards is the
row length $c$ taken in \ref{S:c}, from a window which depends on $b$.
Combined with Lemma~\ref{weights} the proposition gives the
form in which it is used in the main construction.

\begin{corollary}[Extension step adapted to $\ell$]\label{finitecor}
Let $m,R,M,C_*$ be as in Proposition~\textup{\ref{finiteprop}}, let
$b\ge1$ be an integer and let $F\subseteq\N$ satisfy \eqref{affine},
for instance $F=\N$. For arbitrarily large integers $c\in F$ with
$c>2d$ there is an extension
$(K',S,Ve)$ as in Proposition~\textup{\ref{finiteprop}} such that
\eqref{safepowers} holds for every $k$ with $d\le k<Rc$ and
$\ell(k)\le b$, and such that the weights in \ref{E:D} lie in
$[\rho^{-1},\rho]$ with $\rho=(1+\tau)^{1/(d+b)}$. Moreover
$\norm{S^k}\ge1$ for every such $k$.
\end{corollary}

\begin{proof}
Apply Lemma~\ref{weights} with $R,d,b,M,\tau$, this $\rho$ and the set
$F$, with $c$ chosen so that \eqref{lastassertion} holds, and use the
resulting profile in Proposition~\ref{finiteprop}.

For the last assertion let $d\le k<Rc$ with $\ell(k)\le b$, and write
$Rc-1-k=sc+i$ with $0\le s<R$ and $0\le i<c$. If $i<d$, then
$k=(R-s)c-(i+1)$ with $1\le R-s\le R$ and $i+1\le d$, contrary to
\eqref{lastassertion}. Hence $sc+i$ is a tail position, and
\ref{E:orbit} gives
\[
 \norm{S^kx_{sc+i}}=\norm{x_{Rc-1}}=\gamma M\ge\gamma\,\omega(i)
 =\norm{x_{sc+i}} . \qedhere
\]
\end{proof}

\smallskip
\noindent\textit{How the properties are used.}
Properties \ref{E:D}, \ref{E:prefix} and \ref{E:short} say that $S$
almost extends $t$. They make the tower converge and give the
telescoping estimates of Lemma~\ref{limitlemma}. Property \ref{E:all}
bounds the powers which are not protected, and \ref{E:safe} gives
\eqref{env} and \eqref{stability} for the protected ones
(Proposition~\ref{powerbounds}). Property \ref{E:long} carries the
dynamics. In conversion it turns the polynomial $q$ into the power
$S^c$, and the polynomials $z^rq^u$ into the powers $S^{uc+r}$
(Proposition~\ref{convprop}), and in separation it distinguishes
the two copies of $K$ (Lemma~\ref{transfersep}). Property
\ref{E:orbit} gives the orbit basis of Theorem~\ref{thm:B}
(Proposition~\ref{orbitbasis}), and \ref{E:chain} is used to pass from
one copy to the other (Lemma~\ref{reach}).

\smallskip
\noindent\textit{Plan of the proof.}
The rest of this section proves Proposition~\ref{finiteprop}.
Section~\ref{constrsec} describes the construction in terms of four
parameters $\Gamma,m,\gamma,M$ and shows that the chain is a basis
(Lemma~\ref{chainlemma}). This gives \ref{E:prefix}, \ref{E:orbit} and
\ref{E:chain}. Section~\ref{headsec} computes the long power on the
heads and Section~\ref{tailsec} computes all the powers on the tails.
Together they give \ref{E:long}, except for the affine estimate
\eqref{convaffine} (Lemma~\ref{longlemma}).
Lemma~\ref{shortlemma} proves \ref{E:short} and Lemma~\ref{safelemma}
proves \ref{E:safe}. The parameters are chosen in
Section~\ref{paramsec}, where \ref{E:all} and \eqref{convaffine} are
also proved.

\subsection{The construction}\label{constrsec}

\begin{construction}\label{constr}
Let $\Gamma>0$, $\gamma>0$, $M>1$ be real numbers, $m\ge3$ and $c>2d$
integers, and $\omega:\{d,\ldots,c-1\}\to[1,M]$ an admissible profile.

\smallskip
\noindent\textup{(1)} \emph{Rows.} Each group has $m+1$ rows, labelled
$(\sigma,r)$ with $r=0,\ldots,m$. They are ordered with the group $-$
before the group $+$, and $s\in\{0,\ldots,R-1\}$ denotes the resulting
global index. Thus $s=r$ in conversion and in the group $-$, and $s=m+1+r$ in
the group $+$.

\smallskip
\noindent\textup{(2)} \emph{The space.} For each row $s$ let $\cH_s$ be
a Hilbert space of dimension $d$, its \emph{head}, and $\cG_s$ a Hilbert
space with orthonormal basis $(\phi_{s,i})_{d\le i<c}$, its \emph{tail}.
Put
\[
 K'=\bigoplus_{s=0}^{R-1}(\cH_s\oplus\cG_s),\qquad
 \cH=\bigoplus_s\cH_s,\qquad\cG=\bigoplus_s\cG_s ,
\]
all sums being orthogonal. For row $0$ of group $\sigma$ fix a unitary
$J_\sigma$ from $K$ onto the head of that row. For the rows $(\sigma,r)$
with $r\ge1$ fix a unitary $\iota_{\sigma,r}$ from $\C^d$ onto the head.
We regard $J_\sigma$ and $\iota_{\sigma,r}$ as isometries into $K'$.

\smallskip
\noindent\textup{(3)} \emph{Group columns.} For each group put
\begin{equation}\label{headparams}
 L_\sigma=q_\sigma(F_d),\qquad
 \vartheta_\sigma=\max\{1,|q_\sigma(0)|\}+\frac\eta4,\qquad
 v_r=\frac{m-r}{m-1},\qquad
 G_{\sigma,r}=\Gamma\,\vartheta_\sigma^{\,r-1}\quad(1\le r\le m),
\end{equation}
and define $H_{\sigma,r}:\C^d\to\cH$ recursively by
\begin{equation}\label{recursion}
 H_{\sigma,0}=J_\sigma U,\qquad
 H_{\sigma,r}=v_r\,H_{\sigma,r-1}L_\sigma+G_{\sigma,r}\,\iota_{\sigma,r}
 \quad(1\le r\le m).
\end{equation}
Thus $H_{\sigma,r}$ maps into the heads of the rows $0,\ldots,r$ of
group $\sigma$.

\smallskip
\noindent\textup{(4)} \emph{Head columns of the chain.} For each row
$s$ define $Y_s:\C^d\to\cH$ as follows. In conversion
$Y_s=H_{0,s}$ for $0\le s\le m$. In separation
\begin{equation}\label{chaincolumns}
 Y_r=\frac{H_{-,r}+H_{+,r}}{\sqrt2},\qquad
 Y_{m+1+r}=\frac{H_{+,r}}{\sqrt2}\qquad(0\le r\le m).
\end{equation}
In both cases $Y_0=VU$, and we put $Y_s=0$ for $s\ge R$. In separation
the group columns are recovered from the $Y_s$ by
\begin{equation}\label{groupcolumns}
 H_{+,r}=\sqrt2\,Y_{m+1+r},\qquad
 H_{-,r}=\sqrt2\,(Y_r-Y_{m+1+r})\qquad(0\le r\le m).
\end{equation}

\smallskip
\noindent\textup{(5)} \emph{The diagonal and the chain.}
On $\cG$ put
\[
 W\phi_{s,i}=\omega(i)\phi_{s,i},\qquad \Omega=\gamma W .
\]
Each of the $R$ diagonal blocks of $W$ is identical. Define
\begin{equation}\label{chain}
 x_{sc+i}=\begin{cases}
 Y_s\bu_i,&0\le i<d,\\
 \gamma\omega(i)\phi_{s,i},&d\le i<c .
 \end{cases}
\end{equation}
The tail coordinates are mutually orthogonal, including those in
corresponding rows of the two groups.

\smallskip
\noindent\textup{(6)} \emph{The operators.} Let
$X:\C^{Rc}\to K'$ be the \emph{chain map}, $X\bu_p=x_p$, and let
$F=F_{Rc}$. By Lemma~\textup{\ref{chainlemma}} below, $X$ is invertible,
and we put
\[
 S=XFX^{-1},\qquad\text{that is,}\qquad
 Sx_p=x_{p+1}\ (p<Rc-1),\quad Sx_{Rc-1}=0 .
\]
The comparison operator is $D=D_\cH\oplus D_\cG$, where $D_\cH$ is
$J_\sigma tJ_\sigma^*$ on each copy $J_\sigma K$ and
$\iota_{\sigma,r}F_d\,\iota_{\sigma,r}^*$ on each of the other heads, and
\begin{equation}\label{DG}
 D_\cG\,\phi_{s,i}=\frac{\omega(i+1)}{\omega(i)}\,\phi_{s,i+1}
 \quad(d\le i<c-1),\qquad D_\cG\,\phi_{s,c-1}=0 .
\end{equation}
Finally $V$ is as in Proposition~\textup{\ref{finiteprop}} and $e'=Ve$.
\end{construction}

The group columns carry the recursion which produces the long power
$S^c$. The chain runs through the columns $Y_s$. In conversion the two
families coincide. In separation they differ, and the reason for
\eqref{chaincolumns} is that the chain then starts at the cyclic
vector, $x_0=Y_0\bu_0=VU\bu_0=Ve$. The chain is therefore the orbit of
$Ve$ under $S$, in both types of step.

\smallskip
\noindent\textit{Why the recursion has this form.}
The long power $S^c$ moves each chain vector to the same column of the
next row. We shall see in Lemma~\ref{headlemma} that it also maps each
group column to the next one, $S^cH_{\sigma,r}=H_{\sigma,r+1}$ for
$0\le r<m$, while the last row is described by \eqref{rowshift}. For
$r=0$ the recursion \eqref{recursion} therefore reads
\[
 S^cJ_\sigma U=H_{\sigma,1}=J_\sigma UL_\sigma+\Gamma\,\iota_{\sigma,1}
 =J_\sigma q_\sigma(t)U+\Gamma\,\iota_{\sigma,1} .
\]
Thus $S^c$ acts on the copy $J_\sigma K$ as $q_\sigma(t)$, up to an
error of size $\Gamma\norm{U^{-1}}$, which is small when $\Gamma$ is
small. The error term cannot be omitted. It opens a new head, and
without it the columns of the chain would be linearly dependent. On the
new heads the long power acts essentially as a weighted shift from each
row to the next,
$\iota_{\sigma,r}\mapsto\vartheta_\sigma\iota_{\sigma,r+1}$.
The factors $v_r$ decrease from $v_1=1$ to $v_m=0$ in steps of
$1/(m-1)$. They switch off the term $H_{\sigma,r-1}L_\sigma$ gradually,
at the cost of an error of order $m^{-1}$, so that the last row of
each group consists of new directions only. The scalars $G_{\sigma,r}$
grow geometrically, with a ratio $\vartheta_\sigma$ larger than the
spectral radius $|q_\sigma(0)|$ of $L_\sigma$. This keeps the norm of
$H_{\sigma,r}$ comparable with $G_{\sigma,r}$, uniformly in $m$.

We call $p=sc+i$ a \emph{head position} if $i<d$ and a \emph{tail
position} if $i\ge d$. Let $\Pi$ be the orthogonal projection of
$\C^{Rc}$ onto the span of the $\bu_p$ at tail positions. We identify the
range of $\Pi$ with $\cG$ by $\bu_{sc+i}\leftrightarrow\phi_{s,i}$, and
we regard the block columns $Y_s$ together as one map $Y$ from
$(I-\Pi)\C^{Rc}$, the orthogonal sum of $R$ copies of $\C^d$, to $\cH$.

\begin{lemma}[The chain map]\label{chainlemma}
$Y$ is an isomorphism onto $\cH$, and
\begin{equation}\label{Xsplit}
 X=Y\oplus\Omega=Y\oplus\gamma W
\end{equation}
with respect to $\C^{Rc}=(I-\Pi)\C^{Rc}\oplus\Pi\C^{Rc}$ and
$K'=\cH\oplus\cG$. In particular $X$ is invertible and
\begin{equation}\label{condX}
 \norm X\le\max\{\norm Y,\gamma M\},\qquad
 \norm{X^{-1}}\le\max\{\norm{Y^{-1}},1/\gamma\}.
\end{equation}
Moreover $(K',S,Ve)$ is a block, the chain is the orbit of its cyclic
vector,
\begin{equation}\label{orbitischain}
 S^pVe=x_p\qquad(0\le p<Rc),
\end{equation}
and \ref{E:prefix}, \ref{E:orbit} and \ref{E:chain} hold.
\end{lemma}

\begin{proof}
By \eqref{recursion}, $H_{\sigma,r}$ maps into the heads of the rows
$0,\ldots,r$ of group $\sigma$, and its component in the head of row
$r$ is $J_\sigma U$ for $r=0$ and $G_{\sigma,r}\iota_{\sigma,r}$ for
$r\ge1$, an isomorphism onto that head. Thus the group columns together
form a block triangular map with invertible diagonal blocks, which is
an isomorphism of the orthogonal sum of $R$ copies of $\C^d$ onto
$\cH$. In conversion this map is $Y$. In separation $Y$ is obtained
from it by the change of columns \eqref{chaincolumns}, which is
invertible with inverse \eqref{groupcolumns}. So $Y$ is an isomorphism
in both cases. The splitting \eqref{Xsplit} is the definition
\eqref{chain}. Since $1\le\omega\le M$, we have
$\norm\Omega\le\gamma M$ and $\norm{\Omega^{-1}}\le1/\gamma$, which
gives \eqref{condX}. Next,
$x_i=Y_0\bu_i=VU\bu_i=Vt^ie$ for $0\le i<d$. In particular $x_0=Ve$ is
a unit vector, and $(x_p)_p=(S^px_0)_p$ is a basis of $K'$. This gives
the block property, \eqref{orbitischain} and \ref{E:prefix}. Property
\ref{E:orbit} is then the definition \eqref{chain}, because the columns
$Y_s$ map into $\cH$.

It remains to prove \ref{E:chain}. Let the step be a separation. The
chain vectors at positions $p\ge mc$ are the columns of $Y_m$, the
columns of $Y_s$ for $s>m$, and tail chain vectors. Since $v_m=0$, we
have $H_{\pm,m}=G_{\pm,m}\iota_{\pm,m}$, so the columns of $Y_m$ lie in
the sum of the heads of the rows $(-,m)$ and $(+,m)$. For $s>m$ the
columns of $Y_s$ lie in the heads of the group $+$, by
\eqref{chaincolumns}. All these vectors are orthogonal to $J_-K$.
Finally the head columns of row $m+1$ are
$x_{(m+1)c+i}=Y_{m+1}\bu_i=J_+U\bu_i/\sqrt2$, $0\le i<d$, and they
span $J_+K$.
\end{proof}

\subsection{The heads}\label{headsec}

\begin{lemma}[Head recursion]\label{headlemma}
\leavevmode
\begin{enumerate}[label=\textup{(\alph*)}]
\item $D_\cH H_{\sigma,r}=H_{\sigma,r}F_d$ for every group column.
Consequently $D_\cH Y_s=Y_sF_d$ for every row $s$.
\item $S^c$ maps $\cH$ into $\cH$, and it acts on the group columns as
the shift of the rows given by
\begin{equation}\label{rowshift}
 S^cH_{\sigma,r}=H_{\sigma,r+1}\quad(0\le r<m),\qquad
 S^cH_{\sigma,m}=
 \begin{cases}H_{+,0}&\text{in separation, for }\sigma=-,\\
  0&\text{otherwise.}\end{cases}
\end{equation}
\item For each group $\sigma$,
\begin{align}
 S^cJ_\sigma&=J_\sigma q_\sigma(t)+\Gamma\,\iota_{\sigma,1}U^{-1},
 \label{first}\\
 S^c\iota_{\sigma,r}&=\vartheta_\sigma\,\iota_{\sigma,r+1}
    +\frac{v_{r+1}-v_r}{G_{\sigma,r}}\,H_{\sigma,r}L_\sigma
                      \qquad(1\le r<m),\label{middle}\\
 S^c\iota_{\sigma,m}&=
 \begin{cases}G_{-,m}^{-1}\,J_+U&\text{in separation, for }\sigma=-,\\
  0&\text{otherwise.}\end{cases}\label{lastrow}
\end{align}
\item For $1\le r\le m$,
\begin{equation}\label{Theta}
 \frac{\norm{H_{\sigma,r}}}{G_{\sigma,r}}\le\Theta_\sigma
 :=\Big(1+\frac{\vartheta_\sigma\norm U}{\Gamma}\Big)
     \sum_{l\ge0}\vartheta_\sigma^{-l}\norm{L_\sigma^l}<\infty .
\end{equation}
The constant $\Theta_\sigma$ does not depend on $m$.
\end{enumerate}
\end{lemma}

\begin{proof}
(a) For $r=0$, $D_\cH J_\sigma U=J_\sigma tU=J_\sigma UF_d$. For
$r\ge1$ apply $D_\cH$ to \eqref{recursion}. By induction and since
$L_\sigma$ commutes with $F_d$,
\[
 D_\cH H_{\sigma,r}=v_rH_{\sigma,r-1}F_dL_\sigma
   +G_{\sigma,r}\iota_{\sigma,r}F_d=H_{\sigma,r}F_d .
\]
The assertion for $Y_s$ follows, because each $Y_s$ is a linear
combination of group columns.

(b) $S^c$ sends $x_p$ to $x_{p+c}$, the chain vector in the same column
of the next row, or to zero. Thus $S^cY_s=Y_{s+1}$ for every $s$, where
$Y_s=0$ for $s\ge R$, and in particular $S^c\cH\subseteq\cH$. In
conversion this is \eqref{rowshift}. In
separation \eqref{groupcolumns} gives
$S^cH_{+,r}=\sqrt2\,Y_{m+2+r}$, which is $H_{+,r+1}$ for $r<m$ and zero
for $r=m$, and
$S^cH_{-,r}=\sqrt2\,(Y_{r+1}-Y_{m+2+r})$, which is $H_{-,r+1}$ for $r<m$
and $\sqrt2\,Y_{m+1}=H_{+,0}$ for $r=m$.

(c) Since $UF_d=tU$ we have $UL_\sigma=q_\sigma(t)U$. This holds for
polynomials of any degree, because the terms of degree at least $d$
vanish on both sides. Hence, by (b) and \eqref{recursion} with $r=1$ and
$v_1=1$,
\[
 S^cJ_\sigma U=H_{\sigma,1}=J_\sigma UL_\sigma+\Gamma\iota_{\sigma,1}
 =J_\sigma q_\sigma(t)U+\Gamma\iota_{\sigma,1},
\]
which is \eqref{first}. For $1\le r<m$ solve \eqref{recursion} for
$G_{\sigma,r}\iota_{\sigma,r}$ and apply $S^c$, using (b) and then
\eqref{recursion} for $r+1$, to obtain
\[
 G_{\sigma,r}S^c\iota_{\sigma,r}
 =H_{\sigma,r+1}-v_rH_{\sigma,r}L_\sigma
 =G_{\sigma,r+1}\iota_{\sigma,r+1}+(v_{r+1}-v_r)H_{\sigma,r}L_\sigma .
\]
This is \eqref{middle}. Finally $v_m=0$ gives
$H_{\sigma,m}=G_{\sigma,m}\iota_{\sigma,m}$, and by \eqref{rowshift}
$S^cH_{\sigma,m}$ is $H_{+,0}=J_+U$ in separation for $\sigma=-$, and
zero otherwise. This is \eqref{lastrow}.

(d) Iterating \eqref{recursion} gives
\[
 H_{\sigma,r}=\sum_{l=0}^{r-1}\Big(\prod_{i=r-l+1}^{r}v_i\Big)\,
   G_{\sigma,r-l}\,\iota_{\sigma,r-l}L_\sigma^{\,l}
   +\Big(\prod_{i=1}^{r}v_i\Big)J_\sigma UL_\sigma^{\,r},
\]
where an empty product is $1$. Since $0\le v_i\le1$,
$G_{\sigma,r-l}=\vartheta_\sigma^{-l}G_{\sigma,r}$ and
$G_{\sigma,r}=\Gamma\vartheta_\sigma^{\,r-1}$, it follows that
\[
 \frac{\norm{H_{\sigma,r}}}{G_{\sigma,r}}
 \le\sum_{l=0}^{r-1}\vartheta_\sigma^{-l}\norm{L_\sigma^l}
  +\frac{\vartheta_\sigma\norm U}{\Gamma}\,
    \vartheta_\sigma^{-r}\norm{L_\sigma^r}.
\]
The series in \eqref{Theta} converges because the spectral radius of
$L_\sigma=q_\sigma(F_d)$ is $|q_\sigma(0)|<\vartheta_\sigma$.
\end{proof}

Part (a) identifies the compression of $S$ to $\cH$ with $D_\cH$.
Every head has length $d$, even for target polynomials of large degree.
To estimate $S^c|_\cH$ using part (c), define $B_\cH$ to act on
$J_\sigma K$ as $J_\sigma q_\sigma(t)J_\sigma^*$ and on the remaining
heads as the weighted shift
$\iota_{\sigma,r}\mapsto\vartheta_\sigma\iota_{\sigma,r+1}$ for
$1\le r<m$, $\iota_{\sigma,m}\mapsto0$.

\begin{lemma}[The long power on the heads]\label{longhead}
We have
\begin{equation}\label{headapprox}
 \norm{S^c|_{\cH}-B_\cH}\le\Gamma\norm{U^{-1}}
 +\max_\sigma\frac{\Theta_\sigma\norm{L_\sigma}}{m-1}
 +\varepsilon_{\rm tr},
\end{equation}
where $\varepsilon_{\rm tr}=\norm U/(\Gamma\vartheta_-^{\,m-1})$ in
separation and $\varepsilon_{\rm tr}=0$ in conversion.
\end{lemma}

\begin{proof}
By Lemma~\ref{headlemma}(c) the difference is the sum of three
operators. The first is $\Gamma\iota_{\sigma,1}U^{-1}J_\sigma^*$ on the
copies $J_\sigma K$. For the two groups of a separation step these have
orthogonal domains and orthogonal ranges, so the norm of their sum is
the maximum of the two norms, at most $\Gamma\norm{U^{-1}}$. The second
acts on the heads $1\le r<m$ of each group by the last term of
\eqref{middle}. Since $v_{r+1}-v_r=-1/(m-1)$, it maps a vector
$y=\sum_{r=1}^{m-1}\iota_{\sigma,r}y_r$ to
$-(m-1)^{-1}A_\sigma\big((L_\sigma y_r)_r\big)$, where
\[
 A_\sigma(z_1,\ldots,z_{m-1})=\sum_{r=1}^{m-1}G_{\sigma,r}^{-1}H_{\sigma,r}z_r
\]
on the orthogonal sum of $m-1$ copies of $\C^d$. We claim that
$\norm{A_\sigma}\le\Theta_\sigma$. By the expansion of $H_{\sigma,r}$
in the proof of Lemma~\ref{headlemma}(d), $A_\sigma$ is the sum of the
operators $A_{\sigma,l}$, $0\le l\le m-1$, where $A_{\sigma,l}$ collects
the terms which map the entry $z_r$ into the head of row $r-l$:
\[
 A_{\sigma,l}(z_r)_r=\sum_{r>l}a_{r,l}\,\vartheta_\sigma^{-l}\,
 \iota_{\sigma,r-l}L_\sigma^{\,l}z_r
 +a_{l,l}\,\frac{\vartheta_\sigma}{\Gamma}\,\vartheta_\sigma^{-l}\,
 J_\sigma UL_\sigma^{\,l}z_l ,
\]
with coefficients $0\le a_{r,l}\le1$, the last term being present only
for $l\ge1$. For fixed $l$ the summands act on different entries $z_r$ and have
mutually orthogonal ranges, because they lie in different heads. So
the norm of $A_{\sigma,l}$ is the maximum of the norms of its summands,
and
\[
 \norm{A_{\sigma,l}}\le\max\Big\{1,\frac{\vartheta_\sigma\norm U}{\Gamma}\Big\}
 \vartheta_\sigma^{-l}\norm{L_\sigma^{\,l}},
\]
and summing over $l$ gives $\norm{A_\sigma}\le\Theta_\sigma$, by
\eqref{Theta}. So the second operator has norm at most
$\Theta_\sigma\norm{L_\sigma}/(m-1)$ on each group. Again the two
groups have orthogonal domains and ranges. The third is the transition
\eqref{lastrow} from the last head of the first group to the second
group, of norm at most $\norm U/G_{-,m}$.
\end{proof}

\subsection{The powers on the tails}\label{tailsec}

Put $F^{(k)}_{\cG\cG}=\Pi F^k\Pi|_{\cG}$ under the coordinate
identification above. This is the block of $F^k$ from tail positions to
tail positions. If $i+k=uc+j$, $0\le j<c$, then
\begin{equation}\label{FG}
 F^{(k)}_{\cG\cG}\phi_{s,i}=
 \begin{cases}
 \phi_{s+u,j},&j\ge d,\ s+u<R,\\
 0,&\text{otherwise}.
 \end{cases}
\end{equation}

\begin{lemma}[Diagonal compression]\label{taillemma}
For every $k\ge0$,
\begin{equation}\label{cancel}
 P_\cG S^k|_{\cG}=\Omega F^{(k)}_{\cG\cG}\Omega^{-1}.
\end{equation}
Every non-zero entry is $\omega(j)/\omega(i)$ for the transition
in \eqref{FG}. In particular $S^c$ leaves $\cG$ invariant and
$S^c\phi_{s,i}=\phi_{s+1,i}$ if $s<R-1$, and zero otherwise.
\end{lemma}
\begin{proof}
By \eqref{Xsplit}, $X$ and $X^{-1}$ are block diagonal for the
splittings into head and tail coordinates, and their tail blocks are
$\Omega$ and $\Omega^{-1}$. Compressing $S^k=XF^kX^{-1}$ to $\cG$
gives \eqref{cancel}, and \eqref{FG} identifies the non-zero entries.
The last assertion
follows from \eqref{chain}, since the column is unchanged after
$c$ steps and hence both diagonal factors are the same.
\end{proof}

\subsection{The long power}

\begin{lemma}\label{longlemma}
Suppose that each of the three terms on the right of \eqref{headapprox}
is at most $\eta/6$. Then \ref{E:long} holds, with the exception of the
affine estimate \eqref{convaffine}.
\end{lemma}

\begin{proof}
By Lemmas~\ref{headlemma}(b) and~\ref{taillemma}, $\cH$ and $\cG$ are
complementary orthogonal invariant subspaces for $S^c$, hence reduce it.
The restriction $S^c|_\cG$ is a partial isometry of norm one since
$R\ge2$. Also $\norm{S^c|_\cH-B_\cH}\le\eta/2$ by Lemma~\ref{longhead}.

\emph{Conversion.} By \eqref{first},
$S^cJ-Jq(t)=\Gamma\iota_1U^{-1}$ has norm at most $\eta/6$ and range
orthogonal to $JK$, so $J^*S^cJ=q(t)$. Since $JK$ reduces $B_\cH$ and
$B_\cH J=Jq(t)$, we have $B_\cH^*J=Jq(t)^*$ and therefore
$\norm{(S^c)^*J-Jq(t)^*}\le\norm{S^c|_\cH-B_\cH}\le\eta/2$. This proves
\eqref{conv}. Next, $\sigma(q(t))=\{q(0)\}$ by nilpotence of $t$, so
$|q(0)|\le\norm{q(t)}$ and
$\norm{B_\cH}=\max\{\norm{q(t)},\vartheta\}\le\max\{1,\norm{q(t)}\}+\eta/4$.
Hence
\[
 \norm{S^c}=\max\{\norm{S^c|_\cH},\norm{S^c|_\cG}\}
 \le\max\{1,\norm{q(t)}\}+\frac{3\eta}4 .
\]
The lower bound in \eqref{convnorm} follows from $J^*S^cJ=q(t)$ and
$\norm{S^c|_\cG}=1$.

\emph{Separation.} Here $q_\pm(t)=\pm\lambda t$ and
$\vartheta_\pm=1+\eta/4$. The operator $B_\cH-\lambda Z|_\cH$ consists
only of the weighted shifts on the heads $r\ge1$ and has norm
$1+\eta/4$. Hence $\norm{(S^c-\lambda Z)|_\cH}\le1+3\eta/4$, while on
$\cG$ the operator $Z$ vanishes and $S^c$ has norm one. Both subspaces
reduce $S^c-\lambda Z$, which gives \eqref{sep}.
\end{proof}

The affine estimate \eqref{convaffine} does not follow from the
hypothesis of Lemma~\ref{longlemma}. That hypothesis controls the action
of $S^c$ on the heads, and on the tails the scale $\gamma$ cancels at
the power $c$. It reappears at the next powers. For instance
$S^{c+d}Ve=x_{c+d}=\gamma\,\omega(d)\,\phi_{1,d}$, so that
$\norm{S^{c+d}}\ge\gamma$, and $\gamma$ is not restricted by that
hypothesis. The estimate \eqref{convaffine} is proved in
Section~\ref{paramsec}, after $\gamma$ has been chosen.

\subsection{The comparison operator and the short powers}

With respect to $K'=\cH\oplus\cG$ and the corresponding splitting of
$\C^{Rc}$, \eqref{Xsplit} gives for every $k\ge0$
\begin{equation}\label{blockSk}
 S^k=\begin{pmatrix}
 Y\,F^{(k)}_{\cH\cH}Y^{-1}
   &Y\,F^{(k)}_{\cH\cG}\,\Omega^{-1}\\[3pt]
 \Omega\,F^{(k)}_{\cG\cH}Y^{-1}
   &\Omega\,F^{(k)}_{\cG\cG}\,\Omega^{-1}
 \end{pmatrix},
\end{equation}
where the subscripts refer to this splitting and are ordered as the
indices of the entries of a matrix. For $\mathcal X,\mathcal Y\in\{\cH,\cG\}$
the block $F^{(k)}_{\mathcal X\mathcal Y}$ of $F^k$ maps the coordinates of
$\mathcal Y$ to the coordinates of $\mathcal X$. Thus
\[
 F^{(k)}_{\cH\cH}=(I-\Pi)F^k(I-\Pi),\qquad
 F^{(k)}_{\cH\cG}=(I-\Pi)F^k\Pi,\qquad
 F^{(k)}_{\cG\cH}=\Pi F^k(I-\Pi)
\]
are the blocks of $F^k$ from head positions to head positions, from
tail positions to head positions, and from head positions to tail
positions, and $F^{(k)}_{\cG\cG}$ is the block of \eqref{FG}. The four coordinate
compressions of $F^k$ are partial permutation matrices. In particular
they are contractions, and deleting any subset of entries preserves
this property. We shall use two consequences.
\begin{itemize}
\item Let $\kappa\ge1$. If each head position that lands in a tail
under $F^k$ lands in a column $j$ with $\omega(j)\le\kappa$, the lower
left corner of \eqref{blockSk} has norm at most
$\kappa\gamma\norm{Y^{-1}}$.
\item Let $\kappa\ge1$. If each tail position that lands in a head
starts in a column $i$ with $\omega(i)\ge M/\kappa$, then the non-zero
entries of the weighted partial permutation matrix
$F^{(k)}_{\cH\cG}\Omega^{-1}$ are at most $\kappa/(\gamma M)$, and the
upper right corner has norm at most $\kappa\norm Y/(\gamma M)$.
\end{itemize}

\begin{lemma}[Short powers]\label{shortlemma}
For $1\le k\le d$,
\begin{equation}\label{boundary}
 \norm{S^k-D^k}\le\max\left\{4\gamma\norm{Y^{-1}},
 \frac{2\norm Y}{\gamma M}\right\}.
\end{equation}
If the right-hand side is at most $\eta$, then \ref{E:short} holds.
\end{lemma}

\begin{proof}
Let $1\le k\le d$. The shift $F^k$ moves a head position $sc+i$, where
$i<d$, to column $i+k<2d<c$ of the same row. So this position lands in
the head of its row if $i+k<d$, and in the tail of its row, in a column
$j\le2d-1$, otherwise. Hence $F^{(k)}_{\cH\cH}$ is the direct sum of
$R$ copies of $F_d^{\,k}$, and the upper left corner of \eqref{blockSk}
is $D_\cH^k$ by Lemma~\ref{headlemma}(a). A tail position $sc+i$ stays
in the tail of its row if $i+k<c$. Otherwise $i\ge c-d$, and the
position lands in the head of the next row or is killed, because
$i+k-c<k\le d$. Hence the lower right corner is $D_\cG^k$, by
\eqref{cancel} and \eqref{DG}. So $S^k-D^k$ consists of the two
off-diagonal corners. By \eqref{admissible},
\begin{align*}
 \omega(j)&\le\omega(d)\rho^{\,j-d}\le(1+\tau)^2\le4
 &&(d\le j\le2d-1),\\
 \omega(i)&\ge M\rho^{-(c-1-i)}\ge\frac M{1+\tau}\ge\frac M2
 &&(c-d\le i\le c-1).
\end{align*}
The two observations above, with $\kappa=4$ and $\kappa=2$
respectively, bound the two corners. The norm of a matrix with zero
diagonal blocks is the maximum of the norms of its off-diagonal blocks,
by taking its product with its adjoint. This proves \eqref{boundary}.

Suppose now that the right-hand side of \eqref{boundary} is at most
$\eta$. Summing the estimates $\norm{S^k-D^k}\le\eta$, $1\le k\le d$,
with the weights $|p_k|$ gives \eqref{short}. By \ref{E:D}, which is
clear from the definition of $D$, and by \eqref{admissible},
\begin{equation}\label{Dk}
 \norm{D^k|_{J_\sigma K}}=\norm{t^k},\qquad
 \norm{D^k|_{\cH\ominus\bigoplus_\sigma J_\sigma K}}\le1,\qquad
 \norm{D^k|_{\cG}}\le\rho^k\le1+\tau\qquad(1\le k\le d).
\end{equation}
Since $p(D)$ is the orthogonal sum of copies of $p(t)$ and of operators
of norm at most $(1+\tau)|p|_1$ by \eqref{Dk}, \eqref{low} follows from
\eqref{short}.
\end{proof}

This direct comparison of the powers avoids a telescoping estimate,
which would cost a factor exponential in $d$ in the choice of the
parameters.

\subsection{The protected powers}

\begin{lemma}\label{safelemma}
Suppose that the right-hand side of \eqref{boundary} is at most
$\eta$. If $\omega$ protects $k$, where $d\le k<Rc$, then
\eqref{safepowers} holds.
\end{lemma}

\begin{proof}
Write $S^k=\begin{pmatrix}B_{11}&B_{12}\\ B_{21}&B_{22}\end{pmatrix}$ as
in \eqref{blockSk}. A position $sc+i$ is mapped by $F^k$ to
$sc+i+k=(s+u)c+j$, where $i+k=uc+j$, provided this is less than $Rc$. In
particular $i+k<Rc$ for every position that is not killed, so the
conditions of Definition~\ref{protect} apply.

By \eqref{tail2} no head position is mapped to a head position, so
$B_{11}=0$, and head positions are mapped to tail positions in columns
$j$ with $\omega(j)\le1+\tau\le2$. By \eqref{tail3} the tail positions
mapped to head positions lie in columns $i$ with $\omega(i)=M$. The two
observations following \eqref{blockSk} give
\[
 \norm{B_{21}}\le2\gamma\norm{Y^{-1}},\qquad
 \norm{B_{12}}\le\frac{\norm Y}{\gamma M},
\]
and both are at most half the right-hand side of \eqref{boundary},
hence at most $\eta/2$. By \eqref{cancel} and
\eqref{tail1}, $B_{22}$ has at most one non-zero entry in each row and
column, each of the form $\omega(j)/\omega(i)\le1+\tau$, so
$\norm{B_{22}}\le1+\tau$.
The tail positions sent to heads and those sent to tails are
disjoint. Also, the tail positions reached from heads and those
reached from tails are disjoint, since $F^k$ is injective on the
surviving coordinates. The change of basis $\Omega$ on the tails
is diagonal, so these orthogonality relations persist in
\eqref{blockSk}, whatever the head map $Y$. In other words
$B_{12}B_{22}^*=0$ and $B_{21}^*B_{22}=0$. Thus $B_{12}$, $B_{21}$ and
$B_{22}$, extended
by zero to $K'$, have pairwise orthogonal initial spaces and
pairwise orthogonal ranges. Since $\eta\le1$,
\[
 \norm{S^k}=\max\{\norm{B_{12}},\norm{B_{21}},\norm{B_{22}}\}
 \le1+\tau .
\]
Finally $S^k|_\cH=B_{21}$ and $(S^k)^*|_\cH=B_{12}^*$, because
$B_{11}=0$.
\end{proof}

\subsection{The choice of the parameters}\label{paramsec}

\begin{proof}[Proof of Proposition~\textup{\ref{finiteprop}}]
Choose the parameters of Construction~\ref{constr} in the following
order.
\begin{enumerate}[label=\textup{\arabic*.}]
\item $\Gamma=\eta/(6\norm{U^{-1}})$. This fixes the constants
$\Theta_\sigma$ of \eqref{Theta}.
\item Let $m_0\ge3$ be an integer such that
$\max_\sigma\Theta_\sigma\norm{L_\sigma}/(m_0-1)\le\eta/6$ and, in
separation, $\norm U/(\Gamma\vartheta_-^{\,m_0-1})\le\eta/6$. The latter
is possible because $\vartheta_->1$. Both inequalities then hold with
every integer $m\ge m_0$ in place of $m_0$. Fix such an $m$. This fixes
$R$, the group columns and the head map $Y$. The norms $\norm Y$ and
$\norm{Y^{-1}}$ do not depend on the choice of the unitaries $J_\sigma$
and $\iota_{\sigma,r}$, because another choice multiplies $Y$ on the
left by a unitary operator.
\item Put
\[
 \gamma=\frac{\eta}{4\norm{Y^{-1}}},\qquad
 M=\frac{8\norm Y\norm{Y^{-1}}}{\eta^2},\qquad C_*=M .
\]
\end{enumerate}
Then $M\ge8$ and
$4\gamma\norm{Y^{-1}}=2\norm Y/(\gamma M)=\eta$.
Thus the right-hand side of \eqref{boundary} equals $\eta$.
These choices
depend only on $(K,t,e)$, $\eta$, the type of the step and $m$.

Now let $c>2d$ and an admissible profile $\omega$ with values in
$[1,M]$ be given, and perform Construction~\ref{constr}. Property
\ref{E:D} is clear from the definition of $D$. In separation $VK$
reduces $D$ because $D$ acts as $t$ on both copies $J_\pm K$.
By Lemma~\ref{chainlemma}, $(K',S,Ve)$ is a block and \ref{E:prefix},
\ref{E:orbit} and \ref{E:chain} hold. Property
\ref{E:short} is Lemma~\ref{shortlemma},
\ref{E:safe} is Lemma~\ref{safelemma}, and \ref{E:long}, except for
\eqref{convaffine}, is Lemma~\ref{longlemma}. Next, by \eqref{condX},
\[
 \norm{S^k}=\norm{XF^kX^{-1}}\le\norm X\norm{X^{-1}}
 \le\frac{2\norm Y}{\eta}\,\frac{4\norm{Y^{-1}}}{\eta}=M
\]
for every $k\ge0$, which is \ref{E:all}.

It remains to prove \eqref{convaffine}. Let the step be a conversion,
and put $B=B_\cH\oplus S^c|_\cG$, where $B_\cH$ is the operator defined
before Lemma~\ref{longhead}. Then $\norm{S^c-B}\le\eta/2$ by that
lemma. The three mutually orthogonal subspaces $JK$, $\cH\ominus JK$ and
$\cG$ reduce $D$ and are invariant under $B$. Let $u\ge1$ and
$0\le r\le d$. On $JK$ the operator $D^rB^u$ is $Jt^rq(t)^uJ^*$. On
$\cH\ominus JK$ the operator $B^u$ maps the head of each row to the
head of the row $u$ places below, isometrically up to the factor
$\vartheta^u$, or to zero, and $D^r$ is a contraction there. On $\cG$
the operator $B^u=(S^c|_\cG)^u$ is a contraction by
Lemma~\ref{taillemma}, and $\norm{D^r|_\cG}\le1+\tau$ by \eqref{Dk}.
Hence
\[
 \norm{D^rB^u}\le\max\{\norm{t^rq(t)^u},\vartheta^u,1+\tau\}.
\]
By \eqref{low} for $p=z$, by \eqref{convnorm} and by the definition of
$B_\cH$, the norms of $S$, $S^c$ and $B$ are at most $\Xi$. Moreover
$\norm{S^r-D^r}\le\eta$ by \eqref{short}. Therefore
\[
 \norm{S^{uc+r}-D^rB^u}\le\norm{S^r}\,\norm{(S^c)^u-B^u}
 +\norm{S^r-D^r}\,\norm{B^u}
 \le\Xi^r\cdot u\,\Xi^{u-1}\,\frac\eta2+\eta\,\Xi^u
 \le(u+1)\,\Xi^{u+r}\,\eta ,
\]
which gives \eqref{convaffine}.
\end{proof}

\section{Polynomial tests}\label{tests}

Cyclicity of every non-zero vector will be proved by exhibiting, for
unit vectors $x,y$, a polynomial $p$ with $\ip{p(T)x}{y}\ne0$. The
polynomials are produced at a finite level and transported up the tower.
This section contains the finite-dimensional lemmas behind this
argument, in the form of \cite{B,BCNR} adapted to the present blocks.

The argument has three ingredients. A \emph{test} is a polynomial $p$
with small coefficients such that $\norm{p(t)}\le1$
(Definition~\ref{testdef}). First, two tests for the old block, one
for each copy of $K$, can be imitated by a single test for the new
block (Lemmas~\ref{transferconv} and~\ref{transfersep}). Iterating
this along the tower, a family of tests at a fixed level, indexed by
strings of signs, is imitated at any higher level by one test, up to a
summable error (Lemma~\ref{towertransfer}). Secondly, in a separation
step some test moves a vector which is seen from the copy $J_-K$ to a
vector which is seen from the copy $J_+K$, with a pairing bounded
below (Lemma~\ref{reach}). Thirdly, an averaging argument over the
strings of signs shows that, for any two unit vectors, at least half
of the strings see both vectors in this way. The first two ingredients
are proved in this section and the third in Section~\ref{cyclicsec}.

Throughout, $(K,t,e)$ is a block of dimension $d$ and $(K',S,Ve)$ is an
extension as in Proposition~\ref{finiteprop}, for some $c>2d$ and some
admissible profile. No protection property is needed. In particular
$\dim K'=Rc$.

\subsection{Tests and the mean of two operators}

\begin{definition}\label{testdef}
For a block $(K,t,e)$ of dimension $d$ and $\theta\ge0$, the set of
\emph{tests} is
\[
 \T_\theta(t)=\{p\in z^2\C[z]:\deg p<d,\ |p|_1\le\theta,\
                                      \norm{p(t)}\le1\}.
\]
It contains the zero polynomial.
\end{definition}

Tests are divisible by $z^2$ because the separating combinations in
Lemma~\ref{transfersep} produce $t^2$ on the two copies of $K$. The
bound on $|p|_1$ makes $p$ harmless on the parts of the comparison
operator other than the copies of $t$. There $p$ has norm at most
$(1+\tau)\theta$ by \eqref{Dk}.

Let
\[
 W_\pm=\sqrt2\,J_\pm^*\ \text{ in separation},\qquad
 W_-=W_+=J^*\ \text{ in conversion}.
\]
These are operators from $K'$ to $K$, and in both cases
\begin{equation}\label{W}
 W_\pm V=I_K,\qquad
 \tfrac12\sum_{\sigma=\pm}\norm{W_\sigma x}^2\le\norm x^2\quad(x\in K').
\end{equation}
For operators $B_-,B_+$ on $K$ define their \emph{mean}, an operator on
$K'$, by
\[
 \cM(B_-,B_+)=\tfrac12\sum_{\sigma=\pm}W_\sigma^*B_\sigma W_\sigma .
\]
Thus $\cM(B_-,B_+)=J_-B_-J_-^*+J_+B_+J_+^*$ in separation and
$\cM(B_-,B_+)=J\,\tfrac12(B_-+B_+)\,J^*$ in conversion. By \eqref{W} and
the Cauchy--Schwarz inequality,
\begin{equation}\label{meancontr}
 \norm{\cM(B_-,B_+)}\le\max\{\norm{B_-},\norm{B_+}\}.
\end{equation}

\begin{lemma}[Normalisation]\label{normal}
Let $B$ be an operator on $K'$ with $\norm B\le1$ and let
$f\in z^2\C[z]$ satisfy $\norm{f(S)-B}\le\varepsilon_0$. Delete from $f$
the terms of degree at least $Rc$ and divide the result by
$\max\{1,\norm{f(S)}\}$. The polynomial $g$ so obtained belongs to
$\T_{|f|_1}(S)$, its degree is at most $\deg f$, and
$\norm{g(S)-B}\le2\varepsilon_0$.
\end{lemma}

\begin{proof}
Since $S^{Rc}=0$ the deletion does not change $f(S)$. As
$\norm{f(S)}\le1+\varepsilon_0$, the division changes $f(S)$ by at most
$\varepsilon_0$. Neither operation increases $|f|_1$ or the degree.
\end{proof}

\subsection{Transfer of tests}

The next two lemmas say that the mean of two tests for $t$, evaluated at
$t$, is approximately a test for $S$, evaluated at $S$.

\begin{lemma}[Transfer at a conversion step]\label{transferconv}
In a conversion step, for every $\theta>0$ and all
$p_-,p_+\in\T_\theta(t)$ there is $g\in\T_\theta(S)$ with $\deg g<d$
and
\begin{equation}\label{transportconv}
 \norm{g(S)-\cM(p_-(t),p_+(t))}\le6\theta .
\end{equation}
\end{lemma}

\begin{proof}
Take $f=(p_-+p_+)/2$, so $|f|_1\le\theta$ and $\deg f<d$. By \ref{E:D}
and \eqref{Dk}, $f(D)$ equals $Jf(t)J^*=\cM(p_-(t),p_+(t))$ on $JK$ and
has norm at most $(1+\tau)\theta\le2\theta$ on the orthogonal complement,
which reduces $D$. By \eqref{short},
$\norm{f(S)-f(D)}\le\eta\theta\le\theta$. Hence
$\norm{f(S)-\cM(p_-(t),p_+(t))}\le3\theta$, and Lemma~\ref{normal}
applies, since the mean has norm at most one by \eqref{meancontr}.
\end{proof}

For a block $(K,t,e)$ of dimension $d$ put
\[
 \tnorm t=\max\Big\{2,\max_{0\le i<d}\norm{t^i}\Big\}.
\]

\begin{lemma}[Transfer at a separation step]\label{transfersep}
In a separation step with parameters $\lambda\ge2$ and $\eta$, for every
$\theta>0$ and all $p_-,p_+\in\T_\theta(t)$ there is
$g\in\T_{2\theta/\lambda}(S)$ with $\deg g<2c+d$ and
\begin{equation}\label{transport}
 \norm{g(S)-\cM(p_-(t),p_+(t))}\le
 \frac{4\theta(\tnorm t+1)(3\tnorm t+2)}{\lambda}
 +2\theta\,\eta\,\tnorm t(\tnorm t+3).
\end{equation}
In particular, given $(K,t,e)$, $\theta$ and $\beta>0$, the right-hand
side is at most $\beta$ as soon as
\begin{equation}\label{lambdacond}
 \lambda\ge\frac{8\theta(\tnorm t+1)(3\tnorm t+2)}{\beta}
 \qquad\text{and}\qquad
 \eta\le\frac{\beta}{4\theta\,\tnorm t(\tnorm t+3)} .
\end{equation}
These conditions do not involve the row length or the profile.
\end{lemma}

\begin{proof}
If $d\le2$ then $\T_\theta(t)=\{0\}$ and $g=0$ works. Let $d\ge3$ and
write $\varpi=\tnorm t$. Put
\[
 S_\lambda=S^c/\lambda,\qquad Z=J_+tJ_+^*-J_-tJ_-^* .
\]
By \eqref{sep}, \eqref{short} and \eqref{low} for $p=z$,
\begin{equation}\label{sepfacts}
 \norm{S_\lambda-Z}\le\frac2\lambda\le1,\qquad\norm{S-D}\le\eta,\qquad
 \norm S\le \varpi+1,\qquad\norm Z=\norm t\le \varpi .
\end{equation}
Since $DJ_\pm=J_\pm t$, we have $Z^2=J_+t^2J_+^*+J_-t^2J_-^*$ and
$DZ=J_+t^2J_+^*-J_-t^2J_-^*$, so
\[
 \tfrac12(Z^2\pm DZ)=J_\pm t^2J_\pm^* .
\]
We claim that
\begin{equation}\label{filter}
 \norm{\tfrac12(S_\lambda^2\pm SS_\lambda)-J_\pm t^2J_\pm^*}
 \le\Delta:=\frac{3\varpi+2}{\lambda}+\frac{\eta \varpi}{2}.
\end{equation}
Indeed, by \eqref{sepfacts}, $\norm{S_\lambda}+\norm Z\le2\varpi+1$, hence
$\norm{S_\lambda^2-Z^2}\le(2\varpi+1)\,2/\lambda$, and
\[
 \norm{SS_\lambda-DZ}\le\norm S\norm{S_\lambda-Z}+\norm{S-D}\norm Z
 \le\frac{2(\varpi+1)}{\lambda}+\eta \varpi .
\]
Now write $p_\pm=z^2\tilde p_\pm$, so that $\deg\tilde p_\pm<d-2$ and
$|\tilde p_\pm|_1\le\theta$, and take
\[
 f(z)=\frac{\tilde p_+(z)+\tilde p_-(z)}{2\lambda^2}\,z^{2c}
       +\frac{\tilde p_+(z)-\tilde p_-(z)}{2\lambda}\,z^{c+1}.
\]
Then $f\in z^2\C[z]$, $\deg f<2c+d$, $|f|_1\le\theta/\lambda^2+\theta/\lambda
\le2\theta/\lambda$ and
\[
 f(S)=\tilde p_+(S)\,\tfrac12(S_\lambda^2+SS_\lambda)
     +\tilde p_-(S)\,\tfrac12(S_\lambda^2-SS_\lambda).
\]
On the other hand $\cM(p_-(t),p_+(t))=\sum_\pm J_\pm p_\pm(t)J_\pm^*
=\sum_\pm\tilde p_\pm(D)\,J_\pm t^2J_\pm^*$. By \eqref{low} and
\eqref{short},
\[
 \norm{\tilde p_\pm(S)}\le(\varpi+1)\theta,\qquad
 \norm{\tilde p_\pm(S)-\tilde p_\pm(D)}\le\eta\theta .
\]
Together with \eqref{filter} and $\norm{t^2}\le \varpi$ this gives
\[
 \norm{f(S)-\cM(p_-(t),p_+(t))}
 \le2\theta\big((\varpi+1)\Delta+\eta \varpi\big).
\]
Lemma~\ref{normal} doubles this bound, and the result is the right-hand
side of \eqref{transport}.
\end{proof}

\subsection{Reaching one copy from the other}

\begin{lemma}[Reach]\label{reach}
In a separation step, for every $\theta'>0$ there is a constant
$\mu>0$ with the following property. If $v,w\in K'$ satisfy
\[
 \norm v\le2,\quad\norm w\le2,\qquad
 \norm{W_-v}\ge\tfrac12,\quad\norm{W_+w}\ge\tfrac12,
\]
then some $g\in\T_{\theta'}(S)$ satisfies $\Rea\ip{g(S)v}{w}\ge\mu$.
The constant $\mu$ depends on the block $(K',S,Ve)$ and on $\theta'$.
\end{lemma}

\begin{proof}
Let $x_p=S^px_0$, $0\le p<Rc$, be the orbit of $x_0=Ve$, as in
\ref{E:orbit}. The $x_p$ form a basis of $K'$, because $(K',S,Ve)$ is a
block. Fix an admissible pair $(v,w)$ and expand
$v=\sum_pa_px_p$. Let $p_0$ be the least index with $a_{p_0}\ne0$. Since
$W_-v\ne0$, the vector $v$ is not orthogonal to $J_-K$, so $p_0<mc$ by
\ref{E:chain}. Write
\[
 v=S^{p_0}\psi(S)x_0,\qquad\psi(z)=\sum_{p\ge p_0}a_pz^{p-p_0},
 \quad\psi(0)\ne0 .
\]
As $S$ is nilpotent, $\psi(S)$ is invertible and its inverse is a
polynomial in $S$. Hence
\[
 \{g(S)v:g\in z^2\C[z]\}=S^{p_0+2}\,\C[S]\,x_0
 =\spn\{x_p:p\ge p_0+2\}\supseteq J_+K,
\]
where the inclusion holds by \ref{E:chain}, since
$p_0+2\le mc+1\le(m+1)c$. In particular there is $g_0\in z^2\C[z]$,
which we may take of degree less than $Rc$, with $g_0(S)v=J_+J_+^*w$.
Then $\ip{g_0(S)v}{w}=\norm{J_+^*w}^2>0$. Multiplying $g_0$ by a small
positive number we obtain $g\in\T_{\theta'}(S)$ with
$\ip{g(S)v}{w}>0$. By continuity, $\Rea\ip{g(S)v'}{w'}$ is at least half
this value for all $(v',w')$ in a neighbourhood of $(v,w)$.

The set of admissible pairs is closed and bounded in the
finite-dimensional space $K'\times K'$, and it contains
$(J_-e,J_+e)$. A finite subcover yields a positive lower bound $\mu$
valid for all admissible pairs.
\end{proof}

The hypothesis is asymmetric. The vector $v$ must have a component in $J_-K$ and
$w$ one in $J_+K$. This reflects the order along the chain: the chain
vectors with a component in $J_-K$ precede those which span $J_+K$.
No quantitative information on $\mu$ is needed, because all
later tolerances will be chosen after $\mu$.

\section{The limit operator}\label{limit}

We now iterate the extension step. The initial block is arbitrary. In
the proof of Theorems~\ref{thm:A} and~\ref{thm:B} it is $(\C,0,1)$,
and in the proof of Theorems~\ref{thm:C} and~\ref{thm:D} it approximates a given
operator. Section~\ref{schedule} fixes the order of all the choices.
The following subsections establish, in this order, the existence of
the limit, its spectrum, the power bounds, the cyclicity of every
non-zero vector, the passage from polynomials to powers, and the orbit
basis. Theorem~\ref{tower} in Section~\ref{summarysec} collects the
results.

\subsection{The schedule}\label{schedule}

Fix the following data.
\begin{itemize}
\item A block $(K_0,T_0,e_0)$ of dimension $d_0$.
\item A number $0<\alpha\le1$.
\item Non-decreasing functions $\Phi,\Psi:\N\to[1,\infty)$ tending to
infinity.
\item A finite or countable, possibly empty, family $(F_i)_{i\in I}$ of
subsets of $\N$, each satisfying \eqref{affine}. We write
$\fF=\{\N\}\cup\{F_i:i\in I\}$. Every member of $\fF$ satisfies
\eqref{affine}, by Lemma~\ref{windows}.
\item A sequence $(q_n,F^{(n)})_{n\equiv2\,(\mathrm{mod}\,3)}$, where
$q_n$ is a polynomial with coefficients in $\Q+i\Q$ and
$F^{(n)}\in\fF$, in which every such pair occurs infinitely often.
\end{itemize}
The sets $F^{(n)}$ restrict the row lengths of the conversion steps.
They are needed only for the prescribed exponents in
Theorems~\ref{thm:D} and~\ref{thm:E}. For Theorems~\ref{thm:A} and~\ref{thm:B} the
family is empty and $F^{(n)}=\N$ for all $n$.
Put
\[
 \tau_n=\frac{\alpha}{n+1}\quad(n\ge0),\qquad\theta_0=1,\qquad
 \Fexc_{<0}=\{0,\ldots,d_0-1\}.
\]
The blocks $(K_n,T_n,e_n)$, of dimensions $d_n$, are constructed
recursively together with numbers
\[
 \eta_{n+1}\in(0,\alpha2^{-n-1}],\qquad\theta_{n+1}\in(0,1],\qquad
 b_n\in\N,\qquad c_n\in\N,
\]
finite sets $\Fexc_n\subset\N_0$ and, for $n\equiv0\pmod3$, constants
$\mu_{n+1}>0$. We write
\begin{gather*}
 \etat n=\sum_{j>n}\eta_j\le\alpha2^{-n},\qquad
 \Fexc_{<n}=\Fexc_{<0}\cup\bigcup_{j<n}\Fexc_j,\\
 \beta_n=2^{-n-4}\min\big(\{1\}\cup
    \{\mu_{j+1}:0\le j<n,\ j\equiv0\!\!\pmod3\}\big).
\end{gather*}
Note that $\beta_n$ involves only constants recorded before step $n$.
At step $n\ge0$ we make the following choices in the order indicated
in Table~\ref{tab:choices}.

\begin{enumerate}[label=\textup{(S\arabic*)},ref=\textup{(S\arabic*)},leftmargin=*]
\item\label{S:type} \emph{Type and transfer parameters.}
If $n\equiv2\pmod3$, the step is a conversion with polynomial $q_n$. Put
$\eta_{n+1}=\alpha2^{-n-1}$ and $\theta_{n+1}=\theta_n$.
If $n\equiv0$ or $1\pmod3$, the step is a separation. Choose
$\lambda_n\ge2$ and then $\eta_{n+1}\in(0,\alpha2^{-n-1}]$ so that
\eqref{lambdacond} holds for the block $(K_n,T_n,e_n)$ with
$\theta=\theta_n$ and $\beta=\beta_n$. Put
$\theta_{n+1}=2\theta_n/\lambda_n$.
\item\label{S:heads} \emph{Heads and scales.} Apply
Proposition~\ref{finiteprop} to $(K_n,T_n,e_n)$ with tolerances
$\tau_n$, $\eta_{n+1}$ and the type just chosen, and with an integer
$m_n\ge n+3$ which is at least the integer $m_0$ of that proposition.
This gives $R_n$, $M_n$ and $C_{*,n}$.
\item\label{S:b} \emph{Protection level.} Choose $b_n\ge n+1$ with
$\Phi(b_n)\ge C_{*,n}$.
\item\label{S:c} \emph{Row length.} Put $F=F^{(n)}$ if the step is a
conversion and $F=\N$ if it is a separation. By
Corollary~\ref{finitecor} with $b=b_n$ there are arbitrarily large
admissible row lengths in $F$. Choose $c_n>2d_n$ among them so large
that
\begin{equation}\label{count}
 \Psi(c_n-1)\ge\#\Fexc_{<n}+R_n(d_n+1),
\end{equation}
and, if $n\equiv1\pmod3$, so large that $R_nc_n>\deg q_{n+1}$.
\item\label{S:block} \emph{The new block.} Let
$(K_{n+1},T_{n+1},e_{n+1})=(K',S,Ve)$ be the extension given by
Corollary~\ref{finitecor}, of dimension $d_{n+1}=R_nc_n$. We write
$V_n$, $D_n$, $W_n^\pm$, $\cM_n$ for the associated embedding,
comparison operator, left inverses and mean. Let
\[
 \Fexc_n=\{sc_n+i\in[d_n,d_{n+1}):\,0\le s<R_n,\ 0\le i<c_n,\
                  i<d_n\ \text{or}\ i=c_n-1\}.
 \]
 This records the new head positions and the last position of each tail.
\item\label{S:mu} \emph{Reach constant.} If $n\equiv0\pmod3$, let
$\mu_{n+1}>0$ be the constant of Lemma~\ref{reach} for the block
$(K_{n+1},T_{n+1},e_{n+1})$ with $\theta'=\theta_{n+1}$.
\end{enumerate}

\begin{table}[htbp]
\centering\small
\caption{Order of the choices at step $n$. The condition $m_n\ge n+3$
in \ref{S:heads} is used only for \eqref{convlim3}, so that every fixed
multiple $u$ of the row length is eventually admissible.}
\label{tab:choices}
\vspace{4pt}
\renewcommand{\arraystretch}{1.15}
\begin{tabularx}{.92\linewidth}{@{}llX@{}}
\toprule
& Chosen & Depends on\\
\midrule
Given & $(K_n,T_n,e_n)$, $\theta_n$, $\beta_n$, $\tau_n$ & steps
$0,\ldots,n-1$\\
\ref{S:type} & $\lambda_n$, then $\eta_{n+1}$, $\theta_{n+1}$ &
$T_n$, $\theta_n$, $\beta_n$ (separation only)\\
\ref{S:heads} & $\Gamma$, $m_n\ge n+3$, $R_n$, then $\gamma$, $M_n$, $C_{*,n}$ &
$(K_n,T_n,e_n)$, $\eta_{n+1}$, $q_n$ or $\lambda_n$\\
\ref{S:b} & $b_n$ & $C_{*,n}$, $\Phi$\\
\ref{S:c} & $\rho$, $c_n$ and the profile $\omega$ &
$R_n,d_n,b_n,M_n,\tau_n$, $\Psi$, $\Fexc_{<n}$, $\deg q_{n+1}$ (if
$n\equiv1$), $F^{(n)}$ (if $n\equiv2$)\\
\ref{S:block} & $(K_{n+1},T_{n+1},e_{n+1})$, $\Fexc_n$ & all of the
above\\
\ref{S:mu} & $\mu_{n+1}$ (if $n\equiv0$) & $T_{n+1}$, $\theta_{n+1}$\\
\bottomrule
\end{tabularx}
\end{table}

We record three consequences of these choices.
\begin{enumerate}[label=\textup{(\roman*)}]
\item $\theta_n\le1$ for all $n$, since $\lambda_n\ge2$.
\item At a separation step $n$, Lemma~\ref{transfersep} holds with
$\theta=\theta_n$, $\theta'=\theta_{n+1}$ and error at most $\beta_n$.
\item At a conversion step $n$, Lemma~\ref{transferconv} holds with
$\theta=\theta'=\theta_n$ and error at most $\beta_n$, and
$\deg q_n<d_n$. Indeed, step $n-1\equiv1\pmod3$ recorded no reach
constant, so $\beta_n=\beta_{n-1}/2$. Since $\tnorm{T_{n-1}}\ge2$,
\eqref{lambdacond} implies
$\lambda_{n-1}\ge192\,\theta_{n-1}/\beta_{n-1}\ge24\,\theta_{n-1}/\beta_{n-1}$,
whence $6\theta_n=12\theta_{n-1}/\lambda_{n-1}\le\beta_{n-1}/2$.
Also $d_n=R_{n-1}c_{n-1}>\deg q_n$ by \ref{S:c}.
\end{enumerate}
The three-step pattern has the following purpose. The first separation
of each cycle records a reach constant. The second makes the coefficient
bound $\theta$ so small that the conversion, whose transfer error is
proportional to $\theta$, costs at most $\beta_n$. No lower bound on
future constants $\mu_j$ is ever needed.

\subsection{The limit and the telescoping estimates}

Identify $K_n$ with $V_nK_n\subseteq K_{n+1}$. Then $e_{n+1}=e_n$, and we
write $e_0$ for this vector. Let $\cK$ be the completion of
$\bigcup_nK_n$ and $P_n$ the orthogonal projection of $\cK$ onto $K_n$.
For $B$ on $\cK$ and $Q$ on either $\cK$ or $K_n$ put
\[
 \dist_n(B,Q)=\max\{\norm{B|_{K_n}-Q|_{K_n}},
                         \norm{B^*|_{K_n}-Q^*|_{K_n}}\},
\]
where the restrictions take values in $\cK$. If $Q$ acts on $K_n$,
its adjoint is taken there before the inclusion into $\cK$.

\begin{lemma}[Limit]\label{limitlemma}
\leavevmode
\begin{enumerate}[label=\textup{(\alph*)}]
\item $\norm{T_n}\le\max\{\norm{T_0},1+\alpha\}+\alpha$ for all $n$.
\item The operators $T_nP_n$ converge in the strong-$*$ topology to an
operator $T$ on $\cK$.
\item For every $n\ge0$ and every polynomial $p$ of degree at most
$d_n$,
\begin{align}
 \dist_n(p(T),p(T_n))&\le\etat n\,|p|_1,\label{tel1}\\
 \norm{p(T)}&\le
 \max\{\norm{p(T_n)},(1+\tau_n)|p|_1\}+\etat n\,|p|_1 .\label{tel2}
\end{align}
\item $T^ie_0=T_n^ie_n$ for $0\le i<d_n$. In particular
$(T^ie_0)_{0\le i<d_n}$ is a basis of $K_n$.
\end{enumerate}
\end{lemma}

\begin{proof}
Let $j\ge0$ and $\deg p\le d_j$. By \ref{E:D} for step $j$, the subspace
$K_j=V_jK_j$ reduces $D_j$ and $D_j|_{K_j}=T_j$. Hence \eqref{short} and
\eqref{low} give
\begin{align}
 \max\{\norm{(p(T_{j+1})-p(T_j))|_{K_j}},
       \norm{(p(T_{j+1})^*-p(T_j)^*)|_{K_j}}\}&\le\eta_{j+1}|p|_1,
 \label{onestep1}\\
 \norm{p(T_{j+1})}\le\max\{\norm{p(T_j)},(1+\tau_j)|p|_1\}
 &+\eta_{j+1}|p|_1 .\label{onestep2}
\end{align}

(a) follows from \eqref{onestep2} with $p=z$ by induction, since
$\tau_j\le\alpha$ and $\sum_j\eta_j\le\alpha$.

(b) By \eqref{onestep1} with $p=z$, for $x\in K_n$ the sequences
$(T_jx)_{j\ge n}$ and $(T_j^*x)_{j\ge n}$ are Cauchy. As the operators
are uniformly bounded by (a) and $(T_jP_j)^*=T_j^*P_j$, both $T_jP_j$
and its adjoint converge strongly on $\cK$.

(c) Let $\deg p\le d_n$ and $j\ge n$. Summing \eqref{onestep1} over the
steps $n,\ldots,j-1$ gives
$\norm{(p(T_j)-p(T_n))|_{K_n}}\le\etat n|p|_1$, and the same for the
adjoints. Now $p(T_jP_j)\to p(T)$ in the strong-$*$ topology, and
$p(T_jP_j)$ agrees with $p(T_j)$ on $K_j$. This proves \eqref{tel1}.
Iterating \eqref{onestep2}, with $\tau_j\le\tau_n$, gives
$\norm{p(T_j)}\le\max\{\norm{p(T_n)},(1+\tau_n)|p|_1\}+\etat n|p|_1$.
Since $p(T_jP_j)=p(T_j)P_j+p(0)(I-P_j)$ and $|p(0)|\le|p|_1$, the same
bound holds for $\norm{p(T_jP_j)}$ and passes to the strong limit.

(d) By \ref{E:prefix}, $T_{j+1}^ie_{j+1}=T_j^ie_j$ for $i<d_j$. Hence
$T_j^ie_j=T_n^ie_n$ for all $j\ge n$ and $i<d_n$, and we let
$j\to\infty$.
\end{proof}

\subsection{The spectrum}

\begin{proposition}\label{specprop}
$\sigma_{\ess}(T)=\sigma(T)=\dd$. In particular $\norm{T^k}\ge1$ for
all $k\ge0$.
\end{proposition}

\begin{proof}
By \eqref{tel2} for $p=z^{d_n}$, and since $T_n^{d_n}=0$,
$\norm{T^{d_n}}\le1+\tau_n+\etat n\le1+2\alpha$. As $d_n\to\infty$ this
gives $r(T)\le1$.

Let $|\zeta|\le1$ and $n\ge0$. By \ref{E:D} for step $n$ there is an
isometry $\iota$ from $\C^{d_n}$ into $K_{n+1}\ominus K_n$, onto a head
of a row $r\ge1$, with $D_n\iota=\iota F_{d_n}$ and range reducing
$D_n$. With the convention $0^0=1$ put
\[
 g_n=\Big(\sum_{j=0}^{d_n-1}|\zeta|^{2j}\Big)^{-1/2}
     \iota\sum_{j=0}^{d_n-1}\zeta^j\,\bu_{d_n-1-j}.
\]
Then $\norm{g_n}=1$ and
$(F_{d_n}-\zeta)\sum_j\zeta^j\bu_{d_n-1-j}=-\zeta^{d_n}\bu_0$. By
\eqref{short} for $p=z$ and \eqref{tel1} at level $n+1$,
\[
 \norm{(T-\zeta I)g_n}\le\etat n+
 |\zeta|^{d_n}\Big(\sum_{j=0}^{d_n-1}|\zeta|^{2j}\Big)^{-1/2}
 \longrightarrow0 .
\]
The vectors $g_n$ are orthonormal, hence weakly null. If $T-\zeta I$
were Fredholm, it would be bounded below on the orthogonal complement of
its finite-dimensional kernel, whereas the projections of the $g_n$ onto
that kernel tend to zero in norm. This is a contradiction. Hence
$\dd\subseteq\sigma_{\ess}(T)\subseteq\sigma(T)\subseteq\dd$, and
$r(T)=1$ gives $\norm{T^k}\ge1$.
\end{proof}

The vectors $g_n$ are approximate eigenvectors. So the proof shows
moreover that every point of $\dd$ belongs to the approximate point
spectrum of $T$.

\subsection{The power bounds}

Every integer $k\ge d_0$ lies in exactly one window
$d_n\le k<d_{n+1}$.

\begin{proposition}[Protected and unprotected exponents]\label{powerbounds}
Let $n\ge0$ and $d_n\le k<d_{n+1}$.
\begin{enumerate}[label=\textup{(\alph*)}]
\item If $\ell(k)\le b_n$, then
\begin{equation}\label{safe}
 1\le\norm{T^k}\le1+\tau_n+\etat{n+1},\qquad
 \max\{\norm{T^k|_{K_n}},\norm{(T^*)^k|_{K_n}}\}\le\etat n .
\end{equation}
\item If $\ell(k)>b_n$, then
$\norm{T^k}\le(1+2\alpha)\,\Phi(b_n)\le(1+2\alpha)\,\Phi(\ell(k))$.
\end{enumerate}
Moreover $\norm{T^k}\le\max\{\norm{T_0^k},1+\alpha\}+\alpha$ for
$1\le k\le d_0$. These estimates have two consequences.
\begin{enumerate}[label=\textup{(\roman*)}]
\item $\norm{T^k}\le(1+2\alpha)\,\Phi(\ell(k))$ for every $k\ge d_0$,
and $\norm{T^a}\le1+2\alpha$ for every $a\in A$ with $a\ge d_0$.
\item For each fixed $b\in\N$, $T^k\sa0$ and $\norm{T^k}\to1$ as
$k\to\infty$ with $\ell(k)\le b$.
\end{enumerate}
\end{proposition}

\begin{proof}
Since $k<d_{n+1}$, \eqref{tel1} and \eqref{tel2} applied to $p=z^k$ at
level $n+1$ give
\begin{equation}\label{levelnplus1}
 \dist_{n+1}(T^k,T_{n+1}^k)\le\etat{n+1},\qquad
 \norm{T^k}\le\max\{\norm{T_{n+1}^k},1+\tau_{n+1}\}+\etat{n+1}.
\end{equation}

(a) By the choice of $c_n$ in \ref{S:c}, the estimates
\eqref{safepowers} hold for $S=T_{n+1}$, with $\tau_n$ and
$\eta_{n+1}$. Thus $\norm{T_{n+1}^k}\le1+\tau_n$. As $\tau_{n+1}\le\tau_n$,
the second part of \eqref{levelnplus1} gives the upper bound in
\eqref{safe}. The lower bound is Proposition~\ref{specprop}.
Moreover $K_n=V_nK_n$ is
contained in the sum $\cH$ of the heads of step $n$, so $T_{n+1}^k$ and
its adjoint have norm at most $\eta_{n+1}$ on $K_n$, and the first part
of \eqref{levelnplus1} gives the rest of \eqref{safe}.

(b) By \ref{E:all} and \ref{S:b},
$\norm{T_{n+1}^k}\le C_{*,n}\le\Phi(b_n)$. As $\Phi(b_n)\ge1$,
\eqref{levelnplus1} gives
$\norm{T^k}\le\max\{\Phi(b_n),1+\alpha\}+\alpha
\le(1+2\alpha)\Phi(b_n)$, and $\Phi(b_n)\le\Phi(\ell(k))$ by
monotonicity.

The estimate for $k\le d_0$ is \eqref{tel2} at level $0$. For (i) note
that $1+\tau_n+\etat{n+1}\le1+2\alpha\le(1+2\alpha)\Phi(\ell(k))$ in case
(a), and that case (a) always applies to $a\in A$, because
$\ell(a)=1\le b_n$. For (ii) let $k\to\infty$ with $\ell(k)\le b$. The
index $n=n(k)$ of the window of $k$ tends to infinity, and
$b_n\ge n+1\ge b$ eventually, so \eqref{safe} applies. It gives
$\norm{T^k}\to1$ and, for $x\in K_{n'}$ and $n\ge n'$,
$\norm{T^kx}+\norm{(T^*)^kx}\le2\etat n\norm x\to0$. Since the powers
in question are uniformly bounded and $\bigcup_{n'}K_{n'}$ is dense, the
convergence holds on $\cK$.
\end{proof}

\subsection{Universal cyclicity}\label{cyclicsec}

For $n_1<N$ and a string of signs
$\sigma=(\sigma_{n_1},\ldots,\sigma_{N-1})\in\{-,+\}^{N-n_1}$ put
\[
 \cW_\sigma=W_{n_1}^{\sigma_{n_1}}W_{n_1+1}^{\sigma_{n_1+1}}\cdots
 W_{N-1}^{\sigma_{N-1}}\colon K_N\longrightarrow K_{n_1},
\]
and let $\mathbb E$ denote the average over all $2^{N-n_1}$ strings. By
\eqref{W}, applied at each step,
\begin{equation}\label{Wpath}
 \cW_\sigma x=x\quad(x\in K_{n_1}),\qquad
 \mathbb E\norm{\cW_\sigma u}^2\le\norm u^2\quad(u\in K_N).
\end{equation}

\begin{lemma}[Transfer along the tower]\label{towertransfer}
Let $n_1<N$ and let $p_\sigma\in\T_{\theta_{n_1}}(T_{n_1})$ be given for
every string $\sigma\in\{-,+\}^{N-n_1}$. There is a test
$p_N\in\T_{\theta_N}(T_N)$ with
\[
 \norm{p_N(T_N)-\mathbb E\,\cW_\sigma^*\,p_\sigma(T_{n_1})\,\cW_\sigma}
 \le\sum_{j=n_1}^{N-1}\beta_j .
\]
\end{lemma}

\begin{proof}
At level $j$ index the operators $A_{j,\varsigma}$ on $K_j$ by
suffixes $\varsigma=(\sigma_j,\ldots,\sigma_{N-1})$ of length $N-j$.
Start with $A_{n_1,\sigma}=p_\sigma(T_{n_1})$. For $n_1\le j<N$
and each suffix $\varsigma=(\sigma_{j+1},\ldots,\sigma_{N-1})$
of length $N-j-1$, including the empty suffix when $j=N-1$, put
\[
 A_{j+1,\varsigma}=\cM_j\big(A_{j,(-,\varsigma)},A_{j,(+,\varsigma)}\big)
 =\frac12\sum_{\pm}(W_j^\pm)^*A_{j,(\pm,\varsigma)}W_j^\pm .
\]
The first mean eliminates $\sigma_{n_1}$, the next one
$\sigma_{n_1+1}$, and so on, so that
$A_{N,\varnothing}=\mathbb E\,\cW_\sigma^*p_\sigma(T_{n_1})\cW_\sigma$.

We claim that for all $j$ and $\varsigma$ there is a test
$g_{j,\varsigma}\in\T_{\theta_j}(T_j)$ with
$\norm{A_{j,\varsigma}-g_{j,\varsigma}(T_j)}\le\sum_{i=n_1}^{j-1}\beta_i$.
For $j=n_1$ take $g_{n_1,\sigma}=p_\sigma$. If the claim holds for $j$,
then by \eqref{meancontr}
\[
 \norm{A_{j+1,\varsigma}
 -\cM_j\big(g_{j,(-,\varsigma)}(T_j),g_{j,(+,\varsigma)}(T_j)\big)}
 \le\sum_{i=n_1}^{j-1}\beta_i ,
\]
and by consequences (ii) and (iii) of the schedule there is
$g_{j+1,\varsigma}\in\T_{\theta_{j+1}}(T_{j+1})$ whose value at
$T_{j+1}$ differs from the second operator by at most $\beta_j$. This
proves the claim, and $p_N=g_{N,\varnothing}$.
\end{proof}

\begin{proposition}\label{cyclicprop}
Every non-zero vector of $\cK$ is cyclic for $T$ and for $T^*$.
\end{proposition}

\begin{proof}
The order of the choices is essential. The level $n_0$, and with it
the reach constant $\mu$, is fixed first, and only then does $N$ tend
to infinity. No control of the decay of the reach constants is needed.

Fix unit vectors $x,y\in\cK$. Choose $n_0\equiv0\pmod3$ with
\[
 \norm{x-x_0}<\tfrac18,\quad\norm{y-y_0}<\tfrac18,\qquad
 x_0=P_{n_0}x,\quad y_0=P_{n_0}y,
\]
and put $n_1=n_0+1$ and $\mu=\mu_{n_1}$. Let $N>n_1$ and, for each
string $\sigma$, put $v_\sigma=\cW_\sigma P_Nx$ and
$w_\sigma=\cW_\sigma P_Ny$. By \eqref{Wpath},
$v_\sigma-x_0=\cW_\sigma(P_Nx-x_0)$ and
\[
 \mathbb E\norm{v_\sigma-x_0}^2\le\norm{P_Nx-x_0}^2<\tfrac1{64},
 \qquad\mathbb E\norm{w_\sigma-y_0}^2<\tfrac1{64}.
\]
By Markov's inequality each of the events $\norm{v_\sigma-x_0}\ge1/4$
and $\norm{w_\sigma-y_0}\ge1/4$ has probability less than $1/4$. Call
$\sigma$ \emph{good} if neither occurs. Good strings have probability at
least $1/2$. For a good string $\norm{v_\sigma},\norm{w_\sigma}\le2$
and, since $W_{n_0}^\pm$ has norm at most $\sqrt2$ and fixes
$K_{n_0}$,
\[
 \norm{W_{n_0}^-v_\sigma}\ge\norm{x_0}-\tfrac{\sqrt2}4
 \ge\tfrac78-\tfrac{\sqrt2}4>\tfrac12,\qquad
 \norm{W_{n_0}^+w_\sigma}>\tfrac12 .
\]
Step $n_0$ is a separation step, so Lemma~\ref{reach} and the definition
of $\mu_{n_1}$ in \ref{S:mu} give, for each good $\sigma$, a test
$p_\sigma\in\T_{\theta_{n_1}}(T_{n_1})$ with
$\Rea\ip{p_\sigma(T_{n_1})v_\sigma}{w_\sigma}\ge\mu$. Put $p_\sigma=0$
for the other strings. The tests must be allowed to depend on the
string, because the vectors $v_\sigma$ and $w_\sigma$ do. This is why
Lemma~\ref{towertransfer} is stated for a family of tests. Then
\[
 \Rea\ip{\big(\mathbb E\,\cW_\sigma^*p_\sigma(T_{n_1})\cW_\sigma\big)
 P_Nx}{P_Ny}
 =\mathbb E\,\Rea\ip{p_\sigma(T_{n_1})v_\sigma}{w_\sigma}\ge\frac\mu2 .
\]
Let $p_N\in\T_{\theta_N}(T_N)$ be the test of
Lemma~\ref{towertransfer}. Since $\mu=\mu_{n_0+1}$ enters the definition
of $\beta_j$ for every $j\ge n_1$,
\[
 \sum_{j=n_1}^{N-1}\beta_j\le\mu\sum_{j\ge n_1}2^{-j-4}\le\frac\mu8,
 \qquad\text{hence}\qquad
 \Rea\ip{p_N(T_N)P_Nx}{P_Ny}\ge\frac{3\mu}8 .
\]
This keeps a fixed fraction of the constant recorded at the \emph{fixed}
level $n_1$, for all $N$. Finally we pass to $T$. Since
$p_N\in\T_{\theta_N}(T_N)$ and $\theta_N\le1$, \eqref{tel2} gives
$\norm{p_N(T)}\le\max\{1,(1+\tau_N)\theta_N\}+\etat N\theta_N\le3$,
and \eqref{tel1} gives
$\norm{(p_N(T)-p_N(T_N))|_{K_N}}\le\etat N$. Therefore
\[
 \Rea\ip{p_N(T)x}{y}\ge\frac{3\mu}8-\etat N
 -3\big(\norm{x-P_Nx}+\norm{y-P_Ny}\big)\ge\frac\mu4
\]
for all sufficiently large $N$.

Thus for any two unit vectors $x,y$ some polynomial $p$ satisfies
$\ip{p(T)x}{y}\ne0$. Hence no non-zero vector is orthogonal to all
polynomial images of $x$, so $x$ is cyclic for $T$. The relation
$\ip{x}{p(T)^*y}\ne0$ shows in the same way that $y$ is cyclic for
$T^*$.
\end{proof}

\subsection{From polynomials to powers}

\begin{proposition}[Conversion in the limit]\label{convprop}
Let $n\equiv2\pmod3$ and $c=c_n$. Then
\begin{align}
 \dist_n(T^c,q_n(T))&\le\etat n(1+|q_n|_1),\label{convlim1}\\
 \norm{T^c}&\le\max\{1+\tau_{n+1},\norm{q_n(T)}\}
              +\etat n(1+|q_n|_1).\label{convlim2}
\end{align}
Moreover, for all integers $1\le u\le m_n$ and $0\le r\le d_n$,
\begin{equation}\label{convlim3}
 \norm{T^{uc+r}}\le\max\{1+\tau_n,\norm{T^rq_n(T)^u}\}
 +3(u+r+1)\,\Xi_n^{\,u+r}\,\etat n(1+|q_n|_1),
\end{equation}
where
$\Xi_n=\max\{2,\norm T,\norm{T_n},\norm{q_n(T)},\norm{q_n(T_n)}\}+1$.
\end{proposition}

\begin{proof}
On $K_n$ compare $T^c$ with $T_{n+1}^c$ by \eqref{tel1} at level $n+1$,
then $T_{n+1}^c$ with $q_n(T_n)$ by \eqref{conv}, then $q_n(T_n)$ with
$q_n(T)$ by \eqref{tel1} at level $n$, which applies because
$\deg q_n<d_n$. The three errors, for the operators and their adjoints,
are at most $\etat{n+1}$, $\eta_{n+1}$ and $\etat n|q_n|_1$. This is
\eqref{convlim1}. In particular
$\norm{q_n(T_n)}\le\norm{q_n(T)}+\etat n|q_n|_1$. By \eqref{tel2} at
level $n+1$ and \eqref{convnorm},
\[
 \norm{T^c}\le\max\{\norm{T_{n+1}^c},1+\tau_{n+1}\}+\etat{n+1},\qquad
 \norm{T_{n+1}^c}\le\max\{1,\norm{q_n(T_n)}\}+\eta_{n+1},
\]
and \eqref{convlim2} follows.

For \eqref{convlim3} write $S=T_{n+1}$, $t=T_n$, $q=q_n$ and
$\eta=\eta_{n+1}$, and let $1\le u\le m_n$ and $0\le r\le d_n$. Then
$uc+r<(m_n+1)c=d_{n+1}$, so that \eqref{tel2} at level $n+1$ and
\eqref{convaffine} give
\begin{align*}
 \norm{T^{uc+r}}&\le\max\{\norm{S^{uc+r}},1+\tau_{n+1}\}+\etat{n+1},\\
 \norm{S^{uc+r}}&\le\max\{\norm{t^rq(t)^u},\vartheta^u,1+\tau_n\}
 +(u+1)\,\Xi_n^{\,u+r}\,\eta ,
\end{align*}
where $\vartheta=\max\{1,|q(0)|\}+\eta/4$. We estimate the first two
terms in the last maximum. The operators $t$ and $q(t)$ leave $K_n$
invariant. By \eqref{tel1} for the polynomials $z$ and $q$, on $K_n$
they differ from $T$ and from $q(T)$, respectively, by at most
$\etat n(1+|q|_1)$ in norm, and all four operators have norm at most
$\Xi_n$. Replace the $u+r$ factors of $t^rq(t)^u$ by the corresponding
factors of $T^rq(T)^u$ one at a time, from left to right. At each stage
the factors which have not yet been replaced stand on the right, and
they keep the vector in $K_n$, so that \eqref{tel1} applies. This gives
\[
 \norm{t^rq(t)^u}\le\norm{T^rq(T)^u}
 +(u+r)\,\Xi_n^{\,u+r-1}\,\etat n(1+|q|_1).
\]
Next, $\vartheta\le\Xi_n$, and therefore
$\vartheta^u\le\max\{1,|q(0)|^u\}+u\,\Xi_n^{\,u-1}\eta/4$ by the mean
value theorem. By the maximum principle,
\[
 |q(0)|^u\le\max_{|\zeta|=1}|\zeta^rq(\zeta)^u|\le\norm{T^rq(T)^u}.
\]
The second inequality holds because $\sigma(T)=\dd$ by
Proposition~\ref{specprop}, so that the numbers $\zeta^rq(\zeta)^u$ with
$|\zeta|=1$ belong to the spectrum of $T^rq(T)^u$, by the spectral
mapping theorem. The four error terms are at most
$\Xi_n^{\,u+r}\,\etat n(1+|q|_1)$ multiplied by $1$, $u+1$, $u+r$ and
$u$ respectively, and \eqref{convlim3} follows.
\end{proof}

\begin{corollary}\label{hccor}
\leavevmode
\begin{enumerate}[label=\textup{(\alph*)}]
\item For every $Q\in\A(T)$ and every $F\in\fF$ there is a strictly
increasing sequence $(c_j)$ in $F$ such that \eqref{optimal} holds, and
\eqref{affopt} holds for all integers $q\ge1$ and $r\ge0$.
\item For every non-zero vector $x\in\cK$ and every $F\in\fF$ the sets
$\{T^cx:c\in F\}$ and $\{(T^*)^cx:c\in F\}$ are dense in $\cK$. In
particular every non-zero vector of $\cK$ is hypercyclic for $T$ and
for $T^*$.
\end{enumerate}
\end{corollary}

\begin{proof}
(a) Choose polynomials $p_j$ over $\Q+i\Q$ with $p_j(T)\to Q$ in norm,
and conversion steps $n_1<n_2<\cdots$ with $q_{n_j}=p_j$,
$F^{(n_j)}=F$, $n_j\ge j$ and $\alpha2^{-n_j}(1+|p_j|_1)\le1/j$, so that
\begin{equation}\label{latechoice}
 \etat{n_j}(1+|p_j|_1)\le\frac1j .
\end{equation}
This is possible
because each pair $(p_j,F)$ occurs infinitely often in the schedule.
The row lengths $c_{n_j}$ belong to $F$ by \ref{S:c}, and they are
strictly increasing, since $d_n<c_n<d_{n+1}$. By \eqref{convlim1},
$T^{c_{n_j}}-Q$ and its adjoint tend to zero in norm on each $K_{n'}$.
By \eqref{convlim2} the norms $\norm{T^{c_{n_j}}}$ are bounded, with
upper limit at most $\max\{1,\norm Q\}$. Hence $T^{c_{n_j}}\sa Q$ by
density of $\bigcup_{n'}K_{n'}$. Conversely
$\liminf_j\norm{T^{c_{n_j}}}\ge\norm Q$ by lower semicontinuity of the
norm, and $\norm{T^k}\ge1$ for all $k$ by Proposition~\ref{specprop}.
This proves \eqref{optimal}.

Now fix integers $q\ge1$ and $r\ge0$. Multiplication is jointly
continuous on bounded sets for the strong-$*$ topology, so that
$T^{qc_{n_j}+r}=T^r(T^{c_{n_j}})^q\sa T^rQ^q$. As before, lower
semicontinuity and Proposition~\ref{specprop} give
$\liminf_j\norm{T^{qc_{n_j}+r}}\ge\max\{1,\norm{T^rQ^q}\}$. So only the
upper bound for the norms needs a proof. By \eqref{tel1} and
\eqref{latechoice},
\[
 \norm{p_j(T_{n_j})}\le\norm{p_j(T)}+\etat{n_j}|p_j|_1
 \le\norm{p_j(T)}+\frac1j ,
\]
and the norms of $T$ and of the operators $T_n$ are bounded, by
Lemma~\ref{limitlemma}(a). Since $p_j(T)\to Q$ in norm, the numbers
$\Xi_{n_j}$ of \eqref{convlim3} are therefore bounded by a constant
$\Xi_*$. For $j\ge\max\{q,r\}$ we have $q\le n_j<m_{n_j}$ and
$r\le n_j\le d_{n_j}$. So \eqref{convlim3} applies with $u=q$, and by
\eqref{latechoice} its error term is at most
$3(q+r+1)\,\Xi_*^{\,q+r}/j$. Hence
\[
 \limsup_{j\to\infty}\norm{T^{qc_{n_j}+r}}
 \le\lim_{j\to\infty}\max\{1+\tau_{n_j},\norm{T^rp_j(T)^q}\}
 =\max\{1,\norm{T^rQ^q}\}.
\]
This proves \eqref{affopt}. Note that the sequence $(c_{n_j})$ does
not depend on $q$ and $r$.

(b) Let $x\ne0$, let $F\in\fF$ and let $p$ be a polynomial over
$\Q+i\Q$. By (a) with $Q=p(T)$, the closure of $\{T^cx:c\in F\}$
contains $p(T)x$ and the closure of $\{(T^*)^cx:c\in F\}$ contains
$p(T)^*x$. The vectors
$p(T)x$ are dense in $\cK$ by Proposition~\ref{cyclicprop}. So are the
vectors $p(T)^*x=\tilde p(T^*)x$, where
$\tilde p(z)=\overline{p(\bar z)}$ runs through all polynomials over
$\Q+i\Q$.
\end{proof}

\subsection{One orbit basis for the whole tower}\label{sparse}

Put $\Fexc=\Fexc_{<0}\cup\bigcup_{n\ge0}\Fexc_n$, and denote by
$\omega_n$ and $\rho_n=(1+\tau_n)^{1/(d_n+b_n)}$ the profile and the
ratio bound of step $n$.

\begin{proposition}[Orbit basis]\label{orbitbasis}
Gram--Schmidt orthonormalisation of $(T^je_0)_{j\ge0}$ gives an
orthonormal basis $(f_j)_{j\ge0}$ of $\cK$ such that
$\spn\{f_j:j<d_n\}=K_n$ for every $n$. Moreover
\begin{equation}\label{normalisedorbit}
 T^je_0=\norm{T^je_0}f_j\qquad(j\notin\Fexc)
\end{equation}
and
\begin{equation}\label{shiftform}
 Tf_j=w_jf_{j+1},\qquad
 w_j=\frac{\omega_n(i+1)}{\omega_n(i)}\in[\rho_n^{-1},\rho_n]
 \quad\big(j=sc_n+i\in[d_n,d_{n+1})\setminus\Fexc_n\big).
\end{equation}
In particular $w_j\to1$ as $j\to\infty$ in the complement of $\Fexc$.
Moreover $\#(\Fexc\cap[0,N])\le\Psi(N)$ for every $N\ge c_0-1$.
\end{proposition}

\begin{proof}
By Lemma~\ref{limitlemma}(d) the vectors $T^je_0$, $j<d_n$, form a basis
of $K_n$, and $\bigcup_nK_n$ is dense. This gives the basis $(f_j)$ and
the statement about its initial sections.

Fix $n$ and work in $K_{n+1}$, omitting the step index from the
finite-block notation. By Lemma~\ref{limitlemma}(d) the orbit vectors
$T^pe_0$ with $p<d_{n+1}$ are the vectors $x_p=S^pVe$ of
\ref{E:orbit}. Those at head positions lie in $\cH$, and the one at a
tail position $j=sc+i$, $d\le i<c$, is $\gamma\omega(i)\phi_{s,i}$. The
vectors $\phi_{s,i}$ are orthonormal and orthogonal to $\cH$. Thus the
orbit vector at a tail position is orthogonal to all the preceding
orbit vectors. Gram--Schmidt therefore gives
\begin{equation}\label{tailbasis}
 f_{sc+i}=\phi_{s,i},\qquad
 T^{sc+i}e_0=\gamma\,\omega(i)\,f_{sc+i}
 \qquad(0\le s<R,\ d\le i<c).
\end{equation}
This proves \eqref{normalisedorbit}, since every $j\notin\Fexc$ is a
tail position at the corresponding step. If moreover $i<c-1$, then
$j+1$ is again a tail position, and
$j+1<d_{n+1}$. Applying $T$ to the second identity in
\eqref{tailbasis} gives
\[
 \gamma\,\omega(i)\,Tf_j=T^{j+1}e_0=\gamma\,\omega(i+1)\,f_{j+1},
\]
which is \eqref{shiftform}. The indices $j\in[d_n,d_{n+1})$ not covered
by this computation are exactly those in $\Fexc_n$. The ratios
lie in $[\rho_n^{-1},\rho_n]$ by Corollary~\ref{finitecor}, and
$\rho_n\to1$.

Finally $\Fexc_n$ consists of at most $(R_n-1)d_n$ head positions and
$R_n$ last tail positions, so $\#\Fexc_n\le R_n(d_n+1)$, and its least
element is $c_n-1$. Let $N\ge c_0-1$ and take the unique $n$ with
$c_n-1\le N<c_{n+1}-1$. Note that $c_{n+1}>2d_{n+1}>c_n$. No step after
$n$ contributes to $\Fexc\cap[0,N]$, so by \eqref{count}
\[
 \#(\Fexc\cap[0,N])\le\#\Fexc_{<n}+R_n(d_n+1)\le\Psi(c_n-1)\le\Psi(N).
 \qedhere
\]
\end{proof}

\begin{remark}[The exceptional set contains long intervals]\label{longintervals}
The set $\Fexc$ is sparse only in the sense of its counting function.
Let $T$ be any operator with properties (\ref{B:opt}) and
(\ref{B:basis}) of Theorem~\ref{thm:B}. Then, for every $m\ge1$, the
set $\Fexc$ contains infinitely many intervals of $m+1$ consecutive
integers. Indeed, by \eqref{optimal} there are $c_1<c_2<\cdots$ with
$T^{c_j}\to I$ strongly. For each fixed $s\ge0$,
\[
 \ip{T^{c_j+s}e_0}{T^se_0}\longrightarrow\norm{T^se_0}^2>0 .
\]
If $c_j+s\notin\Fexc$, then $T^{c_j+s}e_0$ is a multiple of
$f_{c_j+s}$, which is orthogonal to the earlier orbit vector $T^se_0$.
Hence $c_j+s\in\Fexc$ for all sufficiently large $j$, and so
$\{c_j,c_j+1,\ldots,c_j+m\}\subseteq\Fexc$ for all sufficiently large
$j$. In the construction these intervals consist of head positions: if
step $n$ is a conversion, the indices $c_n,\ldots,c_n+d_n-1$ belong to
$\Fexc_n$.
\end{remark}

\subsection{Summary, and the proofs of Theorems
\texorpdfstring{\ref{thm:A}}{A} and \texorpdfstring{\ref{thm:B}}{B}}
\label{summarysec}

We collect what has been proved in one statement. It is the only result
of Sections~\ref{profile}--\ref{limit} which is used in the proofs of
Theorems~\ref{thm:A}--\ref{thm:D}. Compared with Theorems~\ref{thm:A} and~\ref{thm:B}
it has three additional features, needed for Theorems~\ref{thm:C} and~\ref{thm:D}:
the length function is arbitrary, the tower starts from an arbitrary
block and stays close to it, and the exponents of the approximating
powers can be prescribed.

\begin{theorem}[The tower]\label{tower}
Let $\ell$ be an unbounded length function. Let $(K_0,T_0,e_0)$ be a
block of dimension $d_0$, let $0<\alpha\le1$, let
$\Phi,\Psi:\N\to[1,\infty)$ be non-decreasing and tend to infinity, and
let $(F_i)_{i\in I}$ be a finite or countable, possibly empty, family of
subsets of $\N$, each of which satisfies \eqref{affine}.
There are a separable infinite-dimensional Hilbert space $\cK$
containing $K_0$, an operator $T$ on $\cK$, subspaces
$K_0\subset K_1\subset\cdots$ of dimensions $d_0<d_1<\cdots$ with dense
union, and integers $b_n\ge n+1$, with the following properties.
\begin{enumerate}[label=\textup{(T\arabic*)},ref=\textup{(T\arabic*)},leftmargin=*]
\item\label{T:init} \emph{Initial block.} $T^ie_0=T_0^ie_0$ for
$0\le i<d_0$. For every polynomial $p$ of degree at most $d_0$,
\[
 \dist_0(p(T),p(T_0))\le\alpha|p|_1,\qquad
 \norm{p(T)}\le\max\{\norm{p(T_0)},(1+\alpha)|p|_1\}+\alpha|p|_1 ,
\]
where $\dist_0(B,Q)=\max\{\norm{(B-Q)|_{K_0}},\norm{(B^*-Q^*)|_{K_0}}\}$
and the adjoint of an operator on $K_0$ is taken on $K_0$.
\item\label{T:safe} \emph{Protected exponents.} If $d_n\le k<d_{n+1}$
and $\ell(k)\le b_n$, then
\[
 1\le\norm{T^k}\le1+\frac{\alpha}{n+1}+\frac{\alpha}{2^{n+1}},\qquad
 \max\{\norm{T^k|_{K_n}},\norm{(T^*)^k|_{K_n}}\}\le\frac{\alpha}{2^n}.
\]
\item\label{T:unsafe} \emph{Unprotected exponents.} If
$d_n\le k<d_{n+1}$ and $\ell(k)>b_n$, then
$\norm{T^k}\le(1+2\alpha)\Phi(b_n)$.
\item\label{T:hc} \emph{Orbits.} Every non-zero vector is hypercyclic
for $T$ and for $T^*$.
\item\label{T:spec} \emph{Spectrum.} $\sigma_{\ess}(T)=\sigma(T)=\dd$.
\item\label{T:opt} \emph{Optimal approximation.} For every $Q\in\A(T)$
there is a strictly increasing sequence $(c_j)$ with \eqref{optimal},
and with \eqref{affopt} for all integers $q\ge1$ and $r\ge0$.
For each $i\in I$ this sequence can be chosen in $F_i$. Consequently
the sets $\{T^cx:c\in F_i\}$ and $\{(T^*)^cx:c\in F_i\}$ are dense for
every non-zero vector $x$ and every $i\in I$.
\item\label{T:basis} \emph{Orbit basis.} The conclusions of
Proposition~\textup{\ref{orbitbasis}} hold, with
$\{0,\ldots,d_0-1\}\subseteq\Fexc$.
\end{enumerate}
Consequently $\norm{T^k}\le(1+2\alpha)\Phi(\ell(k))$ for all $k\ge d_0$,
$\norm{T^a}\le1+2\alpha$ for all $a\in A$ with $a\ge d_0$, and
\eqref{stability} holds for every $b\in\N$.
\end{theorem}

\begin{proof}
Carry out the construction of Section~\ref{schedule} with the given
data. Then
\ref{T:init} is Lemma~\ref{limitlemma}(c),(d) at level $0$, with
$\tau_0=\alpha$ and $\etat0\le\alpha$. Proposition~\ref{powerbounds}
gives \ref{T:safe}, \ref{T:unsafe} and the three consequences stated
after \ref{T:basis}. Corollary~\ref{hccor} gives
\ref{T:hc} and \ref{T:opt}, Proposition~\ref{specprop} gives
\ref{T:spec}, and Proposition~\ref{orbitbasis} gives \ref{T:basis}.
\end{proof}

\begin{remark}[Condition \eqref{affine} is necessary]\label{affinenecessary}
Let $T$ be the operator of Theorem~\ref{tower} and let $F\subseteq\N$.
Suppose that, for all $\lambda$ in some unbounded subset of
$(0,\infty)$, the operator $\lambda I$ is the strong limit of a
sequence $(T^{c_j})$ with all $c_j$ in $F$. This is the case, for
instance, if every element of $\A(T)$ is such a limit. Then $F$
satisfies \eqref{affine}. Indeed, if $\ell(qc+r)\le b$ for all
$c\in F$, then $\norm{T^{qc+r}}\le(1+2\alpha)\Phi(b)$ for all $c\in F$
with $qc+r\ge d_0$, so that $\sup_{c\in F}\norm{T^{qc+r}}<\infty$. This
contradicts Lemma~\ref{obstruction}.
\end{remark}

\begin{proof}[Proof of Theorems~\textup{\ref{thm:A}}
and~\textup{\ref{thm:B}}]
By Section~\ref{statements} it remains to prove
$(\ref{A:length})\Rightarrow(\ref{A:universal})$ in
Theorem~\ref{thm:A}, with the additional properties of
Theorem~\ref{thm:B}. Suppose that $\ell_E$ is unbounded and let
$\varepsilon$, $\Phi$ and $\Psi$ be given. Apply Theorem~\ref{tower}
with $\ell=\ell_E$ to the block
$(K_0,T_0,e_0)=(\C,0,1)$, with $\alpha=\min\{1,\varepsilon/4\}$ and with
the empty family of sets. The resulting operator acts on a separable
infinite-dimensional complex Hilbert space, and we transport it to
$\ell^2$ by a unitary operator. Here
$d_0=1$, so the estimates following \ref{T:basis} hold for all $k\ge1$.
Since $1+2\alpha<1+\varepsilon$, they give \eqref{env}, with strict
inequality for the supremum over $A$, and \eqref{stability}. The orbit
assertion is \ref{T:hc}, and properties
(\ref{B:spec}), (\ref{B:opt}) and (\ref{B:basis}) of
Theorem~\ref{thm:B} are
\ref{T:spec}, \ref{T:opt} and \ref{T:basis}.
\end{proof}

\section{\texorpdfstring{Strong-$*$}{Strong-*} density under prescribed power bounds}\label{density}

In this section we prove Theorems~\ref{thm:C} and~\ref{thm:D}. Recall
the setting. We
fix a separable infinite-dimensional complex Hilbert space $\cL$ and a
sequence $B=(B_k)_{k\ge1}$ of finite real numbers with
$B_*=\inf_kB_k>1$. The effective bounds $\pi_k$ are given by
\eqref{effective}, the class $\cC_B$ consists of the operators $S$ on
$\cL$ with $\norm{S^k}\le B_k$ for all $k\ge1$, and $\cU_B$ consists of
the operators $T$ on $\cL$ for which every non-zero vector is
hypercyclic for both $T$ and $T^*$ and $\sup_k\norm{T^k}/B_k<1$.

The equivalence of conditions (\ref{C:pi}) and (\ref{C:unbounded}) and
the implications
$(\ref{C:dense})\Rightarrow(\ref{C:hc})\Rightarrow(\ref{C:unbounded})$
of Theorem~\ref{thm:C} were proved in Section~\ref{effsec}. It remains
to show that (\ref{C:pi}) implies (\ref{C:dense}), with the refinement
stated in the theorem, and to prove Theorem~\ref{thm:D}.

The proof given in this section uses Theorem~\ref{tower} as a black
box, and it needs the hypothesis $\inf_kB_k>1$.
Section~\ref{nomargin} proves Theorem~\ref{thm:E} by a modified tower,
and that theorem contains the two density implications proved here, as
explained in the introduction. We give the present proof first because
it is simpler. Here the profile is the same in every row, and the
tolerances are fixed in advance.

\subsection{The strategy}

The class $\cC_B$ is bounded in norm by $B_1$, and $\cL$ is separable.
Hence the strong-$*$ topology on $\cC_B$ is metrisable, and the
strong-$*$ density of $\cU_B$ means that every operator in $\cC_B$ is
the strong-$*$ limit of a sequence in $\cU_B$. Moreover $\cC_B$ is
strong-$*$ closed in the closed ball of radius $B_1$, because on
bounded sets multiplication is jointly continuous for the strong
operator topology and the norm is lower semicontinuous for strong
convergence. This ball is a Polish space for the strong-$*$ topology,
and therefore so is $\cC_B$.

Let $S_0\in\cC_B$. Every strong-$*$ neighbourhood of $S_0$ contains
all the operators $T$ such that
\begin{equation}\label{goal}
 \norm{(T-S_0)x}+\norm{(T^*-S_0^*)x}\le\epsilon\norm x\qquad(x\in\cL_0),
\end{equation}
for a suitable non-zero finite-dimensional subspace
$\cL_0\subseteq\cL$ and a suitable $\epsilon>0$. So, given $\cL_0$ and
$\epsilon$, we have to find $T\in\cU_B$ with \eqref{goal}. The proof
has three steps.
\begin{enumerate}[label=\textup{\arabic*.}]
\item \emph{A block near $S_0$} (Lemma~\ref{blocknear}). We replace
$S_0$ by a block $(K_0,T_0,e_0)$, that is, by a nilpotent matrix with a
cyclic vector, which acts almost like $S_0$ on a copy of $\cL_0$, for
the operator and for the adjoint, and which satisfies the prescribed
bounds with a margin.
\item \emph{Extension inside the class} (Lemma~\ref{classlemma}). We
start the tower of Theorem~\ref{tower} at this block, with the length
function $L_B$ and with a growth function $\Phi$ adapted to the bounds.
The limit operator stays close to $T_0$ on $K_0$ by \ref{T:init}, and
all its powers satisfy the bounds with a margin.
\item \emph{Transport.} A unitary operator carries the limit operator
to $\cL$ and the copy of $\cL_0$ back to $\cL_0$.
\end{enumerate}

\subsection{Extending a block inside the class}

We state the second step for a general sequence of bounds and a general
length function, since this costs nothing and is useful in two ways. In
the proofs of Theorems~\ref{thm:C} and~\ref{thm:D} the lemma is applied to the effective
bounds $\pi$ in place of $B$, and Remark~\ref{otherlengths} uses other
length functions.

\begin{lemma}[Extending a block inside the class]\label{classlemma}
Let $\ell$ be an unbounded length function such that
\begin{equation}\label{Mcond}
 \lim_{b\to\infty}\,\inf\{B_k:\ell(k)\ge b\}=\infty .
\end{equation}
Let $(K_0,T_0,e_0)$ be a block of dimension $d_0$ such that
$\norm{T_0^k}\le\varrho B_k$ for $1\le k<d_0$, where $0<\varrho<1$. Put
\[
 \Phi(b)=\big(\inf\{B_k:\ell(k)\ge b\}\big)^{1/2}\qquad(b\ge1).
\]
Then $\Phi:\N\to[1,\infty)$ is non-decreasing and tends to infinity.
Moreover, if $0<\alpha\le1$ satisfies
\begin{equation}\label{alphacond}
 1+2\alpha<\sqrt{B_*}\qquad\text{and}\qquad\varrho+\frac\alpha{B_*}<1 ,
\end{equation}
then every operator $T$ given by Theorem~\textup{\ref{tower}} for
$\ell$, $(K_0,T_0,e_0)$, $\alpha$ and $\Phi$, with any $\Psi$ and any
family $(F_i)_{i\in I}$, satisfies
\begin{equation}\label{classbounds}
 \dist_0(T,T_0)\le\alpha,\qquad
 \sup_{k\ge1}\frac{\norm{T^k}}{B_k}<1,\qquad
 \norm{T^k}\le(1+2\alpha)\sqrt{B_k}\quad(k\ge d_0).
\end{equation}
\end{lemma}

By the last estimate, $\norm{T^k}/B_k\to0$ along every sequence on
which $B_k\to\infty$.

\begin{proof}
The sets defining the infima are non-empty because $\ell$ is unbounded,
and they decrease as $b$ increases. Hence $\Phi$ is non-decreasing. It
is at least $B_*^{1/2}>1$, and it tends to infinity by \eqref{Mcond}.

Let $\alpha$ satisfy \eqref{alphacond}. By \ref{T:init} for $p=z$ we
have $\dist_0(T,T_0)\le\alpha$. By \ref{T:init} for $p=z^k$ with
$1\le k<d_0$,
\[
 \frac{\norm{T^k}}{B_k}\le\frac{\max\{\varrho B_k,1+\alpha\}+\alpha}{B_k}
 \le\max\Big\{\varrho+\frac\alpha{B_*},\frac{1+2\alpha}{B_*}\Big\}<1 .
\]
For $k\ge d_0$ Theorem~\ref{tower} gives
\[
 \norm{T^k}\le(1+2\alpha)\,\Phi(\ell(k))\le(1+2\alpha)\sqrt{B_k},
 \qquad\text{hence}\qquad
 \frac{\norm{T^k}}{B_k}\le\frac{1+2\alpha}{\sqrt{B_k}}
 \le\frac{1+2\alpha}{\sqrt{B_*}}<1 ,
\]
because $k$ itself belongs to the set defining $\Phi(\ell(k))$. These
estimates are uniform in $k$.
\end{proof}

\subsection{A block near a given operator}

\begin{lemma}[A block near a given operator]\label{blocknear}
Let $S_0\in\cC_B$, let $\cL_0\subseteq\cL$ be a non-zero
finite-dimensional subspace, put
$\cL_0'=\cL_0+S_0\cL_0+S_0^*\cL_0$, and let $\delta>0$. There are a
block $(K_0,T_0,e_0)$, a number $0<\varrho<1$ and a linear isometry
$\jmath:\cL_0'\to K_0$ such that
\begin{align}
 \norm{T_0^k}&\le\varrho\,B_k\qquad(1\le k<\dim K_0),\label{blockbounds}\\
 \max\{\norm{T_0\jmath x-\jmath S_0x},
       \norm{T_0^*\jmath x-\jmath S_0^*x}\}
 &\le\delta\norm x\qquad(x\in\cL_0).\label{blockapprox}
\end{align}
\end{lemma}

The lemma and its proof do not use the hypothesis $\inf_kB_k>1$. They
are valid for every sequence $B$ of positive numbers.

The idea is the following. Multiplying $S_0$ by a number $r<1$ creates
the margin. Tensoring with a truncated shift $F_n$ makes the operator
nilpotent, so that its restriction to a suitable finite-dimensional
invariant subspace is a nilpotent matrix. The price is that the tensor
product moves the vectors $x\otimes\bu_i$ along the second factor. But
the unit vector whose coordinates are the values of the sine at $n$
equidistant points of a half-period is almost fixed by $F_n$ and by
$F_n^*$ when $n$ is large, with an error of order $1/n$, and this is
where we embed $\cL_0'$. Finally
a nilpotent matrix becomes cyclic after an arbitrarily small
perturbation.

\begin{proof}
\emph{A nilpotent matrix near $S_0$.}
For $0<r<1$ and an integer $n\ge2$ consider, on the Hilbert space
tensor product $\cL\otimes\C^n$,
\[
 \widehat S=rS_0\otimes F_n,\qquad
 \mathbf s_n=\Big(\frac2{n+1}\Big)^{1/2}\sum_{i=0}^{n-1}
 \sin\big((i+1)\varphi_n\big)\,\bu_i,\qquad
 \jmath x=x\otimes\mathbf s_n\quad(x\in\cL),
\]
where $\varphi_n=\pi/(n+1)$ with the number $\pi=3.14159\ldots$, so
that $0<\varphi_n\le4/n$. The vector $\mathbf s_n$ has norm one.
Then $\jmath$ is an isometry. The space
$K_0=\sum_{j=0}^{n-1}\widehat S^{\,j}\jmath\cL_0'$ is
finite-dimensional, it contains $\jmath\cL_0'$, and it is
$\widehat S$-invariant since $\widehat S^{\,n}=0$.
Let $t_0=\widehat S|_{K_0}$. Then $t_0$ is nilpotent and
\begin{equation}\label{tensorpowers}
 \norm{t_0^k}\le r^k\norm{S_0^k}\,\norm{F_n^k}\le r\,B_k\qquad(k\ge1).
\end{equation}
Moreover, for $x\in\cL_0$,
\begin{equation}\label{tensorapprox}
 \max\{\norm{t_0\jmath x-\jmath S_0x},
       \norm{t_0^*\jmath x-\jmath S_0^*x}\}
 \le\norm{S_0}\,(1-r+\varphi_n)\norm x .
\end{equation}
Indeed, by the addition formula for the sine,
$(F_n+F_n^*)\mathbf s_n=2\cos(\varphi_n)\,\mathbf s_n$. Since $F_n$ is
a contraction and $\mathbf s_n$ is a real unit vector,
\[
 \norm{F_n\mathbf s_n-\mathbf s_n}^2
 \le2-2\ip{F_n\mathbf s_n}{\mathbf s_n}
 =2-\ip{(F_n+F_n^*)\mathbf s_n}{\mathbf s_n}
 =2-2\cos\varphi_n\le\varphi_n^2 ,
\]
and the same holds for $F_n^*$. So
$\norm{rF_n\mathbf s_n-\mathbf s_n}$ and
$\norm{rF_n^*\mathbf s_n-\mathbf s_n}$ are at most $1-r+\varphi_n$. The
first estimate in \eqref{tensorapprox} follows from
$t_0\jmath x-\jmath S_0x=S_0x\otimes(rF_n\mathbf s_n-\mathbf s_n)$. For
the second, $t_0^*=P_{K_0}\widehat S^*|_{K_0}$, where $P_{K_0}$ is the
orthogonal projection onto $K_0$, and $\jmath S_0^*x\in K_0$ because
$S_0^*x\in\cL_0'$. Hence
$t_0^*\jmath x-\jmath S_0^*x
=P_{K_0}\big(S_0^*x\otimes(rF_n^*\mathbf s_n-\mathbf s_n)\big)$.
We now fix $r$ and $n$ so that the right-hand side of
\eqref{tensorapprox} is at most $\delta\norm x/2$.

\smallskip
\noindent\emph{Making it cyclic.}
Fix a Jordan basis for $t_0$, arrange its chains consecutively, and
send the last vector of each chain except the last to a small non-zero
multiple of the first vector of the next. This defines an operator
$T_0$ on $K_0$ which shifts the whole basis, with non-zero weights. So
$T_0$ is nilpotent and has a cyclic vector, and we choose a cyclic unit
vector $e_0$. Then $(K_0,T_0,e_0)$ is a block. The basis is fixed, so
$T_0\to t_0$ in norm as the multiples tend to zero. Fix $\varrho$ with
$r<\varrho<1$. By \eqref{tensorpowers} and the continuity of finitely
many powers we can achieve \eqref{blockbounds} together with
$\norm{T_0-t_0}\le\delta/2$. Since
$\norm{T_0^*-t_0^*}=\norm{T_0-t_0}$, the estimate \eqref{blockapprox}
follows from \eqref{tensorapprox}. Finally we restrict $\jmath$ to
$\cL_0'$.
\end{proof}

\subsection{Proofs of Theorems \texorpdfstring{\ref{thm:C}}{C} and
\texorpdfstring{\ref{thm:D}}{D}}

\begin{proof}[Proof of $(\ref{C:pi})\Rightarrow(\ref{C:dense})$ in
Theorem~\textup{\ref{thm:C}}, with its refinement, and of
$(\ref{D:affine})\Rightarrow(\ref{D:dense})$ in
Theorem~\textup{\ref{thm:D}}]
Let $\Psi$ be as in Theorem~\ref{thm:C}, and let $(F_i)_{i\in I}$ be
either the empty family or a family satisfying \eqref{piaffine}. Assume
that $\sup_k\pi_k=\infty$. In the second case this follows from
\eqref{piaffine}. We have to show that the operators in $\cU_B(\Psi)$
whose approximating sequences in \eqref{optimal} and \eqref{affopt} can
be chosen in each
$F_i$ are strong-$*$ dense in $\cC_B$.

\smallskip
\noindent\emph{Reduction to the effective bounds.}
By Lemma~\ref{effectivelemma}, $\cC_B=\cC_\pi$ and $\cU_B=\cU_\pi$. The
sequence $\pi$ is finite and submultiplicative, and
$\inf_k\pi_k=B_*>1$, since $B_*\le\pi_k\le B_k$. We shall therefore
apply Lemmas~\ref{classlemma} and~\ref{blocknear} to the sequence $\pi$
in place of $B$. We work with the length function $\ell=L_B$ of
\eqref{budgetlength}. By Lemma~\ref{budgetlemma} it is an unbounded
length function, it satisfies \eqref{Mcond} for the sequence $\pi$ by
\eqref{Mcond0}, and $\ell$ is unbounded on a set of integers if and
only if $\pi$ is. In particular \eqref{piaffine} says precisely that
each $F_i$ satisfies \eqref{affine} for this $\ell$.

Let $S_0\in\cC_B$, let $\cL_0\subseteq\cL$ be a non-zero
finite-dimensional subspace and let $\epsilon>0$.

\smallskip
\noindent\emph{Step 1.} Lemma~\ref{blocknear} with $\delta=\epsilon/4$
gives a block $(K_0,T_0,e_0)$ of dimension $d_0$, a number $\varrho<1$
and an isometry $\jmath:\cL_0'\to K_0$ with \eqref{blockapprox} and
$\norm{T_0^k}\le\varrho\,\pi_k$ for $1\le k<d_0$.

\smallskip
\noindent\emph{Step 2.} Choose $0<\alpha\le\min\{1,\epsilon/4\}$ with
\eqref{alphacond}, and let $T_\cK$ on $\cK\supseteq K_0$ be the operator
of Theorem~\ref{tower} for $\ell$, the block $(K_0,T_0,e_0)$, $\alpha$,
the function $\Phi(b)=(\inf\{\pi_k:\ell(k)\ge b\})^{1/2}$ of
Lemma~\ref{classlemma}, $\Psi$ and the family
$(F_i)_{i\in I}$. By Lemma~\ref{classlemma},
\begin{equation}\label{step2}
 \dist_0(T_\cK,T_0)\le\alpha ,\qquad
 \sup_{k\ge1}\frac{\norm{T_\cK^k}}{\pi_k}<1,\qquad
 \norm{T_\cK^k}\le(1+2\alpha)\sqrt{\pi_k}\quad(k\ge d_0).
\end{equation}

\smallskip
\noindent\emph{Step 3.} The spaces $\cK$ and $\cL$ are separable and
infinite-dimensional, and $\jmath\cL_0'$ and $\cL_0'$ have the same
finite dimension. Hence there is a unitary $\Upsilon$ from $\cK$ onto
$\cL$ with $\Upsilon\jmath x=x$ for $x\in\cL_0'$. Put
$T=\Upsilon T_\cK\Upsilon^{-1}$.

\smallskip
\noindent\emph{The operator $T$ has the required properties.}
Unitary equivalence preserves all the properties in question. By
\eqref{step2} and \ref{T:hc}, $T\in\cU_\pi=\cU_B$. The last estimate in
\eqref{step2} leaves out finitely many exponents and so gives
\eqref{sqrtbound}. Properties
(\ref{B:spec}), (\ref{B:opt}) and (\ref{B:basis}) of
Theorem~\ref{thm:B} are \ref{T:spec}, \ref{T:opt} and \ref{T:basis}.
For the orbit basis the first $d_0$ indices are among the exceptions,
which is allowed because only large $N$ matter. By
Theorem~\ref{tower}, \eqref{stability} holds for $\ell=L_B$, and this
is \eqref{pistability} because $L_B$ and $\pi$ are bounded on the same
sets. Finally \ref{T:opt} provides the approximating sequences in each
$F_i$ and the density of both orbits along $F_i$.

\smallskip
\noindent\emph{The operator $T$ is close to $S_0$.}
Let $x\in\cL_0$. Then $S_0x\in\cL_0'$, so
$x=\Upsilon\jmath x$ and $S_0x=\Upsilon\jmath S_0x$. As
$\jmath x\in K_0$,
\[
 (T-S_0)x=\Upsilon\big[(T_\cK-T_0)\jmath x
                  +(T_0\jmath x-\jmath S_0x)\big],
\]
and \eqref{step2} and \eqref{blockapprox} give
$\norm{(T-S_0)x}\le(\alpha+\delta)\norm x\le\epsilon\norm x/2$. The same
computation with $T_\cK^*$, $T_0^*$ and $S_0^*$, using
$S_0^*x\in\cL_0'$, gives
$\norm{(T^*-S_0^*)x}\le\epsilon\norm x/2$. This is \eqref{goal}.
\end{proof}

\begin{proof}[Proof of the remaining assertions of
Theorem~\textup{\ref{thm:D}}]
The set of operators in (\ref{D:dense}) is dense in $\cC_B$, which is
not empty, so it contains some operator $T$. Since
$\lambda I\in\A(T)$ for every $\lambda>0$, this operator has the
property in (\ref{D:some}), with $\Lambda_i=(0,\infty)$. So
(\ref{D:dense}) implies (\ref{D:some}).

Let $T\in\cC_B$ be as in (\ref{D:some}), and fix $i\in I$, $q\ge1$ and
$r\ge0$. Lemma~\ref{obstruction}, applied with $F=F_i$ and
$\Lambda=\Lambda_i$, gives $\sup_{c\in F_i}\norm{T^{qc+r}}=\infty$. But
$\norm{T^{qc+r}}\le\pi_{qc+r}$ by Lemma~\ref{effectivelemma}(b), so
\eqref{piaffine} holds. So (\ref{D:some}) implies (\ref{D:affine}).

Finally let $T$ be as in (\ref{D:dense}), let $x\ne0$, let $i\in I$ and
let $p$ be a polynomial. By \eqref{optimal} for $Q=p(T)$ there are
$c_j\in F_i$ with $T^{c_j}x\to p(T)x$ and
$(T^*)^{c_j}x\to p(T)^*x$. The vectors $p(T)x$ are dense, because $x$
is hypercyclic for $T$. The vectors $p(T)^*x$ are the vectors
$\tilde p(T^*)x$, where $\tilde p$ has the conjugate coefficients, and
they are dense because $x$ is hypercyclic for $T^*$. This proves the
last assertion.
\end{proof}

\subsection{Remarks and examples}

\begin{remark}[Other length functions]\label{otherlengths}
The proof used the length $L_B$ only through Lemma~\ref{classlemma}. It
therefore works for every unbounded length function $\ell$ satisfying
\eqref{Mcond}, applied to $B$ itself. For such $\ell$ we obtain a
strong-$*$ dense set of operators in $\cU_B$ with properties
(\ref{B:spec})--(\ref{B:basis}) of Theorem~\ref{thm:B}, with
\eqref{stability} for this $\ell$, with
$\sup_k\norm{T^k}/\sqrt{B_k}<\infty$, and with approximating exponents
in each member of any finite or countable family satisfying
\eqref{affine} for this $\ell$. Condition \eqref{stability} for $\ell$
implies \eqref{pistability}. Indeed, for fixed $D>1$, \eqref{Mcond}
shows that $\ell$ is bounded on $\{j:B_j\le D\}$, and hence on
$\{k:\pi_k\le D\}$ by \eqref{boundedcost} and subadditivity.
\end{remark}

\begin{example}[The bounds of Theorem~\ref{thm:A}]\label{exampleA}
Let $E\subseteq\N$ be such that $\ell_E$ is unbounded, let $C>1$ and
let $\Phi:\N\to[1,\infty)$ be non-decreasing and tend to infinity. Put
\[
 B_k=\min\{C^{\ell_E(k)},\,C\,\Phi(\ell_E(k))\}\qquad(k\ge1).
\]
Then $B_*\ge C$, and $\cC_B$ consists of the operators $S$ with
$\norm{S^a}\le C$ for $a\in A$ and
$\norm{S^k}\le C\,\Phi(\ell_E(k))$ for all $k\ge1$, by \eqref{trivial}.
The length $\ell_E$ satisfies \eqref{Mcond}, because
$\inf\{B_k:\ell_E(k)\ge b\}\ge\min\{C^b,C\,\Phi(b)\}$. By
Remark~\ref{otherlengths}, the operators $T\in\cU_B$ with
\eqref{stability} are strong-$*$ dense in $\cC_B$. Each of them
satisfies \eqref{env} with $\varepsilon=C-1$. Thus this density
assertion strengthens Theorem~\ref{thm:A}(\ref{A:universal}) with
$\varepsilon=C-1$: the operators described there approximate, in the
strong-$*$ topology, every operator which satisfies the bounds
\eqref{env} with non-strict inequalities.

Membership of $\cU_B$ is more than \eqref{env} with $\varepsilon=C-1$,
because it requires a uniform margin in both bounds, and \eqref{env}
gives no margin in the second one. That $\cU_B$ is not empty also
follows directly from Theorem~\ref{thm:A}(\ref{A:universal}), applied
with some $0<\varepsilon'<C-1$. Indeed, for such an operator
\eqref{trivial} and \eqref{env} give
$\norm{T^k}\le\min\{(1+\varepsilon')^{\ell_E(k)},
(1+\varepsilon')\Phi(\ell_E(k))\}$, and therefore
$\sup_k\norm{T^k}/B_k\le(1+\varepsilon')/C<1$.

This example also shows how Theorem~\ref{thm:E} is related to
Theorems~\ref{thm:A} and~\ref{thm:B}. The effective bounds of the
example are unbounded. Indeed, a product in \eqref{effective} which is
at most $D$ has at most $\log D/\log C$ factors $B_j\le D$. For each of
them $\ell_E(j)$ is bounded in terms of $D$, because $\Phi$ tends to
infinity, and so is $\ell_E$ of the sum of the indices, by
subadditivity. Hence $\pi$ is bounded only on sets on which $\ell_E$ is
bounded, and conversely $\pi_k\le C^{\ell_E(k)}$. Consequently
Theorem~\ref{thm:E}, applied to these bounds with $C=1+\varepsilon$,
by itself gives Theorem~\ref{thm:A}(\ref{A:universal}) together with
Theorem~\ref{thm:B}. The uniform margin gives the strict inequality in
\eqref{env}, the inequalities $\norm{T^k}<\pi_k\le B_k$ give the growth
bound, and \eqref{pistability} is \eqref{stability}.
\end{example}

\begin{example}[Prescribed exponents]\label{exampleF}
Take $B_k=C^{\ell_E(k)}$ with $C>1$, so that $\pi_k=B_k$ and
\eqref{piaffine} reads $\sup_{c\in F_i}\ell_E(qc+r)=\infty$. Let $E$ be
the set of powers of two. Then $\ell_E$ is the binary digit sum $s_2$.
Consider
\[
 F_1=\{2^j-1:j\ge1\},\qquad F_2=\{2^j(2^j-1):j\ge1\}.
\]
Both sets have unbounded digit sums. The set $F_1$ fails
\eqref{piaffine}, since $s_2(c+1)=1$ on $F_1$. The set $F_2$ satisfies
it. Indeed, fix $q\ge1$, $r\ge0$ and take $2^j>\max\{q,r\}$. The identity
\[
 q(2^j-1)=(q-1)2^j+(2^j-q)
\]
gives $s_2(q(2^j-1))=j$, since the low $j$ digits are the complements
of the digits of $q-1$ padded to length $j$ with zeros. Thus
$s_2(q\,2^j(2^j-1)+r)=j+s_2(r)$. By
Theorem~\ref{thm:D} there is therefore a dense set of
operators $T\in\cU_B$ for which every element of $\A(T)$ is
approximated optimally along a sequence in $F_2$, whereas no operator
in $\cC_B$ has this property for $F_1$. Thus adding one can destroy the
unboundedness of the length.

The dilations in \eqref{piaffine} are needed too. Put $m_j=2^{2^j}$,
$F=\{m_j:j\ge1\}$ and $E=\{2m_j:j\ge1\}$. For fixed $r\ge0$ and all
large $j$, we have $m_j+r<2m_j$. Every summand from $E\cup\{1\}$
in a representation of $m_j+r$ is then at most $2m_{j-1}$, whence
$\ell_E(m_j+r)\ge m_j/(2m_{j-1})\to\infty$. Nevertheless
$\ell_E(2m_j)=1$ for every $j$. So $\ell_E$ is unbounded on every
translate of $F$, while \eqref{piaffine} fails for $q=2$ and $r=0$.
\end{example}

\begin{remark}[The family must be fixed first]\label{orderremark}
In Theorem~\ref{thm:D} the family $(F_i)_{i\in I}$ is
given before the operators, and the dense set of operators depends on
it. This cannot be improved. Let $T$ be any operator in $\cU_B(\Psi)$,
as in Theorem~\ref{thm:C}. By \eqref{optimal} there are
$c_1<c_2<\cdots$ with $T^{c_j}\sa I$. For $q\ge1$ and $r\ge0$ it follows
that $T^{qc_j+r}\to T^r$ strongly, and $T^r\ne0$ because $T$ is
hypercyclic. By \eqref{pistability}, no subsequence of
$(\pi_{qc_j+r})_{j\ge1}$ is bounded. Hence the set $F=\{c_j:j\ge1\}$
satisfies \eqref{piaffine}. However, a sequence of powers of $T$ with
exponents in $F$ which converges strongly has limit $I$ or $T^c$ for
some $c\in F$. So the element $0$ of $\A(T)$ is not a strong limit of
such powers. Thus the property in Theorem~\ref{thm:D}(\ref{D:dense})
fails for this $T$ and this $F$, and in particular it cannot hold
simultaneously for all the sets satisfying \eqref{piaffine}.

Note also that condition (\ref{D:some}) of Theorem~\ref{thm:D} concerns
the approximation of operators. For the density of the sets
$\{T^cx:c\in F_i\}$ alone, condition \eqref{piaffine} is not necessary
(Theorem~\ref{thm:G}).
\end{remark}

\begin{remark}[The hypothesis $\inf_kB_k>1$]\label{hypothesisremark}
Let $B=(B_k)_{k\ge1}$ be any sequence of positive real numbers, and
define $\pi$, $\cC_B$ and $\cU_B$ as before. The set $\cU_B$ is empty
unless $\inf_kB_k>1$. Indeed, a hypercyclic operator $T$ satisfies
$\norm{T^k}>1$ for every $k\ge1$. Otherwise division with remainder
gives $\sup_n\norm{T^n}\le\max_{0\le r<k}\norm{T^r}$, and a power
bounded operator is not hypercyclic. Hence $\norm{T^k}\le uB_k$ for all
$k$, with $0<u<1$, forces $B_k>1/u$ for all $k$.

If $B_{k_0}\le1$ for some $k_0$, the bounds force power boundedness,
since $\pi_{qk_0+r}\le B_{k_0}^{\,q}B_1^{\,r}\le\max\{1,B_1\}^{k_0-1}$
for $q\ge0$ and $0\le r<k_0$. The intermediate case, in which $B_k>1$
for all $k$ and $\inf_kB_k=1$, is different, because
$\sup_k\pi_k=\infty$ is then possible. For example, let
$B_k=1+2^{-j}$ if $k=2^{2^j}$ with $j\ge1$, and $B_k=2^k$ for all other
$k$. Let $k=2^{2^j}-1$ with $j\ge2$. A decomposition of $k$ which uses
a summand $i\ge2^j$ not of the form $2^{2^n}$ has product at least
$B_i\ge2^{2^j}$. In every other decomposition all the summands are at
most $2^{2^{j-1}}$, each factor is at least $1+2^{1-j}$, and there are
at least $2^{2^{j-1}}-1$ factors. Hence
\[
 \pi_{2^{2^j}-1}\ge\min\Big\{2^{2^j},\,
 \big(1+2^{1-j}\big)^{2^{2^{j-1}}-1}\Big\}\longrightarrow\infty .
\]
In such a case $\cC_B$ contains operators which are not power bounded
and even hypercyclic operators, by Lemma~\ref{shiftlemma} and
Proposition~\ref{backshift}, whereas $\cU_B$ is empty. By
Theorem~\ref{thm:E}, $\cC_B$ then also contains operators for which
every non-zero vector is hypercyclic, and they are strong-$*$ dense in
$\cC_B$.
\end{remark}

\begin{remark}[Infinite bounds]\label{infinitebounds}
Theorems~\ref{thm:C} and~\ref{thm:D} extend to sequences $B$ with values in
$(1,\infty]$ such that $\inf_kB_k>1$ and $B_1<\infty$, where a bound
$B_k=\infty$ is no restriction and $\norm{T^k}/\infty=0$. Indeed
$B_*\le\pi_k\le B_1^{\,k}<\infty$, the proof of
Lemma~\ref{effectivelemma} still gives $\cC_B=\cC_\pi$ and
$\cU_B=\cU_\pi$, and $\pi$ is its own sequence of effective bounds. So
it suffices to apply the two theorems to the finite sequence $\pi$.
For instance, let $E\subseteq\N$ and $C>1$, and put $B_a=C$ for
$a\in E\cup\{1\}$ and $B_k=\infty$ otherwise. Then
$\pi_k=C^{\ell_E(k)}$, and we recover the setting of
Theorem~\ref{thm:A} without mentioning the additive length in the
bounds. The hypothesis $B_1<\infty$ cannot be omitted. If $B_k=C$ for
even $k$ and $B_k=\infty$ for odd $k$, then $\pi_k=\infty$ for odd $k$,
although every operator $S$ satisfying the bounds is power bounded,
with $\sup_k\norm{S^k}\le C\max\{1,\norm S\}$.
\end{remark}

\begin{remark}[Density and Baire category]\label{meagre}
When $\sup_k\pi_k=\infty$, the set $\cU_B$ is dense in the Polish space
$\cC_B$, but it is meagre. For $0<u<1$ put
$\mathcal N_u=\{S\in\cC_B:\norm S\le uB_1\}$. This set is relatively
closed, because the norm is lower semicontinuous for strong
convergence. It has empty interior. Indeed, let $S\in\cC_B$, let
$\cL_0$ be a finite-dimensional subspace of $\cL$ and put
$\cL_0'=\cL_0+S\cL_0+S^*\cL_0$. With the shift $W_\pi$ of
Lemma~\ref{effectivelemma}, the operator $S\oplus W_\pi$ on
$\cL\oplus\ell^2(\N_0)$ satisfies
$\norm{(S\oplus W_\pi)^k}=\max\{\norm{S^k},\pi_k\}\le B_k$ for all $k$,
and its norm is $\pi_1=B_1$. Choose a unitary $\Upsilon$ from
$\cL\oplus\ell^2(\N_0)$ onto $\cL$ with $\Upsilon(x\oplus0)=x$ for
$x\in\cL_0'$, and put $T=\Upsilon(S\oplus W_\pi)\Upsilon^{-1}$. Then
$T\in\cC_B$, $\norm T=B_1$, and $Tx=Sx$ and $T^*x=S^*x$ for all
$x\in\cL_0$. So every strong-$*$ neighbourhood of $S$ contains an
operator outside $\mathcal N_u$. Since
$\cU_B\subseteq\bigcup_{n\ge2}\mathcal N_{1-1/n}$, the set $\cU_B$ is
meagre. The same argument, applied to $S^k$ and $\pi_k$ in place of $S$
and $B_1$, shows that the operators $T\in\cC_B$ with
$\norm{T^k}=\pi_k$ for every $k\ge1$ form a comeagre subset of $\cC_B$.
These observations concern the norms of the powers alone. The category
of the larger set of all the operators in $\cC_B$ for which every
non-zero vector is hypercyclic is studied in Section~\ref{category}.
\end{remark}

\section{Bounds without a uniform margin}\label{nomargin}

In this section we prove Theorem~\ref{thm:E}. Throughout,
$B=(B_k)_{k\ge1}$ is a sequence of finite real numbers with $B_k>1$ for
every $k$, the effective bounds $\pi_k$ are given by \eqref{effective},
and $\sup_k\pi_k=\infty$. We do not assume that $\inf_kB_k>1$.

\subsection{What has to be changed}

Recall from Section~\ref{effsec} that $\pi_k>1$ for every $k$, that
$\cC_B=\cC_\pi$ and that the function $L_B$ of \eqref{budgetlength} is
an unbounded length function (Lemmas~\ref{effectivelemma}
and~\ref{budgetlemma}). Moreover a set $F\subseteq\N$ satisfies
\eqref{piaffine} if and only if it satisfies \eqref{affine} for
$\ell=L_B$.

When $\inf_kB_k=1$, the proof of Section~\ref{density} breaks down at
two points. First, Theorem~\ref{tower} bounds the norm of a protected
power by $1+\alpha/(n+1)+\alpha/2^{n+1}$. This number is close to one,
but it may exceed $\pi_k$. Secondly, the profile of Lemma~\ref{weights}
gives only $\norm{T_{n+1}^k}\le\rho^{\ell(k)+1}$ for the protected
exponents. Both the rounding of the cost to an integer and the
additional unit in \eqref{costshift} are harmless when
$\pi_k\ge B_*>1$, but not when $\pi_k$ is close to one. We remove the
two obstacles as follows.
\begin{itemize}
\item We work with the real-valued cost $\log\pi_k/\log\pi_1$ and let
the profile depend on the row. This removes the term $u/R$ from
\eqref{costshift}, and it gives $\norm{T_{n+1}^k}\le\pi_k^{\,t}$ for
the protected exponents, with $t>0$ as small as we wish
(Lemma~\ref{rowprofiles} and Proposition~\ref{rowextension}).
\item The strict inequalities $\norm{T_n^k}<\pi_k$ for the finitely
many exponents $k<d_n$ survive all the later steps, provided that the
later tolerances are small enough (Section~\ref{persistsec}).
\end{itemize}

\subsection{Profiles depending on the row}

Put
\begin{equation}\label{realcost}
 h(0)=0,\qquad h(k)=\frac{\log\pi_k}{\log\pi_1}\quad(k\ge1).
\end{equation}
Since $\pi$ is submultiplicative and $1<\pi_k\le\pi_1^{\,k}$,
\begin{equation}\label{realcostprop}
 h(1)=1,\qquad0<h(k)\le k\quad(k\ge1),\qquad
 h(i+j)\le h(i)+h(j)\quad(i,j\ge0),
\end{equation}
and $L_B=\lceil h\rceil$. In particular, for an integer $\bar n$ we
have $h(k)>\bar n$ if and only if $L_B(k)>\bar n$.

\begin{lemma}[Profiles depending on the row]\label{rowprofiles}
Let $R,d,b\ge1$ be integers, $M>1$ and $0<\tau\le1$, and let $\delta>0$
satisfy $\delta(d+b)\le\log(1+\tau)$. Let $F\subseteq\N$ satisfy
\eqref{piaffine}, for instance $F=\N$. For arbitrarily large integers
$c\in F$ with $c>2d$ there are functions
$\omega_s:\{0,\ldots,c-1\}\to[1,M]$, $0\le s<R$, with the following
properties.
\begin{enumerate}[label=\textup{(\alph*)}]
\item $\omega_s(0)=1$, $\omega_s(d)\le1+\tau$, $\omega_s(c-1)=M$ and
$e^{-\delta}\le\omega_s(i+1)/\omega_s(i)\le e^{\delta}$ for
$0\le i<c-1$.
\item $\omega_{s+1}(i)\le\omega_s(i)$ for $0\le s<R-1$ and $0\le i<c$.
\item Let $k\ge0$, let $0\le i,j<c$ and $u\ge0$ satisfy $i+k=uc+j$, and
let $s\ge0$ satisfy $s+u<R$. Then
\begin{equation}\label{realbound}
 \omega_{s+u}(j)\le e^{\delta h(k)}\,\omega_s(i).
\end{equation}
\item If moreover $d\le k<Rc$ and $h(k)\le b$, then $i<d$ implies
$j\ge d$ and $\omega_{s+u}(j)\le1+\tau$, and $j<d$ implies $i\ge d$ and
$\omega_s(i)=M$.
\end{enumerate}
\end{lemma}

In (c) the row $s$ is the row in which the transition starts, and
$s+u$ the row in which it ends. Compared with Lemma~\ref{weights}, the
factor $\rho^{\ell(k)+1}$ has become $e^{\delta h(k)}$, which is close
to one when $h(k)$ is small.

\begin{proof}
Fix an integer $N>d+b$ with $\delta N\ge\log M$. By
Lemma~\ref{windows}, applied to the length function $L_B$ with
$\bar u=R$, $\bar y=N+d$ and $\bar n=N+b$, there are arbitrarily large
$c\in F$ with $c>\max\{2d,N+d\}$ and
\begin{equation}\label{realwindow}
 h(vc+y)>N+b\qquad(1\le v\le R,\quad|y|\le N+d).
\end{equation}
For such a $c$ define
\[
 \nu_s(i)=\min\big\{h(a)+|a-rc-i|:a\in\N_0,\ r\in\N_0,\ r\le s\big\},
 \qquad\omega_s(i)=\min\{M,e^{\delta\nu_s(i)}\}
\]
for $0\le s<R$ and $0\le i<c$. The minimum is attained, because the
pair $(a,r)=(0,0)$ gives the value $i$ and only finitely many pairs
with $r\le s$ satisfy $|a-rc-i|\le i$. As in the proof of
Lemma~\ref{weights}, $\nu_s$ is $1$-Lipschitz in $i$ and
$0\le\nu_s(i)\le i$. Moreover every inequality
$\nu_{s'}(j)\le\nu_s(i)+y$ with $y\ge0$ gives
$\omega_{s'}(j)\le e^{\delta y}\omega_s(i)$. This proves (a), except
for the value at $c-1$, since $e^{\delta d}\le1+\tau$. The set of
admissible $r$ increases with $s$, so $\nu_{s+1}\le\nu_s$, which is
(b).

Suppose that $\nu_s(c-1)\le N$ and let $(a,r)$ be a minimiser. Then
$h(a)\le N$ and $|a-(r+1)c|\le N+1$ with $1\le r+1\le R$, contrary to
\eqref{realwindow}. Hence $\nu_s(c-1)>N$ and $\omega_s(c-1)=M$.

(c) Let $(a,r)$ be a minimiser for $\nu_s(i)$. The pair $(a+k,r+u)$ is
admissible for $\nu_{s+u}(j)$, because $r+u\le s+u$, and
$(a+k)-(r+u)c-j=a-rc-i$. By \eqref{realcostprop},
\[
 \nu_{s+u}(j)\le h(a+k)+|a-rc-i|\le\nu_s(i)+h(k).
\]

(d) Let $d\le k<Rc$ and $h(k)\le b$. Suppose that $j<d$. Then $u\ge1$,
because $i+k\ge d>j$. If we had $\nu_s(i)\le N$, a minimiser $(a,r)$
would satisfy
\[
 1\le r+u\le s+u<R,\qquad h(a+k)\le N+b,\qquad
 |a+k-(r+u)c|=|a-rc-i+j|\le N+d-1,
\]
contrary to \eqref{realwindow}. Hence $i\ge\nu_s(i)>N>d$ and
$\omega_s(i)=M$. Suppose now that $i<d$. Then $j\ge d$ by what has just
been proved, and (c) gives $\nu_{s+u}(j)\le\nu_s(i)+h(k)\le d-1+b$, so
that $\omega_{s+u}(j)\le e^{\delta(d+b)}\le1+\tau$.
\end{proof}

\subsection{The extension step}

\begin{proposition}[Extension step with profiles depending on the row]
\label{rowextension}
Let $(K,t,e)$, $\tau$, $\eta$, the type of the step, $m\ge m_0$, $R$,
$M$ and $C_*$ be as in Proposition~\textup{\ref{finiteprop}}. Let
$b\ge1$ be an integer, let $\delta>0$ satisfy
$\delta(d+b)\le\log(1+\tau)$, and let $c>2d$ and
$(\omega_s)_{0\le s<R}$ be as in Lemma~\textup{\ref{rowprofiles}}.
Carry out Construction~\textup{\ref{constr}} with the parameters
$\Gamma$, $\gamma$ and $M$ chosen as in
Section~\textup{\ref{paramsec}} and with the profile $\omega_s$ in row
$s$, that is, with
\[
 W\phi_{s,i}=\omega_s(i)\phi_{s,i},\qquad
 x_{sc+i}=\gamma\,\omega_s(i)\,\phi_{s,i}\qquad(d\le i<c)
\]
and
\[
 D_\cG\,\phi_{s,i}=\frac{\omega_s(i+1)}{\omega_s(i)}\,\phi_{s,i+1}
 \quad(d\le i<c-1),\qquad D_\cG\,\phi_{s,c-1}=0 .
\]
Then $(K',S,Ve)$ is a
block, and properties \ref{E:D}--\ref{E:all} and
\ref{E:long}--\ref{E:chain} of Proposition~\textup{\ref{finiteprop}}
hold, where in \ref{E:D} and \ref{E:orbit} the profile of row $s$ is
$\omega_s$ and the weights lie in $[e^{-\delta},e^{\delta}]$. Moreover,
for every integer $k$ with $d\le k<Rc$ and $h(k)\le b$,
\begin{equation}\label{realpowers}
 \norm{S^k}\le e^{\delta h(k)}\le1+\tau,\qquad
 \max\{\norm{S^k|_{\cH}},\norm{(S^k)^*|_{\cH}}\}\le\eta .
\end{equation}
\end{proposition}

\begin{proof}
We go through Section~\ref{finite} and indicate the changes. By
Lemma~\ref{rowprofiles}(a) the restriction of each $\omega_s$ to
$\{d,\ldots,c-1\}$ is an admissible profile, with $\rho=e^\delta$.

Lemma~\ref{chainlemma} uses only $1\le\omega\le M$, and
Lemmas~\ref{headlemma} and~\ref{longhead} do not involve the profile.
In Lemma~\ref{taillemma} the identity \eqref{cancel} holds, and the
non-zero entry for the transition in \eqref{FG} is now
$\omega_{s+u}(j)/\omega_s(i)$. In particular
\[
 S^c\phi_{s,i}=\frac{\omega_{s+1}(i)}{\omega_s(i)}\,\phi_{s+1,i}
 \qquad(0\le s<R-1,\ d\le i<c),
\]
and $S^c$ vanishes on the tail of the last row. By
Lemma~\ref{rowprofiles}(a),(b) these factors are at most one, and they
are equal to one for $i=c-1$. Thus $S^c|_\cG$ need not be a partial
isometry, but it is a contraction of norm one which maps the tail of
each row into the tail of the next. This is all that the proofs of
Lemma~\ref{longlemma} and of \eqref{convaffine} use.
Lemma~\ref{shortlemma} and the estimates \eqref{Dk} use the conditions
\eqref{admissible} in each row separately. With the parameters of
Section~\ref{paramsec} we obtain \ref{E:D}--\ref{E:all} and
\ref{E:long}--\ref{E:chain} as before, and
$\norm X\norm{X^{-1}}\le C_*$ because $1\le\omega_s\le M$.

For \eqref{realpowers} we repeat the proof of Lemma~\ref{safelemma}.
Let $d\le k<Rc$ and $h(k)\le b$, and write $S^k$ in the block form
\eqref{blockSk}. By Lemma~\ref{rowprofiles}(d) no head position is
mapped to a head position, the head positions which survive land in
tail columns where the profile of the row of arrival is at most
$1+\tau\le2$, and the tail positions mapped to head positions start in
columns where the profile of their row equals $M$. Hence $B_{11}=0$,
$\norm{B_{21}}\le2\gamma\norm{Y^{-1}}=\eta/2$ and
$\norm{B_{12}}\le\norm Y/(\gamma M)=\eta/2$. By \eqref{cancel} and
\eqref{realbound}, $B_{22}$ has at most one non-zero entry in each row
and column, each at most $e^{\delta h(k)}$. The orthogonality relations
$B_{12}B_{22}^*=0$ and $B_{21}^*B_{22}=0$ hold as before, since
$\Omega$ is still diagonal. Therefore
\[
 \norm{S^k}=\max\{\norm{B_{12}},\norm{B_{21}},\norm{B_{22}}\}
 \le\max\{\eta/2,e^{\delta h(k)}\}=e^{\delta h(k)}\le e^{\delta b}
 \le1+\tau,
\]
and $S^k|_\cH=B_{21}$, $(S^k)^*|_\cH=B_{12}^*$.
\end{proof}

\subsection{The tower with persistent strict inequalities}
\label{persistsec}

Fix a block $(K_0,T_0,e_0)$ of dimension $d_0$ such that
$\norm{T_0^k}<\pi_k$ for $1\le k<d_0$, a number $0<\alpha\le1$, a
function $\Psi$ as in Theorem~\ref{thm:E} and a finite or countable,
possibly empty, family $(F_i)_{i\in I}$ of subsets of $\N$ satisfying
\eqref{piaffine}. We carry out the construction of
Section~\ref{schedule} for the length function $\ell=L_B$, with the
following changes. The function $\Phi$ is not used.

\begin{enumerate}[label=\textup{(M\arabic*)},ref=\textup{(M\arabic*)},leftmargin=*]
\item\label{M:Delta} \emph{Bounds to be preserved.} Together with the
blocks we define numbers $\Delta_k$, $k\ge1$, in such a way that before
step $n$
\begin{equation}\label{persist}
 \max\{1,\norm{T_n^k}\}<\Delta_k<\pi_k\qquad(1\le k<d_n).
\end{equation}
Initially $\Delta_k=\tfrac12\big(\pi_k+\max\{1,\norm{T_0^k}\}\big)$ for
$1\le k<d_0$.
\item\label{M:tol} \emph{Tolerances.} The numbers $\tau_n$ are no
longer prescribed. At step $n$ choose $\tau_n$ and $\eta_{n+1}$ with
$0<\tau_n\le\alpha/(n+1)$, with $\tau_n\le\tau_{n-1}$ if $n\ge1$, and
with $\eta_{n+1}\in(0,\alpha2^{-n-1}]$. At a separation step
$\eta_{n+1}$ is subject to the conditions of \ref{S:type}, and at a
conversion step it is no longer prescribed. Both numbers are chosen so
small that
\begin{equation}\label{gap}
 \tau_n+\eta_{n+1}<\min_{1\le k<d_n}
 \big(\Delta_k-\max\{1,\norm{T_n^k}\}\big).
\end{equation}
If $d_n=1$, condition \eqref{gap} is empty.
\item\label{M:b} \emph{Protection level.} In place of \ref{S:b}, put
$t_n=1/(n+2)$ and choose an integer $b_n\ge n+1$ with
$\pi_1^{\,t_nb_n}>C_{*,n}$.
\item\label{M:c} \emph{Row length and profiles.} In \ref{S:c} choose
$\delta_n$ with
\[
 0<\delta_n<t_n\log\pi_1\qquad\text{and}\qquad
 \delta_n(d_n+b_n)\le\log(1+\tau_n),
\]
and take $c_n$ and the profiles from Lemma~\ref{rowprofiles}, with
$R_n,d_n,b_n,M_n,\tau_n,\delta_n$ and the set $F$ of \ref{S:c}. The
other requirements on $c_n$ in \ref{S:c} are unchanged.
\item\label{M:block} \emph{The new block.} In \ref{S:block} the new
block is the extension of Proposition~\ref{rowextension}. Put
$\Delta_k=\pi_k^{\,t_n}$ for $d_n\le k<d_{n+1}$.
\end{enumerate}

\begin{lemma}\label{persistlemma}
The inequalities \eqref{persist} hold for every $n\ge0$.
\end{lemma}

\begin{proof}
For $n=0$ this is the definition of $\Delta_k$, since
$\norm{T_0^k}<\pi_k$ and $\pi_k>1$. Suppose that \eqref{persist} holds
before step $n$. For $1\le k<d_n$, \eqref{low} with $p=z^k$ and
\eqref{gap} give
\[
 \norm{T_{n+1}^k}\le\max\{\norm{T_n^k},1+\tau_n\}+\eta_{n+1}
 \le\max\{1,\norm{T_n^k}\}+\tau_n+\eta_{n+1}<\Delta_k .
\]
Let $d_n\le k<d_{n+1}$. Then $1<\Delta_k=\pi_k^{\,t_n}<\pi_k$, because
$\pi_k>1$ and $0<t_n<1$. If $h(k)\le b_n$, then \eqref{realpowers} and
$\delta_n<t_n\log\pi_1$ give
\[
 \norm{T_{n+1}^k}\le e^{\delta_nh(k)}<\pi_1^{\,t_nh(k)}=\pi_k^{\,t_n}
 =\Delta_k ,
\]
since $h(k)>0$. If $h(k)>b_n$, then \ref{E:all} and \ref{M:b} give
$\norm{T_{n+1}^k}\le C_{*,n}<\pi_1^{\,t_nb_n}<\pi_1^{\,t_nh(k)}=\Delta_k$.
\end{proof}

Apart from Proposition~\ref{powerbounds} and the summary
Theorem~\ref{tower}, whose statements involve the function $\Phi$, the
results of Section~\ref{limit} apply to this tower without change.
These are Lemma~\ref{limitlemma}, Propositions~\ref{specprop},
\ref{cyclicprop}, \ref{convprop} and~\ref{orbitbasis},
Lemma~\ref{towertransfer} and Corollary~\ref{hccor}. Indeed, their
proofs use the extension steps only through \ref{E:D}--\ref{E:all} and
\ref{E:long}--\ref{E:chain}. They use the schedule only through the
following facts, all of which are unchanged.
\begin{itemize}
\item The three consequences recorded after Table~\ref{tab:choices}
hold.
\item We have $\eta_{n+1}\le\alpha2^{-n-1}$,
$\tau_{n+1}\le\tau_n\le\alpha/(n+1)$ and $m_n\ge n+3$.
\item The row lengths $c_n$ satisfy the conditions of \ref{S:c}.
\item Every pair $(q,F)$ occurs infinitely often among the conversion
steps.
\item The reach constants of \ref{S:mu} and the definition of
$\beta_n$ give $\sum_{j\ge n_1}\beta_j\le\mu_{n_1}/8$ in the proof of
Proposition~\ref{cyclicprop}.
\end{itemize}
Thus the tower has a limit operator $T$ on a space $\cK\supseteq K_0$
which has the properties stated in these results. In
Proposition~\ref{orbitbasis} the weights are
$\omega_{n,s}(i+1)/\omega_{n,s}(i)$, where $\omega_{n,s}$ is the
profile of row $s$ at step $n$, and $\rho_n=e^{\delta_n}\to1$. The
following proposition replaces Proposition~\ref{powerbounds}.

\begin{proposition}[Power bounds]\label{realpowerbounds}
The limit operator $T$ of the tower just described has the following
properties.
\begin{enumerate}[label=\textup{(\alph*)}]
\item $\dist_0(T,T_0)\le\alpha$.
\item $1\le\norm{T^k}\le\Delta_k<\pi_k$ for every $k\ge1$, and
$\norm{T^k}\le\pi_k^{1/(n+2)}$ whenever $d_n\le k<d_{n+1}$.
\item $T^k\sa0$ and $\norm{T^k}\to1$ as $k\to\infty$ along any sequence
on which $\pi_k$ is bounded.
\end{enumerate}
\end{proposition}

\begin{proof}
(a) is \eqref{tel1} for $p=z$ at level $0$, since $\etat0\le\alpha$.

(b) Let $k\ge1$. For every $j$ with $d_j>k$ we have
$\norm{(T_jP_j)^k}=\norm{T_j^k}<\Delta_k$ by Lemma~\ref{persistlemma}.
Since $(T_jP_j)^k\to T^k$ strongly and the norm is lower semicontinuous
for strong convergence, $\norm{T^k}\le\Delta_k$. The lower bound is
Proposition~\ref{specprop}, and $\Delta_k=\pi_k^{1/(n+2)}$ for
$d_n\le k<d_{n+1}$.

(c) Let $k\to\infty$ with $\pi_k\le D$, and let $n=n(k)$ be the index
with $d_n\le k<d_{n+1}$. Then $n\to\infty$, and
$h(k)\le\log D/\log\pi_1\le b_n$ for large $k$. By \eqref{realpowers},
$\norm{T_{n+1}^k}\le1+\tau_n$, and $T_{n+1}^k$ and its adjoint have
norm at most $\eta_{n+1}$ on $K_n$, which is contained in the sum of
the heads of step $n$. As in the proof of
Proposition~\ref{powerbounds}, the estimates \eqref{levelnplus1} now
give $\norm{T^k}\le1+\tau_n+\etat{n+1}$ and
$\max\{\norm{T^k|_{K_n}},\norm{(T^*)^k|_{K_n}}\}\le\etat n$, and the
assertion follows as there.
\end{proof}

\subsection{Proof of Theorem~\ref{thm:E}}

Let $S_0\in\cC_B$, let $\cL_0\subseteq\cL$ be a non-zero
finite-dimensional subspace and let $\epsilon>0$. As in
Section~\ref{density} we have to find an operator $T$ with the
properties (\ref{thmE:hc})--(\ref{thmE:more}) which satisfies
\eqref{goal}.

Since $\cC_B=\cC_\pi$, Lemma~\ref{blocknear}, applied to the sequence
$\pi$ with $\delta=\epsilon/4$, gives a block $(K_0,T_0,e_0)$ of
dimension $d_0$, a number $\varrho<1$ and an isometry
$\jmath:\cL_0'\to K_0$ with \eqref{blockapprox} and
$\norm{T_0^k}\le\varrho\,\pi_k<\pi_k$ for $1\le k<d_0$.
Let $\alpha=\min\{1,\epsilon/4\}$, and let $T_\cK$ on $\cK\supseteq K_0$
be the limit operator of the tower of Section~\ref{persistsec} for this
block, $\alpha$, $\Psi$ and the family $(F_i)_{i\in I}$. As in Step~3
of the proof in Section~\ref{density}, choose a unitary $\Upsilon$ from
$\cK$ onto $\cL$ with $\Upsilon\jmath x=x$ for $x\in\cL_0'$, and put
$T=\Upsilon T_\cK\Upsilon^{-1}$. By
Proposition~\ref{realpowerbounds}(a) and \eqref{blockapprox}, the
computation at the end of that proof gives \eqref{goal}.

Every non-zero vector is hypercyclic for $T$ and for $T^*$ by
Corollary~\ref{hccor}, which is (\ref{thmE:hc}). Hence
$\norm{T^k}>1$ for every $k\ge1$, by the first paragraph of
Remark~\ref{hypothesisremark}. Proposition~\ref{realpowerbounds}(b)
gives $\norm{T^k}<\pi_k$ for every $k$ and
\[
 \frac{\log\norm{T^k}}{\log\pi_k}\le\frac1{n+2}
 \qquad(d_n\le k<d_{n+1}),
\]
which proves (\ref{thmE:bounds}). Property \eqref{pistability} is
Proposition~\ref{realpowerbounds}(c). Properties
(\ref{B:spec})--(\ref{B:basis}) of Theorem~\ref{thm:B} are
Proposition~\ref{specprop}, Corollary~\ref{hccor}(a) and
Proposition~\ref{orbitbasis}, and Corollary~\ref{hccor}(a) also
provides the approximating sequences in each $F_i$. This proves
Theorem~\ref{thm:E}. \qed

\begin{corollary}\label{completecor}
Let $B=(B_k)_{k\ge1}$ be a sequence of positive real numbers, and
define $\pi$ and $\cC_B$ as before. The following conditions are
equivalent.
\begin{enumerate}[label=\textup{(\roman*)}]
\item $B_k>1$ for every $k\ge1$, and $\sup_{k\ge1}\pi_k=\infty$.
\item $\cC_B$ contains a hypercyclic operator.
\item $\cC_B$ contains an operator $T$ such that every non-zero vector
is hypercyclic for both $T$ and $T^*$.
\end{enumerate}
\end{corollary}

\begin{proof}
Theorem~\ref{thm:E} shows that (i) implies (iii), and (iii) trivially
implies (ii). Let $T\in\cC_B$ be hypercyclic. Then
$1<\norm{T^k}\le B_k$ for every $k\ge1$, by
Remark~\ref{hypothesisremark}. Moreover $\norm{T^k}\le\pi_k$ for every
$k$ by submultiplicativity of the norm, and $T$ is not power bounded,
so that $\sup_k\pi_k=\infty$.
\end{proof}

\begin{remark}[Arbitrarily slow growth]\label{slowgrowth}
The construction also allows a growth function as in
Theorem~\ref{thm:A}. Let $\Phi:\N\to[1,\infty)$ be non-decreasing and
tend to infinity. In \ref{M:b} require in addition that
$\Phi(b_n)>C_{*,n}$, in \ref{M:c} require the strict inequality
$\delta_n(d_n+b_n)<\log(1+\tau_n)$, and in \ref{M:block} put
\[
 \Delta_k=\min\big\{\pi_k^{\,t_n},\,(1+\tau_n)\,\Phi(L_B(k))\big\}
 \qquad(d_n\le k<d_{n+1}).
\]
The proof of Lemma~\ref{persistlemma} still gives \eqref{persist}.
Indeed, if $h(k)\le b_n$, then
$\norm{T_{n+1}^k}\le e^{\delta_nb_n}<1+\tau_n$, and if $h(k)>b_n$, then
$L_B(k)\ge b_n$ and
$\norm{T_{n+1}^k}\le C_{*,n}<\Phi(b_n)\le\Phi(L_B(k))$. Hence the
operators of Theorem~\ref{thm:E} can be chosen so that, in addition,
$\norm{T^k}\le(1+\alpha)\,\Phi(L_B(k))$ for all $k\ge d_0$. If the tower
starts from the block $(\C,0,1)$, then $d_0=1$. For
$B_k=C^{\ell_E(k)}$ we have $L_B=\ell_E$, and the bound is the growth
bound in \eqref{env}.
\end{remark}

\section{Typical operators}\label{category}

In this section we prove Theorem~\ref{thm:F}. As in
Section~\ref{nomargin}, $B=(B_k)_{k\ge1}$ is a sequence of finite real
numbers with $B_k>1$ for every $k$, and $\sup_k\pi_k=\infty$. The
arguments of Section~\ref{density} which show that $\cC_B$ is a Polish
space for the strong-$*$ topology do not use the hypothesis
$\inf_kB_k>1$. Recall that $\cC_B=\cC_\pi$ and that $W_\pi$ is the
weighted shift of Lemma~\ref{effectivelemma}.

\subsection{Dense orbits along a set of exponents}

Let $F\subseteq\N$. We say that an operator $A$ on a Hilbert space
$\cL'$ is \emph{topologically transitive along $F$} if for all
non-empty open sets $U,V\subseteq\cL'$ there is $c\in F$ with
$A^c(U)\cap V\ne\varnothing$. If $\cL'$ is separable and $(V_i)$ is a
countable base of its non-empty open sets, the open sets
$\bigcup_{c\in F}A^{-c}(V_i)$ are then dense, and by the Baire
category theorem their intersection is a dense $G_\delta$ set. It
consists of the vectors $x$ whose orbit $\{A^cx:c\in F\}$ along $F$ is
dense. For an operator $T$ and $N\ge1$ we write $T^{(N)}$ for the
direct sum of $N$ copies of $T$.

\begin{proposition}[Dense orbits along a set of exponents]\label{alongF}
For a non-empty set $F\subseteq\N$ the following conditions are
equivalent.
\begin{enumerate}[label=\textup{(\roman*)}]
\item $\sup_{c\in F}\pi_{c+r}=\infty$ for every $r\ge0$.
\item Some operator $T\in\cC_B$ has a vector $x$ whose orbit
$\{T^cx:c\in F\}$ along $F$ is dense in $\cL$.
\item For a comeagre set of operators $T\in\cC_B$, the direct sums
$T^{(N)}$ and $(T^*)^{(N)}$ are topologically transitive along $F$ for
every $N\ge1$.
\end{enumerate}
\end{proposition}

Thus the part of \eqref{piaffine} with $q=1$ characterises the sets of
exponents along which some operator in $\cC_B$, and then a typical one,
has a dense orbit. For $F=\N$ condition (i) says that
$\sup_k\pi_k=\infty$. The proof does not use the coupled-block
construction. The operators which it produces are perturbations of
backward weighted shifts, and they have many invariant subspaces.

\begin{proof}
Since $\cC_B$ is a non-empty Polish space, (iii) implies (ii), by the
remark preceding the proposition.

Suppose that (ii) holds and that $\pi_{c+r}\le D$ for all $c\in F$ and
some $r\ge0$. Then $\norm{T^r(T^cx)}\le D\norm x$ for all $c\in F$, so
that the operator $T^r$ maps a dense set into a bounded set. Hence
$T^r=0$. But then $T^cx=0$ for all $c\ge r$, and the orbit of $x$
along $F$ is finite. This contradiction shows that (ii) implies (i).

It remains to prove that (i) implies (iii). Fix $N\ge1$ and a
countable base $(U_i)$ of non-empty open subsets of the orthogonal sum
of $N$ copies of $\cL$. The operator $T^{(N)}$ is topologically
transitive along $F$ if and only if for all $i,j$ there are $c\in F$
and $x\in U_i$ with $(T^{(N)})^cx\in U_j$. For fixed $c$ and $x$ the
map $T\mapsto(T^{(N)})^cx$ is continuous on $\cC_B$ for the strong
topology. So the set $\mathcal O_N$ of all $T\in\cC_B$ for which
$T^{(N)}$ is topologically transitive along $F$ is a $G_\delta$ set.
The map $T\mapsto T^*$ is a homeomorphism of $\cC_B$ onto itself for
the strong-$*$ topology, because $\norm{(T^*)^k}=\norm{T^k}$. It maps
$\mathcal O_N$ onto the set of the operators $T$ for which
$(T^*)^{(N)}$ is topologically transitive along $F$. Hence it suffices
to show that $\bigcap_N\mathcal O_N$ is dense in $\cC_B$.

Let $S_0\in\cC_B$, let $\cL_0\subseteq\cL$ be a non-zero
finite-dimensional subspace and let $\epsilon>0$. As in
Section~\ref{density} we look for an operator
$T\in\bigcap_N\mathcal O_N$ which satisfies \eqref{goal}.
Lemma~\ref{blocknear}, applied to the sequence $\pi$ with
$\delta=\epsilon/4$, gives a block $(K,t,e)$ of dimension $d$, a number
$\varrho<1$ and an isometry $\jmath:\cL_0'\to K$ with
\eqref{blockapprox} and $\norm{t^k}\le\varrho\,\pi_k$ for all $k\ge1$,
since $t^d=0$. Choose $\delta'>0$ such that
\begin{equation}\label{deltaprime}
 \varrho^2+\delta'^2\sum_{r=0}^{d-1}\norm{t^r}^2\le1\qquad\text{and}
 \qquad\delta'\pi_1\le\frac\epsilon4 ,
\end{equation}
and put
\[
 P_0=1,\qquad P_j=\delta'\min_{0\le r<d}\pi_{j+r}\quad(j\ge1).
\]
On the space $\cK=\ell^2(\N_0;K)$ of square-summable sequences
$x=(x_j)_{j\ge0}$ in $K$ define $S$ by
\[
 (Sx)_0=tx_0+P_1x_1,\qquad(Sx)_i=\frac{P_{i+1}}{P_i}\,x_{i+1}\quad(i\ge1),
\]
and identify $K$ with the sequences supported at the index $0$. By
submultiplicativity, $P_{i+k}\le\pi_kP_i$ for $i,k\ge1$, so that $S$ is
bounded. By induction on $k\ge1$,
\begin{equation}\label{Spowers}
 (S^kx)_0=t^kx_0+\sum_{j=1}^kP_j\,t^{k-j}x_j,\qquad
 (S^kx)_i=\frac{P_{i+k}}{P_i}\,x_{i+k}\quad(i\ge1).
\end{equation}

\emph{The bounds.} Let $k\ge1$. In the first formula of
\eqref{Spowers} the non-zero terms of the sum have $k-j<d$, and then
$P_j\le\delta'\pi_k$ by the definition of $P_j$. By the Cauchy--Schwarz
inequality and \eqref{deltaprime},
\[
 \norm{(S^kx)_0}\le\pi_k\Big(\varrho^2+\delta'^2\sum_{r=0}^{d-1}
 \norm{t^r}^2\Big)^{1/2}\Big(\sum_{j\le k}\norm{x_j}^2\Big)^{1/2}
 \le\pi_k\Big(\sum_{j\le k}\norm{x_j}^2\Big)^{1/2}.
\]
The other coordinates of $S^kx$ involve only the entries $x_j$ with
$j>k$, with factors at most $\pi_k$. Hence $\norm{S^k}\le\pi_k$.

\emph{The old space.} For $x\in K$ we have $Sx=tx$, and
$S^*x-t^*x$ is the sequence with the single entry $P_1x$ at the index
$1$. So $\norm{S^*x-t^*x}\le\delta'\pi_1\norm x\le\epsilon\norm x/4$.

\emph{Transitivity.} Let $N\ge1$, and let $x^{(\nu)}$ and $y^{(\nu)}$,
$1\le\nu\le N$, be sequences supported on the indices $0,\ldots,m$. By
(i) with $r=m+d$ there are arbitrarily large $c\in F$ for which
$\pi_{c+m+d}$ is arbitrarily large. Let $c\ge m+d$ be one of them. By
\eqref{Spowers} and $t^d=0$ we have $S^cx^{(\nu)}=0$. Let $z^{(\nu)}$
be the sequence with the entries
\[
 z^{(\nu)}_{c+i}=\frac{P_i}{P_{c+i}}\,y^{(\nu)}_i\qquad(0\le i\le m)
\]
and zero elsewhere. Then $S^cz^{(\nu)}=y^{(\nu)}$ by \eqref{Spowers}.
Since $\pi_{c+m+d}\le\pi_{c+i+r}\,\pi_{m+d-i-r}$ for $0\le i\le m$ and
$0\le r<d$,
\[
 P_{c+i}\ge\frac{\delta'\,\pi_{c+m+d}}{\max_{1\le j\le m+d}\pi_j}
 \qquad(0\le i\le m),
\]
and therefore the vectors $z^{(\nu)}$ are arbitrarily small. So
$(S^{(N)})^c$ maps a vector arbitrarily close to
$(x^{(\nu)})_\nu$ to $(y^{(\nu)})_\nu$. The finitely supported
sequences are dense, and hence $S^{(N)}$ is topologically transitive
along $F$.

\emph{Transport.} Choose a unitary $\Upsilon$ from $\cK$ onto $\cL$
with $\Upsilon\jmath x=x$ for $x\in\cL_0'$, and put
$T=\Upsilon S\Upsilon^{-1}$. Then $T\in\cC_\pi=\cC_B$ and
$T\in\bigcap_N\mathcal O_N$. As at the end of the proof in
Section~\ref{density}, the properties of $S$ on $K$ and
\eqref{blockapprox} give \eqref{goal}.
\end{proof}

\subsection{Proof of Theorem~\ref{thm:F}}

(\ref{thmF:hc}) The first assertion is the equivalence of (i) and (ii)
in Proposition~\ref{alongF}. Under \eqref{qone}, part (iii) of that
proposition with $N=1$ and the remark preceding it show that for a
comeagre set of $T\in\cC_B$ both $T$ and $T^*$ have dense orbits along
$F$. For $F=\N$ condition \eqref{qone} holds because
$\sup_k\pi_k=\infty$.

(\ref{thmF:escape}) For integers $m,N\ge1$ let $\mathcal G_{m,N}$ be
the set of all $T\in\cC_B$ for which there is an $m$-dimensional
subspace $E$ of $\cL$ such that
\begin{equation}\label{genericopen}
 \min\{\norm{T^kx},\norm{(T^*)^kx}\}>\tfrac12\,\pi_k\norm x
 \qquad(x\in E,\ x\ne0,\ 1\le k\le N).
\end{equation}
For a fixed subspace $E$ this condition defines a relatively open
subset of $\cC_B$, because the unit sphere of $E$ is compact, the
finitely many powers involved are uniformly bounded on $\cC_B$, and
$T\mapsto T^kx$ and $T\mapsto(T^*)^kx$ are continuous for the
strong-$*$ topology. So $\mathcal G_{m,N}$ is open. It is dense by the
following lemma, since every strong-$*$ neighbourhood of an operator
$S\in\cC_B$ contains all the operators $T\in\cC_B$ which agree with
$S$, together with their adjoints, on a suitable finite-dimensional
subspace. By the Baire category theorem the intersection $\mathcal G$
of the sets $\mathcal G_{m,N}$ is comeagre.

\begin{lemma}[Adjoining shifts]\label{adjoinlemma}
Let $S\in\cC_B$, let $\cL_0$ be a finite-dimensional subspace of $\cL$
and let $m\ge1$. There are an operator $T\in\cC_B$ and an
$m$-dimensional subspace $E$ of $\cL$ such that $Tx=Sx$ and
$T^*x=S^*x$ for all $x\in\cL_0$, and
\[
 \norm{T^kx}=\norm{(T^*)^kx}=\frac{\pi_k}{\sqrt2}\,\norm x
 \qquad(x\in E,\ k\ge1).
\]
\end{lemma}

\begin{proof}
Let $\widehat W$ be the orthogonal sum of $m$ copies of
$W_\pi\oplus W_\pi^*$, acting on the orthogonal sum $\widehat\cL$ of
$m$ copies of $\ell^2(\N_0)\oplus\ell^2(\N_0)$. By
Lemma~\ref{shiftlemma}, $\norm{\widehat W^k}=\pi_k$ for every $k$, so
that $\norm{(S\oplus\widehat W)^k}=\max\{\norm{S^k},\pi_k\}\le B_k$.
Let $g_l$ be the vector $(\bu_0,\bu_0)/\sqrt2$ in the $l$th copy,
$1\le l\le m$. Since $W_\pi^k\bu_0=\pi_k\bu_k$ and
$(W_\pi^*)^k\bu_0=0$ for $k\ge1$, the vectors $\widehat W^kg_l$,
$1\le l\le m$, are mutually orthogonal and have norm $\pi_k/\sqrt2$,
and the same holds for the vectors $(\widehat W^*)^kg_l$. Hence both
$\widehat W^k$ and $(\widehat W^*)^k$ multiply the norm of every vector
in $\spn\{g_1,\ldots,g_m\}$ by $\pi_k/\sqrt2$. Put
$\cL_0'=\cL_0+S\cL_0+S^*\cL_0$ and choose a unitary $\Upsilon$ from
$\cL\oplus\widehat\cL$ onto $\cL$ with $\Upsilon(x\oplus0)=x$ for
$x\in\cL_0'$. Then $T=\Upsilon(S\oplus\widehat W)\Upsilon^{-1}$ and
$E=\Upsilon(0\oplus\spn\{g_1,\ldots,g_m\})$ have the required
properties.
\end{proof}

We continue the proof of (\ref{thmF:escape}). Fix $T\in\mathcal G$ and
a sequence $(a_k)$ of positive numbers with $a_k/\pi_k\to0$. Choose
integers $1\le N_1<N_2<\cdots$ such that $\pi_k/a_k\ge4^j$ for all
$k\ge N_j$. Let $A$ denote either $T$ or $T^*$. Enumerate the pairs
$(j,l)\in\N\times\N$ in a sequence. We choose unit vectors $v_{j,l}$,
one for each pair, in the order of this enumeration, with the
following properties.
\begin{enumerate}[label=\textup{(\arabic*)}]
\item $v_{j,l}$ is orthogonal to all the vectors chosen before it.
\item $\min\{\norm{T^kv_{j,l}},\norm{(T^*)^kv_{j,l}}\}>\frac12\pi_k$
for $1\le k\le N_{j+1}$.
\item For every vector $v_{i,r}$ chosen before $v_{j,l}$, for both
choices of $A$ and for $1\le k\le\max\{N_{j+1},N_{i+1}\}$, the vector
$A^kv_{j,l}$ is orthogonal to $A^kv_{i,r}$.
\end{enumerate}
Such a choice is possible. Conditions (1) and (3) require $v_{j,l}$ to
be orthogonal to the earlier vectors and to the vectors
$(A^k)^*A^kv_{i,r}$, which span a subspace of some finite dimension
$n$. Since $T\in\mathcal G_{n+1,N_{j+1}}$, there is a subspace of
dimension $n+1$ which satisfies \eqref{genericopen} with $N=N_{j+1}$,
and it contains a unit vector orthogonal to that subspace. Since (3)
was imposed with the larger of the two cutoffs, the order of the
enumeration plays no role in the result:
\begin{equation}\label{orthimages}
 A^kv_{j,l}\perp A^kv_{i,r}\qquad\text{whenever }(j,l)\ne(i,r)\text{ and }
 1\le k\le\max\{N_{j+1},N_{i+1}\}.
\end{equation}

The vectors $v_{j,l}$ are orthonormal. Put
\[
 x_l=\sqrt3\sum_{j\ge1}2^{-j}v_{j,l}\quad(l\ge1),\qquad
 L=\overline{\spn}\{x_l:l\ge1\}.
\]
The vectors $x_l$ are orthonormal, so $L$ is a closed
infinite-dimensional subspace. Let $x=\sum_lb_lx_l$ be a unit vector
in $L$, so that $\sum_l|b_l|^2=1$. Let $j\ge1$ and $N_j\le k<N_{j+1}$,
and write
\[
 x=\sqrt3\,2^{-j}y_j+x',\qquad y_j=\sum_lb_lv_{j,l},
\]
where $x'$ belongs to the closed span of the vectors $v_{i,r}$ with
$i\ne j$. By \eqref{orthimages} the vectors $A^kv_{j,l}$, $l\ge1$, are
mutually orthogonal, and they are orthogonal to $A^kx'$. Together with
property (2) this gives
\[
 \frac{\norm{A^kx}}{a_k}\ge\frac{\sqrt3\,2^{-j}}{a_k}\,\norm{A^ky_j}
 =\frac{\sqrt3\,2^{-j}}{a_k}\Big(\sum_l|b_l|^2\norm{A^kv_{j,l}}^2\Big)^{1/2}
 \ge\frac{\sqrt3\,2^{-j}\pi_k}{2a_k}\ge\frac{\sqrt3}2\,2^{j} .
\]
This bound does not depend on the unit vector $x\in L$, and $j$ tends
to infinity with $k$. This proves \eqref{escape}.

(\ref{thmF:meagre}) We first show that $B_k\to\infty$ if and only if
$\pi_k\to\infty$. One implication holds because $\pi_k\le B_k$.
Conversely let $B_k\to\infty$. Then $\inf_kB_k>1$, since $B_k>1$ for
every $k$. If $\pi_k\le D$, then $k$ is a sum of at most
$\log D/\log B_*$ indices $j$ with $B_j\le D$, by
Remark~\ref{additivedescription}. There are only finitely many such
indices, and hence only finitely many such $k$.

Suppose now that $\pi_k\to\infty$, and let $T\in\mathcal G$. By
(\ref{thmF:escape}) with $a_k=1$ there is a non-zero vector $x$ with
$\norm{T^kx}\to\infty$. The orbit of such a vector is not dense. Hence
the set of the operators in $\cC_B$ for which every non-zero vector is
hypercyclic is contained in the complement of the comeagre set
$\mathcal G$. \qed

\begin{remark}[Three sets of operators]\label{threesets}
Three subsets of $\cC_B$ should be distinguished.
\begin{enumerate}[label=\textup{(\arabic*)}]
\item The operators $T$ such that $T$ and $T^*$ are hypercyclic form a
comeagre set, by Theorem~\ref{thm:F}(\ref{thmF:hc}).
\item The operators with the properties of Theorem~\ref{thm:E} form a
dense set which is always meagre. Indeed, these operators satisfy
$\norm T<\pi_1=B_1$. The argument of Remark~\ref{meagre} uses only that
$\norm{W_\pi}=\pi_1=B_1$, and it shows that the closed sets
$\{T\in\cC_B:\norm T\le(1-1/n)B_1\}$, $n\ge2$, have empty interior. So
the operators $T\in\cC_B$ with $\norm T<B_1$ form a meagre set.
\item The set of all the operators in $\cC_B$ for which every non-zero
vector is hypercyclic contains the set in (2), and it is in general
much larger, since no condition is imposed on the norms of the powers
or on the adjoint. By Theorem~\ref{thm:F}(\ref{thmF:meagre}) it is
meagre when $B_k\to\infty$. When $\pi$ is unbounded and has a bounded
subsequence, our proof gives no information on its category.
\end{enumerate}
\end{remark}

\begin{remark}[Related results]\label{relatedremark}
For the closed ball of radius $C>1$, that is, for $B_k=C^k$, the
typical properties of operators for the strong and the strong-$*$
topologies were studied by Grivaux, Matheron and Menet~\cite{GMM}. In
particular they note that a typical operator in the ball is
hypercyclic together with its adjoint; see
\cite[Facts~2.2 and~2.3 and Proposition~2.16]{GMM} in the arXiv
version. In this case a typical operator $T$ has spectral radius $C$,
by Remark~\ref{meagre}. The existence of a single vector $x$ with
$\norm{T^kx}\to\infty$ then also follows from a theorem of M\"uller
\cite[Theorem~4.4]{MuOrbits}, which gives a vector $x$ with
$\norm{T^kx}\ge C^{k/2}$ for all $k$. The common subspace for $T$ and
$T^*$ and the scale $\pi_k$ in Theorem~\ref{thm:F}(\ref{thmF:escape})
go further, especially when $\pi_k$ grows subexponentially.
\end{remark}

\section{Orbits along a set of exponents}\label{orbitsec}

In this section we prove Theorem~\ref{thm:G}. The operator is again the
limit of a tower. Its conversion steps turn polynomials $p$ of $T$ into
limits of powers $T^{c}$, and then $T^{qc}$ imitates $p(T)^q$. So we
need polynomials $p$ for which $p(T)x$ approximates a prescribed vector
while $p(T)^2$ and $p(T)^3$ are small in norm. At a finite level such
polynomials are obtained from operators of square zero. A polynomial
$g$ divisible by $z^h$ satisfies $g(S)^2=0$ when $2h$ is the dimension
of the block, and $g(S)v$ can still reach the second copy of the old
space from the first, provided that the second copy appears late
enough along the chain. This requires a separation step with groups of
different sizes. Moreover the old space has to be embedded with unequal
weights in the two copies, so that the vector which is reached is
close to the embedded target.

\subsection{An asymmetric separation step}

\begin{proposition}[Asymmetric separation]\label{asymprop}
Let $(K,t,e)$ be a block of dimension $d$ with chain map $U$, let
$0<\tau,\eta\le1$ and $\lambda\ge2$, and let
$\varkappa_-,\varkappa_+>0$ satisfy $\varkappa_-^2+\varkappa_+^2=1$.
There is an integer $m_0\ge3$, depending only on $(K,t,e)$, $\eta$,
$\lambda$ and $\varkappa_\pm$, with the following property. Let
$m\ge m_0$ be an integer and put
\[
 m_-=m+2d,\qquad m_+=m,\qquad R=m_-+m_++2=2(m+d+1).
\]
There are constants $M>1$ and $C_*\ge1$, depending only on $(K,t,e)$,
$\eta$, $\lambda$, $\varkappa_\pm$ and $m$, such that for every integer
$c>2d$ and every admissible profile $\omega:\{d,\ldots,c-1\}\to[1,M]$
there exist a block $(K',S,e')$ with $\dim K'=Rc$, an orthogonal
decomposition $K'=\cH\oplus\cG$, isometries $J_\pm:K\to\cH$ with
mutually orthogonal ranges and an operator $D$ on $K'$ such that, with
the embedding
\[
 V=\varkappa_-J_-+\varkappa_+J_+ ,
\]
we have $e'=Ve$, properties \ref{E:D}--\ref{E:safe} and \ref{E:orbit}
of Proposition~\textup{\ref{finiteprop}} hold, the estimate \eqref{sep}
holds, and the orbit $x_p=S^pVe$ satisfies
\begin{equation}\label{asymchain}
 x_p\perp J_-K\quad(p\ge dc),\qquad
 J_+K=\spn\{x_p:(m_-+1)c\le p<(m_-+1)c+d\}.
\end{equation}
\end{proposition}

Note that $(m_-+1)c=Rc/2+dc$. Thus the copy $J_+K$ appears along the
chain more than half the dimension after the last chain vector with a
component in $J_-K$. This is the purpose of the $2d$ additional rows of
the first group.

\begin{proof}
We modify Construction~\ref{constr} as follows. The group $\sigma$ has
the rows $(\sigma,r)$ with $0\le r\le m_\sigma$, and the global index
is $s=r$ in the group $-$ and $s=m_-+1+r$ in the group $+$. In
\eqref{headparams} we replace $v_r$ by
$v_{\sigma,r}=(m_\sigma-r)/(m_\sigma-1)$, so that $v_{\sigma,1}=1$ and
$v_{\sigma,m_\sigma}=0$, and the recursion \eqref{recursion} runs over
$1\le r\le m_\sigma$. Put $H_{+,r}=0$ for $r>m_+$, and replace
\eqref{chaincolumns} by
\begin{equation}\label{asymcolumns}
 Y_r=\varkappa_-H_{-,r}+\varkappa_+H_{+,r}\quad(0\le r\le m_-),\qquad
 Y_{m_-+1+r}=\varkappa_+H_{+,r}\quad(0\le r\le m_+).
\end{equation}
Then $Y_0=VU$, and with $Y_s=0$ for $s\ge R$ the group columns are
recovered by
\begin{equation}\label{asymgroup}
 H_{+,r}=\frac{Y_{m_-+1+r}}{\varkappa_+}\quad(0\le r\le m_+),\qquad
 H_{-,r}=\frac{Y_r-Y_{m_-+1+r}}{\varkappa_-}\quad(0\le r\le m_-).
\end{equation}
The rest of the construction is unchanged. The operator $V$ is an
isometry, because $J_-$ and $J_+$ have orthogonal ranges and
$\varkappa_-^2+\varkappa_+^2=1$. We now go through the proofs of
Section~\ref{finite}.

\emph{The chain map.} As in Lemma~\ref{chainlemma}, the group columns
form a block triangular isomorphism, and $Y$ is obtained from it by the
change of columns \eqref{asymcolumns}, which is invertible by
\eqref{asymgroup}. Hence $X=Y\oplus\Omega$ is invertible,
$(K',S,Ve)$ is a block, and \ref{E:prefix} and \ref{E:orbit} hold.

\emph{The heads.} Lemma~\ref{headlemma}(a) and (d) are unchanged. In
(b), the relation $S^cY_s=Y_{s+1}$ and \eqref{asymgroup} give
\[
 S^cH_{\sigma,r}=H_{\sigma,r+1}\quad(0\le r<m_\sigma),\qquad
 S^cH_{+,m_+}=0,\qquad
 S^cH_{-,m_-}=\frac{\varkappa_+}{\varkappa_-}\,H_{+,0}.
\]
In (c), the identities \eqref{first} and \eqref{middle} hold in each
group, with $m_\sigma$ in place of $m$, and \eqref{lastrow} becomes
\[
 S^c\iota_{-,m_-}=\frac{\varkappa_+}{\varkappa_-\,G_{-,m_-}}\,J_+U,
 \qquad S^c\iota_{+,m_+}=0 .
\]
Hence Lemma~\ref{longhead} holds with the second term
$\max_\sigma\Theta_\sigma\norm{L_\sigma}/(m_\sigma-1)$ and with
$\varepsilon_{\rm tr}
=\varkappa_+\norm U/(\varkappa_-\Gamma\vartheta_-^{\,m_--1})$.

\emph{The parameters.} Take $\Gamma=\eta/(6\norm{U^{-1}})$ and let
$m_0\ge3$ be so large that the last two terms are at most $\eta/6$ for
every $m\ge m_0$. Then Lemma~\ref{longlemma} gives \eqref{sep}.
Lemmas~\ref{taillemma}, \ref{shortlemma} and~\ref{safelemma} do not
involve the groups, and $\gamma$, $M$ and $C_*$ are chosen as in
Section~\ref{paramsec}, with the present head map $Y$. This gives
\ref{E:short}, \ref{E:all} and \ref{E:safe}. Property \ref{E:D} is
clear from the definition of $D$. In particular $DV=Vt$ and
$D^*V=Vt^*$, because $D$ acts as $t$ on both copies.

\emph{The two copies.} By the expansion of $H_{\sigma,r}$ in the proof
of Lemma~\ref{headlemma}(d), the component of $H_{-,r}$ in $J_-K$ is a
multiple of $J_-UL_-^{\,r}$, and $L_-^{\,r}=(-\lambda)^rF_d^{\,r}=0$
for $r\ge d$. Hence the columns of $Y_s$ are orthogonal to $J_-K$ for
$d\le s\le m_-$. So are the columns of $Y_s$ for $s>m_-$, which lie in
the heads of the group $+$, and the tail chain vectors. This is the
first part of \eqref{asymchain}. Finally
$x_{(m_-+1)c+i}=Y_{m_-+1}\bu_i=\varkappa_+J_+U\bu_i$ for $0\le i<d$,
and these vectors span $J_+K$.
\end{proof}

\smallskip
\noindent\textit{Left inverses and means.}
For an asymmetric separation step put
\[
 W_-=\frac{J_-^*}{\varkappa_-},\qquad W_+=\frac{J_+^*}{\varkappa_+}.
\]
Then
\begin{equation}\label{asymW}
 W_\pm V=I_K,\qquad
 \sum_{\sigma=\pm}\varkappa_\sigma^2\norm{W_\sigma x}^2\le\norm x^2
 \quad(x\in K'),\qquad
 \sum_{\sigma=\pm}\varkappa_\sigma^2W_\sigma^*=V,
\end{equation}
and for operators $B_-,B_+$ on $K$ the weighted mean
\[
 \cM(B_-,B_+)=\sum_{\sigma=\pm}\varkappa_\sigma^2\,
 W_\sigma^*B_\sigma W_\sigma=J_-B_-J_-^*+J_+B_+J_+^*
\]
is the same orthogonal sum as in an ordinary separation step. For
$\varkappa_\pm=1/\sqrt2$ these are the operators of
Section~\ref{tests}. The estimate \eqref{meancontr} holds, and
Lemma~\ref{transfersep} is valid for asymmetric steps, with the same
proof. Indeed, that proof uses only \eqref{sep}, \eqref{short},
\eqref{low} and the relations $DJ_\pm=J_\pm t$. The test which it
produces has degree less than $2c+d<Rc/2$.

\begin{lemma}[Reach by operators of square zero]\label{sqzero}
In an asymmetric separation step put $h=Rc/2$, and let $v\in K'$.
\begin{enumerate}[label=\textup{(\alph*)}]
\item If $J_-^*v\ne0$, then $\{g(S)v:g\in z^h\C[z]\}\supseteq J_+K$.
\item If $J_+^*v\ne0$, then $\{g(S)^*v:g\in z^h\C[z]\}\supseteq J_-K$.
\end{enumerate}
Moreover $g(S)^2=0$ for every $g\in z^h\C[z]$.
\end{lemma}

\begin{proof}
The last assertion holds because $S^{2h}=S^{Rc}=0$.

(a) Expand $v=\sum_pa_px_p$ and let $p_0$ be the least index with
$a_{p_0}\ne0$. Since $v$ is not orthogonal to $J_-K$, we have $p_0<dc$
by \eqref{asymchain}. As in the proof of Lemma~\ref{reach},
\[
 \{g(S)v:g\in z^h\C[z]\}=\spn\{x_p:p\ge p_0+h\},
\]
and this space contains $J_+K$ by \eqref{asymchain}, because
$p_0+h<dc+h=(m_-+1)c$.

(b) Let $(x_p^\#)_{0\le p<Rc}$ be the basis of $K'$ which is dual to
the chain, $\ip{x_i}{x_p^\#}=\delta_{ip}$. Then
$S^*x_p^\#=x_{p-1}^\#$ for $p\ge1$ and $S^*x_0^\#=0$, and
$v=\sum_p\ip{v}{x_p}\,x_p^\#$. Let $p_1$ be the largest index with
$\ip v{x_{p_1}}\ne0$. Since $v$ is not orthogonal to $J_+K$, we have
$p_1\ge(m_-+1)c$ by the second part of \eqref{asymchain}. The
operators $g(S)^*$ with $g\in z^h\C[z]$ are the operators $g(S^*)$
with $g\in z^h\C[z]$, and the argument of (a), applied to $S^*$ and
the basis $(x_p^\#)$ in the reverse order, gives
\[
 \{g(S)^*v:g\in z^h\C[z]\}=\spn\{x_p^\#:0\le p\le p_1-h\}
 \supseteq\spn\{x_p^\#:0\le p<dc\}.
\]
The last space is the orthogonal complement of
$\spn\{x_p:p\ge dc\}$, by duality and a count of dimensions, and it
contains $J_-K$ by the first part of \eqref{asymchain}.
\end{proof}

\begin{lemma}[Uniform reach]\label{uniformreach}
In an asymmetric separation step let $\epsilon>0$ and $\theta'>0$.
There is a constant $C_\dagger\ge1$, depending on the block
$(K',S,Ve)$, on $\varkappa_\pm$, $\epsilon$ and $\theta'$, with the
following properties. Let $v\in K'$ with $\norm v\le2$ and $y\in K$
with $\norm y\le1$.
\begin{enumerate}[label=\textup{(\alph*)}]
\item If $\norm{W_-v}\ge\frac12$, there is a polynomial
$g\in z^h\C[z]$ of degree less than $Rc$ with
\[
 \norm{g(S)v-Vy}<\epsilon+\varkappa_-,\qquad\norm{g(S)}\le C_\dagger,
 \qquad|g|_1\le C_\dagger\,\theta' .
\]
\item If $\norm{W_+v}\ge\frac12$, there is a polynomial
$g\in z^h\C[z]$ of degree less than $Rc$ with
\[
 \norm{g(S)^*v-Vy}<\epsilon+\varkappa_+,\qquad\norm{g(S)}\le C_\dagger,
 \qquad|g|_1\le C_\dagger\,\theta' .
\]
\end{enumerate}
\end{lemma}

\begin{proof}
(a) Let $(v,y)$ be a pair as in (a). By Lemma~\ref{sqzero}(a) there is
$g\in z^h\C[z]$ with $g(S)v=\varkappa_+J_+y$, and we may delete the
terms of degree at least $Rc$. Since
$Vy-\varkappa_+J_+y=\varkappa_-J_-y$ has norm at most $\varkappa_-$, we
have $\norm{g(S)v'-Vy'}<\epsilon+\varkappa_-$ for all pairs $(v',y')$
in a neighbourhood of $(v,y)$. The set of pairs in question is compact.
A finite subcover gives finitely many polynomials, and $C_\dagger$ is
the largest of the numbers $1$, $\norm{g(S)}$ and $|g|_1/\theta'$ for
these polynomials. Part (b) is proved in the same way, with
Lemma~\ref{sqzero}(b) and the target $\varkappa_-J_-y$, and we take
the larger of the two constants.
\end{proof}

Thus, when $\varkappa_-$ is small, a vector which is seen from the copy
$J_-K$ can be moved close to any embedded vector $Vy$ by an operator
$g(S)$ of square zero. No bound on $C_\dagger$ in terms of
$\varkappa_-$ is needed, because all the later tolerances will be
chosen after $C_\dagger$.

\subsection{The tower}\label{orbittower}

Fix $C>1$ and $0<\alpha\le1$ with $1+2\alpha<C$. We run the schedule of
Section~\ref{schedule} with the initial block $(\C,0,1)$, the length
function $\ell(k)=k$, the functions $\Phi(b)=\Psi(b)=b$ and the empty
family of sets, with the following changes.

\begin{enumerate}[label=\textup{(G\arabic*)},ref=\textup{(G\arabic*)},leftmargin=*]
\item\label{G:first} \emph{First separations.} Fix a sequence of pairs
indexed by the integers $n\equiv0\pmod3$, each consisting of a
\emph{type}, forward or adjoint, and an integer $l_n\ge4$, in which
every such pair occurs infinitely often. Put $\epsilon_n=1/l_n$. The
step $n\equiv0\pmod3$ is the asymmetric separation of
Proposition~\ref{asymprop}, with $\varkappa_-=\epsilon_n$ if the type
is forward and $\varkappa_+=\epsilon_n$ if it is adjoint, and with an
integer $m_n\ge n+3$. The row length $c_n$ and the profile are chosen
as in \ref{S:c}, by Lemma~\ref{weights}. The steps $n\equiv1\pmod3$ are
ordinary
separations and the steps $n\equiv2\pmod3$ are conversions, as before.
\item\label{G:lambda} \emph{Transfer parameters.} In \ref{S:type} we
require $\lambda_n\ge4$ at every separation step, and we use
\[
 \beta_n=2^{-n-4}\min\big(\{1\}\cup
 \{\delta_j:0\le j<n,\ j\equiv0\!\!\pmod3\}\big)
\]
with the numbers $\delta_j$ defined in \ref{G:record}.
\item\label{G:record} \emph{Recorded constants.} In place of
\ref{S:mu}, after a step $n\equiv0\pmod3$ let $C_{\dagger,n}$ be the
constant of Lemma~\ref{uniformreach} for the block
$(K_{n+1},T_{n+1},e_{n+1})$, with $\epsilon=\epsilon_n$ and
$\theta'=\theta_{n+1}$, and put
$\delta_n=\epsilon_n/(16\,C_{\dagger,n}^{\,3})$.
\end{enumerate}

Again $\beta_n$ involves only constants recorded before step $n$. The
three consequences of the schedule recorded after
Table~\ref{tab:choices} hold with the same proofs, since
Lemma~\ref{transfersep} is valid for the asymmetric steps and the
second separation of each cycle records nothing. In addition
\begin{equation}\label{towerfacts}
 \theta_n\longrightarrow0,\qquad
 \sum_{j>n}\beta_j\le\delta_n\quad(n\equiv0\!\!\pmod3),
\end{equation}
because $\theta_{n+1}=2\theta_n/\lambda_n\le\theta_n/2$ at every
separation step.

The results of Section~\ref{limit} which do not involve the reach
constants apply to this tower: Lemma~\ref{limitlemma},
Propositions~\ref{specprop} and~\ref{convprop}, and
Corollary~\ref{hccor}(a) with $F=\N$. Their proofs use the separation
steps only through \ref{E:D}--\ref{E:short}, and the proof of
Corollary~\ref{hccor}(a) does not use the cyclicity of the non-zero
vectors. In particular the tower has a limit operator $T$ on $\cK$
with $\sigma(T)=\dd$ and, by Lemma~\ref{limitlemma}(a),
\begin{equation}\label{normT}
 \norm T\le1+2\alpha<C .
\end{equation}

\subsection{Transfer along weighted paths}

Let $n_1<N$. A \emph{path} $\sigma$ assigns a sign
$\sigma_j\in\{-,+\}$ to each separation step $j$ with $n_1\le j<N$.
Its \emph{weight} $w(\sigma)$ is the product of the numbers
$\varkappa_{j,\sigma_j}^2$ over these steps, where
$\varkappa_{j,\pm}=1/\sqrt2$ at an ordinary separation. The weights
have sum one, and $\mathbb E$ denotes the weighted average over all
paths. Let
\[
 J_\sigma=J_{N-1}^{\sigma}\cdots J_{n_1+1}^{\sigma}J_{n_1}^{\sigma}
 \colon K_{n_1}\longrightarrow K_N
\]
be the product of the isometries along the path, where
$J_j^\sigma=J_{j,\sigma_j}$ at a separation step and $J_j^\sigma=J_j$
at a conversion step, and put
\[
 \cW_\sigma=W_{n_1}W_{n_1+1}\cdots W_{N-1}\colon K_N\longrightarrow
 K_{n_1},
\]
where $W_j=W_j^{\sigma_j}$ at a separation step and $W_j=J_j^*$ at a
conversion step. Thus a conversion step contributes a single map.
Since $W_j^{\pm}=J_{j,\pm}^*/\varkappa_{j,\pm}$ and since the embedding
of step $j$ is $\varkappa_{j,-}J_{j,-}+\varkappa_{j,+}J_{j,+}$, we have
\begin{equation}\label{pathid}
 \cW_\sigma=w(\sigma)^{-1/2}J_\sigma^*,\qquad
 \sum_\sigma w(\sigma)^{1/2}J_\sigma x=x\quad(x\in K_{n_1}),\qquad
 \mathbb E\,\cW_\sigma^*G_\sigma\cW_\sigma
 =\sum_\sigma J_\sigma G_\sigma J_\sigma^*
\end{equation}
for all operators $G_\sigma$ on $K_{n_1}$, where in the second
identity $K_{n_1}$ is identified with its image in $K_N$. The
isometries $J_\sigma$ of distinct paths have mutually orthogonal
ranges. Indeed, at the last separation step at which two paths differ
the two isometries $J_{j,-}$ and $J_{j,+}$ have orthogonal ranges, and
the later steps apply the same isometries to both. Hence the last
operator in \eqref{pathid} is an orthogonal sum, extended by zero, and
for vectors $z_\sigma\in K_{n_1}$ and $u\in K_N$ we obtain
\begin{gather}
 \cW_\sigma x=x,\qquad\mathbb E\,\cW_\sigma^*x=x\quad(x\in K_{n_1}),
 \qquad\mathbb E\norm{\cW_\sigma u}^2=\sum_\sigma\norm{J_\sigma^*u}^2
 \le\norm u^2,\label{wpaths}\\
 \norm{\mathbb E\,\cW_\sigma^*G_\sigma\cW_\sigma}
 =\max_\sigma\norm{G_\sigma},\qquad
 \big(\mathbb E\,\cW_\sigma^*G_\sigma\cW_\sigma\big)^2
 =\mathbb E\,\cW_\sigma^*G_\sigma^2\cW_\sigma,\qquad
 \norm{\mathbb E\,\cW_\sigma^*z_\sigma}^2=\mathbb E\norm{z_\sigma}^2 .
 \label{wcontr}
\end{gather}
Here $\cW_\sigma x=x$ holds because $W_j$ is a left inverse of the
embedding at each step.

\begin{lemma}[Transfer along weighted paths]\label{weightedtransfer}
Let $n_1<N$, let $p_\sigma\in\T_{\theta_{n_1}}(T_{n_1})$ be given for
every path $\sigma$, and put
$A=\mathbb E\,\cW_\sigma^*\,p_\sigma(T_{n_1})\,\cW_\sigma$. There is a
test $p_N\in\T_{\theta_N}(T_N)$ with $\deg p_N<d_N/2$ and
\[
 \norm{p_N(T_N)-A}\le\sum_{j=n_1}^{N-1}\beta_j .
\]
If $p_\sigma(T_{n_1})^2=0$ for every path $\sigma$, then $A^2=0$.
\end{lemma}

\begin{proof}
The last assertion is contained in \eqref{wcontr}. It is the reason
for using a single map at the conversion steps. The average of two
different operators of square zero on the same copy need not have
square zero.

For the first assertion we argue as in the proof of
Lemma~\ref{towertransfer}. At level $j$ the operators
$A_{j,\varsigma}$ on $K_j$ are indexed by the signs $\varsigma$ of the
separation steps in $[j,N)$, starting with
$A_{n_1,\sigma}=p_\sigma(T_{n_1})$. If step $j$ is a separation, put
\[
 A_{j+1,\varsigma}
 =J_{j,-}A_{j,(-,\varsigma)}J_{j,-}^*+J_{j,+}A_{j,(+,\varsigma)}J_{j,+}^*,
\]
which is the weighted mean of the two operators. If step $j$ is a
conversion, put $A_{j+1,\varsigma}=J_jA_{j,\varsigma}J_j^*$. Then
$A_{N,\varnothing}=A$ by \eqref{pathid}. As in the proof of
Lemma~\ref{towertransfer}, there are tests
$g_{j,\varsigma}\in\T_{\theta_j}(T_j)$ with
$\norm{A_{j,\varsigma}-g_{j,\varsigma}(T_j)}
\le\sum_{i=n_1}^{j-1}\beta_i$. At a separation step this follows from
Lemma~\ref{transfersep}, and at a conversion step from
Lemma~\ref{transferconv} applied to two equal tests. Finally let
$p_N=g_{N,\varnothing}$. This test is produced at step $N-1$, and its
degree is less than $d_{N-1}$ if that step is a conversion and less
than $2c_{N-1}+d_{N-1}$ if it is a separation. In both cases
$\deg p_N<d_N/2$, because $c_{N-1}>2d_{N-1}$ and $R_{N-1}\ge4$,
respectively $R_{N-1}\ge8$.
\end{proof}

\subsection{Polynomials with small squares and cubes}

\begin{proposition}\label{smallsquares}
Let $T$ be the limit operator of the tower of
Section~\textup{\ref{orbittower}}. Let $x,y\in\cK$ with $\norm x=1$ and
$\norm y\le1$, let $l\ge4$ be an integer and put $\epsilon=1/l$. There
are polynomials $p$ and $p'$ such that
\[
 \norm{p(T)x-y}<6\epsilon,\qquad\norm{p'(T)^*x-y}<6\epsilon
\]
and the four numbers $\norm{p(T)^2}$, $\norm{p(T)^3}$,
$\norm{p'(T)^2}$ and $\norm{p'(T)^3}$ are less than $\epsilon$.
\end{proposition}

\begin{proof}
We construct $p$ first. The changes for $p'$ are indicated at the end
of the proof.

\emph{The level.} Choose a step $n\equiv0\pmod3$ of forward type with
$\epsilon_n=\epsilon$, so late that
\[
 \norm{x-x_0}<\epsilon^2,\qquad\norm{y-y_0}<\epsilon,\qquad
 x_0=P_nx,\quad y_0=P_ny .
\]
Write $S=T_{n+1}$, $C'=C_{\dagger,n}$ and $W=W_n^-$. Then
$\norm W=1/\epsilon$, and $W$ fixes the vectors of $K_n$. This level is
fixed first, and only then does $N$ tend to infinity.

\emph{The paths.} Let $N>n+1$ and consider the paths from $n_1=n+1$ to
$N$. Put $v_\sigma=\cW_\sigma P_Nx\in K_{n+1}$. By \eqref{wpaths},
\[
 \mathbb E\norm{v_\sigma-x_0}^2\le\norm{P_Nx-x_0}^2<\epsilon^4 .
\]
Call a path \emph{good} if $\norm{v_\sigma-x_0}<\epsilon/4$. The other
paths have total weight at most $16\epsilon^2$. For a good path
$\norm{v_\sigma}\le2$ and
\[
 \norm{Wv_\sigma}\ge\norm{x_0}-\frac1\epsilon\cdot\frac\epsilon4
 \ge1-\epsilon^2-\frac14>\frac12 .
\]
By Lemma~\ref{uniformreach}(a), for each good path there is a
polynomial $g_\sigma\in z^h\C[z]$, where $2h=d_{n+1}$, of degree less
than $d_{n+1}$, with
\[
 \norm{g_\sigma(S)v_\sigma-y_0}<2\epsilon,\qquad
 \norm{g_\sigma(S)}\le C',\qquad|g_\sigma|_1\le C'\theta_{n+1},
\]
where $y_0$ is identified with $V_ny_0$. Put $g_\sigma=0$ for the other
paths. In all cases $g_\sigma(S)^2=0$ by Lemma~\ref{sqzero}, and
$g_\sigma/C'$ is a test in $\T_{\theta_{n+1}}(T_{n+1})$.

\emph{The transfer.} Put
$A_N=\mathbb E\,\cW_\sigma^*g_\sigma(S)\cW_\sigma$. Apply
Lemma~\ref{weightedtransfer} to the tests $g_\sigma/C'$ and multiply
the resulting test by $C'$. By \eqref{towerfacts} and \eqref{wcontr}
this gives a polynomial $p_N$ with $\deg p_N<d_N/2$ and
\begin{equation}\label{pN}
 |p_N|_1\le C'\theta_N,\qquad\norm{p_N(T_N)}\le C',\qquad
 \norm{p_N(T_N)-A_N}\le C'\delta_n,\qquad
 A_N^2=0,\qquad\norm{A_N}\le C' .
\end{equation}
Since $\mathbb E\,\cW_\sigma^*y_0=y_0$ by \eqref{wpaths}, we have
$A_NP_Nx-y_0=\mathbb E\,\cW_\sigma^*(g_\sigma(S)v_\sigma-y_0)$, and
\eqref{wcontr} gives
\begin{equation}\label{target}
 \norm{A_NP_Nx-y_0}^2\le\mathbb E\norm{g_\sigma(S)v_\sigma-y_0}^2
 \le(2\epsilon)^2+16\epsilon^2=20\epsilon^2 .
\end{equation}
This bound does not depend on $C'$. Moreover, by \eqref{pN},
\[
 \norm{p_N(T_N)^2}=\norm{p_N(T_N)^2-A_N^2}
 \le\big(\norm{p_N(T_N)}+\norm{A_N}\big)\,\norm{p_N(T_N)-A_N}
 \le2C'^2\delta_n=\frac{\epsilon}{8C'} .
\]

\emph{The limit.} Keep $n$ fixed and let $N\to\infty$. The polynomials
$p_N$ and $p_N^2$ have degree less than $d_N$, and
$|p_N^2|_1\le|p_N|_1^2\le(C'\theta_N)^2\to0$ by \eqref{towerfacts}.
Hence \eqref{tel2} at level $N$ gives
\[
 \limsup_{N\to\infty}\norm{p_N(T)}\le C',\qquad
 \limsup_{N\to\infty}\norm{p_N(T)^2}\le\frac{\epsilon}{8C'},\qquad
 \limsup_{N\to\infty}\norm{p_N(T)^3}\le\frac\epsilon8 ,
\]
where the last estimate follows from the first two. Finally
\begin{align*}
 \norm{p_N(T)x-y}\le{}&\norm{p_N(T)}\norm{x-P_Nx}
 +\norm{(p_N(T)-p_N(T_N))P_Nx}\\
 &+\norm{(p_N(T_N)-A_N)P_Nx}
 +\norm{A_NP_Nx-y_0}+\norm{y_0-y}.
\end{align*}
The first term tends to zero, because the norms $\norm{p_N(T)}$ are
bounded. The second is at most $\etat N|p_N|_1$ by \eqref{tel1} and
tends to zero. The third is at most $C'\delta_n\le\epsilon/16$, the
fourth at most $\sqrt{20}\,\epsilon$ by \eqref{target}, and the fifth
less than $\epsilon$. So $p=p_N$ has the required properties for all
sufficiently large $N$.

\emph{The adjoint.} For $p'$ choose instead a step $n\equiv0\pmod3$ of
adjoint type with $\epsilon_n=\epsilon$, and put $W=W_n^+$, so that
again $\norm W=1/\epsilon$ and $W$ fixes the vectors of $K_n$. The good
paths are defined as before. For each of them
Lemma~\ref{uniformreach}(b) gives a polynomial $g_\sigma$ with
$\norm{g_\sigma(S)^*v_\sigma-y_0}<2\epsilon$ and with the same bounds
as before. Define $A_N$ and $p_N$ in the same way. Then \eqref{pN}
holds, and since
$(\cW_\sigma^*g_\sigma(S)\cW_\sigma)^*
=\cW_\sigma^*g_\sigma(S)^*\cW_\sigma$,
\[
 A_N^*P_Nx-y_0=\mathbb E\,\cW_\sigma^*
 \big(g_\sigma(S)^*v_\sigma-y_0\big),
\]
so that $\norm{A_N^*P_Nx-y_0}^2\le20\epsilon^2$ as in \eqref{target}.
The estimates for $p_N(T)$, $p_N(T)^2$ and $p_N(T)^3$ are unchanged.
The final estimate holds for $\norm{p_N(T)^*x-y}$, with the adjoints of
the three operators and with \eqref{tel1} for the adjoints, and we take
$p'=p_N$ for large $N$.
\end{proof}

\subsection{Proof of Theorem~\ref{thm:G}}

Let $T$ on $\cK$ be the limit operator of the tower of
Section~\ref{orbittower}. We transport it to $\ell^2$ by a unitary
operator at the end. By \eqref{normT}, $\norm T<C$.

\smallskip
\noindent\emph{Step 1. A countable family of polynomials.} Let
\[
 \mathcal P=\big\{p\in(\Q+i\Q)[z]:\norm{p(T)^2}<1,\ \norm{p(T)^3}<1\big\}.
\]
We claim that for every non-zero $x\in\cK$ the sets
$\{p(T)x:p\in\mathcal P\}$ and $\{p(T)^*x:p\in\mathcal P\}$ are dense
in $\cK$. Let $y\in\cK$ and $\varepsilon>0$. Put
$M_0=\max\{1,\norm y\}$ and $\lambda_0=M_0/\norm x$, and choose an
integer $l\ge4$ such that $\epsilon=1/l$ satisfies
$6M_0\epsilon<\varepsilon$ and $\max\{\lambda_0^2,\lambda_0^3\}\,\epsilon<1$.
Let $p$ be the polynomial of Proposition~\ref{smallsquares} for the
vectors $x/\norm x$ and $y/M_0$. Then $\lambda_0p$ satisfies
\[
 \norm{\lambda_0p(T)x-y}=M_0\,\Big\lVert p(T)\frac{x}{\norm x}
 -\frac{y}{M_0}\Big\rVert<\varepsilon,\qquad
 \norm{(\lambda_0p(T))^q}=\lambda_0^q\norm{p(T)^q}<1\quad(q=2,3).
\]
These strict inequalities persist when the coefficients of
$\lambda_0p$ are replaced by sufficiently close numbers in $\Q+i\Q$.
This proves the claim for $T$. The proof for the adjoints is the
same, with the polynomial $p'$ of Proposition~\ref{smallsquares},
since $\lambda_0>0$.

\smallskip
\noindent\emph{Step 2. The exponents.} Let $(p_j)_{j\ge1}$ be a
sequence in which every element of $\mathcal P$ occurs infinitely
often. Every integer $q\ge2$ is a sum of twos and threes, so that
$\norm{p_j(T)^q}<1$ for all $j$ and all $q\ge2$. By
Corollary~\ref{hccor}(a), for each $j$ there are arbitrarily large
integers $c$ for which $T^c$ is close to $p_j(T)$ in the strong-$*$
topology and the norms $\norm{T^{qc}}$ are close to
$\max\{1,\norm{p_j(T)^q}\}$, for finitely many $q$ at a time. We can
therefore choose integers $0=c_0<c_1<c_2<\cdots$ with
\begin{gather}
 \dist_j(T^{c_j},p_j(T))<\frac1j,\qquad
 \norm{T^{c_j}}\le\norm{p_j(T)}+2,\label{Fchoice1}\\
 \max_{2\le q\le j+3}\norm{T^{qc_j}}
 <1+\min\Big\{\frac1j,\frac{C-1}2\Big\}.\label{Fchoice2}
\end{gather}
Here $\dist_j$ is the distance of Section~\ref{limit}, which measures
the operators and their adjoints on $K_j$. Put $F=\{c_j:j\ge1\}$.

\smallskip
\noindent\emph{Step 3. The conclusions.} Fix $p\in\mathcal P$ and let
$j_1<j_2<\cdots$ be the indices with $p_{j_i}=p$. By
\eqref{Fchoice1} the operators $T^{c_{j_i}}-p(T)$ and their adjoints
tend to zero in norm on each $K_{n'}$, and their norms are bounded.
Hence $T^{c_{j_i}}\sa p(T)$. So for every non-zero $x$ the closure of
$\{T^cx:c\in F\}$ contains $p(T)x$ for all $p\in\mathcal P$, and the
closure of $\{(T^*)^cx:c\in F\}$ contains all the vectors $p(T)^*x$.
By Step~1 both sets are dense, which is (\ref{thmG:orbits}). Next,
\eqref{Fchoice2} with $q=2,3$ gives $\norm{T^{qc_j}}<C$ for all $j$.
For fixed $q\ge2$ and $j\ge q$ it gives
$1\le\norm{T^{qc_j}}<1+1/j$, where the lower bound is
Proposition~\ref{specprop}. This is (\ref{thmG:dilates}).

Finally let $E$ and $B$ be as in the theorem. Then
$C_E(T)\le C$ by (\ref{thmG:dilates}) and $\norm T<C$, and
\eqref{trivial} gives $\norm{T^k}\le C^{\ell_E(k)}=B_k$ for all $k$.
By Lemma~\ref{budgetlemma}, $\pi=B$. The operator $T$ is hypercyclic
and hence not power bounded, so that $\sup_k\pi_k=\infty$. For $q\ge2$
write $q=2u+3u'$ with integers $u,u'\ge0$ and $u+u'=\lfloor q/2\rfloor$.
For $c\in F$ this exhibits $qc$ as a sum of $\lfloor q/2\rfloor$
elements of $E$, and therefore
$\ell_E(qc+r)\le\lfloor q/2\rfloor+r$ for all $r\ge0$. This proves
\eqref{noaffine}. \qed

\begin{remark}[What remains necessary]\label{qoneremark}
(a) The part of \eqref{piaffine} with $q=1$, that is, condition
\eqref{qone}, is necessary as soon as a single vector has a dense
orbit along $F$ under some operator in $\cC_B$. By
Theorem~\ref{thm:F}(\ref{thmF:hc}) it characterises the sets $F$ along
which some operator in $\cC_B$, and then a typical one, has a dense
orbit. Theorem~\ref{thm:G} concerns the stronger property that the
orbits of all non-zero vectors are dense along $F$. It shows that the
dilations in \eqref{piaffine} are not necessary for this property. It
does not assert that \eqref{qone} is sufficient for a prescribed set
$F$, since the set $F$ of the theorem is constructed together with
$T$.

(b) Theorem~\ref{thm:G} is consistent with Theorem~\ref{thm:D}. Let
$T$ and $F$ be as in Theorem~\ref{thm:G}, and let $x\ne0$ and
$|\lambda|>1$. For every $c\ge1$ the identity
$T^{2c}x-\lambda^2x=(T^c+\lambda I)(T^cx-\lambda x)$ gives
\begin{equation}\label{quantobstruction}
 \big(\norm{T^c}+|\lambda|\big)\,\norm{T^cx-\lambda x}
 \ge\big(|\lambda|^2-\norm{T^{2c}}\big)\norm x .
\end{equation}
By (\ref{thmG:dilates}) the right-hand side tends to
$(|\lambda|^2-1)\norm x>0$ as $c\to\infty$ in $F$. By
(\ref{thmG:orbits}) there are $c_i\in F$ with $T^{c_i}x\to\lambda x$,
and necessarily $c_i\to\infty$, because $\lambda$ is not an eigenvalue
of a power of $T$. Then \eqref{quantobstruction} shows that
$\norm{T^{c_i}}\to\infty$ for every such sequence. Thus the orbit of
every non-zero vector along $F$ comes arbitrarily close to large
multiples of the vector, but the corresponding powers are unbounded in
norm. In particular no operator $\lambda I$ with $|\lambda|>1$ is the
strong limit of a sequence of powers of $T$ with exponents in $F$,
because a strongly convergent sequence of operators is bounded.

The operators $\lambda I$ with $|\lambda|>1$ do not even belong to the
strong-$*$ closure of $\{T^c:c\in F\}$. Indeed, for a unit vector $x$
and $A=T^c$ we have
$|\ip{Ax}{A^*x}|=|\ip{T^{2c}x}{x}|\le\norm{T^{2c}}$. The left-hand side
is continuous in $A$ for the strong-$*$ topology, and it equals
$|\lambda|^2$ for $A=\lambda I$. Since $\norm{T^{2c}}\to1$ along $F$,
this excludes all sufficiently large $c\in F$ from a strong-$*$
neighbourhood of $\lambda I$. The finitely many remaining powers are
different from $\lambda I$, because the spectral radius of $T$ is one.
\end{remark}

\section*{AI disclosure}
The author used several large language models to study the coupled-block construction, to discuss the present constructions and in preparing
the manuscript. The author takes full responsibility for all arguments, statements, and conclusions in the paper.

\section*{Acknowledgements}
I am grateful to F.~Calderaro, W.~Noor and L.~Viana Reis for their collaboration on \cite{BCNR}. The author acknowledges the support of
CDP C2EMPI and institutional partners for the R-CDP-24-004-C2EMPI
project and the EU-COST actions.


\begin{thebibliography}{99}
\small
\bibitem{B}
C.~Badea,
\emph{A Hilbert space operator without non-trivial closed invariant
subspaces: The coupled-block construction explained},
\href{https://hexagonmath.org/2612.00458v1}{Hexagon 2612.00458v1},
4 December 2026.

\bibitem{BCNR}
C.~Badea, F.~Calderaro, W.~Noor and L.~Viana Reis,
\emph{A Hilbert space counterexample to the invariant subset problem},
\href{https://arxiv.org/abs/2612.17942v1}{arXiv:2612.17942v1} (2026).

\bibitem{BDG}
C.~Badea, V.~Devinck and S.~Grivaux,
\emph{Escaping a neighborhood along a prescribed sequence in Lie groups and Banach algebras},
Canad.\ Math.\ Bull.\ \textbf{63} (2020), 484--505.

\bibitem{Claude}
Claude (Anthropic),
\emph{A counterexample to the invariant subspace problem on $\ell^2$},
\href{https://hexagonmath.org/2612.00240v1}{Hexagon 2612.00240v1},
2 December 2026.

\bibitem{Des}
J.-M.~Deshouillers,
\emph{Quelques aspects de la th\'eorie additive des nombres},
S\'eminaire Delange--Pisot--Poitou, Th\'eorie des nombres
\textbf{19} (1977--1978), no.~1, expos\'e~18, 1--4.
\href{https://www.numdam.org/item/SDPP_1977-1978__19_1_A15_0/}{NUMDAM}.

\bibitem{Enflo}
P.~Enflo,
\emph{On the invariant subspace problem for Banach spaces},
Acta Math. \textbf{158} (1987), 213--313.

\bibitem{GMM}
S.~Grivaux, \'E.~Matheron and Q.~Menet,
\emph{Linear dynamical systems on Hilbert spaces: typical properties
and explicit examples},
Mem. Amer. Math. Soc. \textbf{269} (2021), no.~1315.
\href{https://arxiv.org/abs/1703.01854}{arXiv:1703.01854}.

\bibitem{GR08}
S.~Grivaux and M.~Roginskaya,
\emph{On Read's type operators on Hilbert spaces},
Int. Math. Res. Not. IMRN \textbf{2008}, Art.~ID rnn083, 42~pp.

\bibitem{GR}
S.~Grivaux and M.~Roginskaya,
\emph{A general approach to Read's type constructions of operators
without non-trivial invariant closed subspaces},
Proc. London Math. Soc. (3) \textbf{109} (2014), 596--652.
\href{https://doi.org/10.1112/plms/pdu012}{doi:10.1112/plms/pdu012}.

\bibitem{MuOrbits}
V.~M\"uller,
\emph{Orbits of operators and operator semigroups},
RIMS K\^oky\^uroku, no.~1737.
\url{https://www.kurims.kyoto-u.ac.jp/~kyodo/kokyuroku/contents/pdf/1737-11.pdf}.

\bibitem{MT}
V.~M\"uller and Y.~Tomilov,
\emph{On the AI's solution to the hyperinvariant subspace problem},
\href{https://arxiv.org/abs/2612.00340}{arXiv:2612.00340} (2026).


\bibitem{Nathanson}
M.~B.~Nathanson, \emph{Cassels bases},
in \emph{Additive Number Theory}, D.~Chudnovsky and G.~Chudnovsky
(eds.), Springer, New York, 2010, pp.~259--285.
\href{https://doi.org/10.1007/978-0-387-68361-4_19}{doi:10.1007/978-0-387-68361-4\_19}.

\bibitem{OpenAI}
OpenAI, \emph{Backward intertwiners and a transitive commutant},
AI-generated manuscript, 27 September 2026, in the October 2026 release
of AI-generated mathematics, \url{https://github.com/openai/math}.

\bibitem{Pisier}
G.~Pisier, \emph{Similarity problems and length},
Taiwanese Journal of Mathematics, \textbf{5}(2001), No. 1, pp. 1--17.
\href{https://arxiv.org/abs/math/0005077v1}{arXiv:math/0005077v1}
(2000).

\bibitem{Read84}
C.~J.~Read, \emph{A solution to the invariant subspace problem},
Bull. London Math. Soc. \textbf{16} (1984), 337--401.

\bibitem{Read85}
C.~J.~Read,
\emph{A solution to the invariant subspace problem on the space $\ell_1$},
Bull. London Math. Soc. \textbf{17} (1985), 305--317.

\bibitem{Read88}
C.~J.~Read,
\emph{The invariant subspace problem for a class of Banach spaces,
2: Hypercyclic operators},
Israel J. Math. \textbf{63} (1988), 1--40.

\bibitem{Read89}
C.~J.~Read,
\emph{The invariant subspace problem on some Banach spaces with
separable dual},
Proc. London Math. Soc. (3) \textbf{58} (1989), 583--607.

\bibitem{Tao}
T.~Tao, \emph{A motivated explanation of the negative solution to the
invariant subspace problem},
\href{https://arxiv.org/abs/2612.21477}{arXiv:2612.21477} (2026).

\end{thebibliography}
\end{document}